\documentclass[12pt,reqno]{amsart}
\numberwithin{equation}{section}
\usepackage[centering,scale=0.80]{geometry}
\usepackage[sc]{mathpazo}

\usepackage[dvipsnames]{xcolor}
\usepackage{sweeper}
\SweeperSetup{
    open-background=black!10,
    closed-background=black!20,
    light-background=black!20}

\usepackage{tikz}
\usetikzlibrary{arrows.meta,positioning,calc,decorations.pathreplacing,fit}
\usepackage[all]{xy}
\usepackage{enumerate}

\usepackage[unicode,colorlinks=true,linkcolor=blue!60!black,citecolor=green!60!black,urlcolor=red!80!black]{hyperref}

\usepackage{amssymb}

\def\Hom{\operatorname{Hom}}
\def\Frob{\operatorname{Frob}}
\def\Ext{\operatorname{Ext}}
\def\Tor{\operatorname{Tor}}

\newtheorem{Thm}{Theorem}

\newtheorem{theorem}{Theorem}[section]
\newtheorem{proposition}[theorem]{Proposition}
\newtheorem{lemma}[theorem]{Lemma}
\newtheorem{corollary}[theorem]{Corollary}
\newtheorem{cited}[theorem]{Theorem}

\theoremstyle{definition}
\newtheorem{definition}[theorem]{Definition}
\newtheorem{example}[theorem]{Example}
\theoremstyle{remark}
\newtheorem{remark}[theorem]{Remark}

\begin{document}

\title{Characters of  $k$-bounded modules are $k$-Schur positive}

\author{Haojun Bai}
\address[Haojun Bai]{Center for Combinatorics, LPMC, 
Nankai University, Tianjin 300071, P.R.
China}
\email{haojunbai@mail.nankai.edu.cn}

\author{Peter L. Guo}
\address[Peter L. Guo]{Center for Combinatorics, LPMC, 
Nankai University, Tianjin 300071, P.R.
China}
\email{lguo@nankai.edu.cn}

\author{Changjian Su}
\address[Changjian Su]{Yau Mathematical Sciences Center, Tsinghua University, Beijing 100084, P.R. China}
\email{changjiansu@mail.tsinghua.edu.cn}

\author{Rui Xiong}
\address[Rui Xiong]{Department of Mathematics, University of Michigan, Ann Arbor, MI 48109}
\email{xiongrui@umich.edu}


\begin{abstract}

We establish  that the   Frobenius character  of every module in the category of $k$-bounded modules over $\mathbb{C}[x_1,\ldots,x_m]\rtimes \mathbb{C}[S_m]$ is $k$-Schur positive, as predicted by Chen and Haiman. This  yields a range of applications and byproducts. Notably, we prove the $k$-Schur positivity of Catalan functions associated with certain root ideals and of Macdonald polynomials indexed by $k$-bounded partitions. The former confirms a conjecture of Blasiak, Morse, Pun and Summers, while the latter provides the first known realization of the $k$-Schur program proposed by Lapointe, Lascoux and Morse in 2003.
\end{abstract}

\maketitle

\setcounter{tocdepth}{1}
\tableofcontents
\section{Introduction}

A central theme in the study of Macdonald polynomials concerns positivity problems.
In a landmark paper in algebraic combinatorics, Haiman \cite{HaimanJAMS}  proved the Macdonald positivity conjecture, that is, the coefficients of a Macdonald polynomial $H_\lambda[X;q,t]$ in the basis of Schur functions lie in $\mathbb{N}[q,t]$. The proof uses the geometry of the Hilbert scheme of points in the plane, see also  \cite{HaimanNotes, Procesi03, GKSX}.

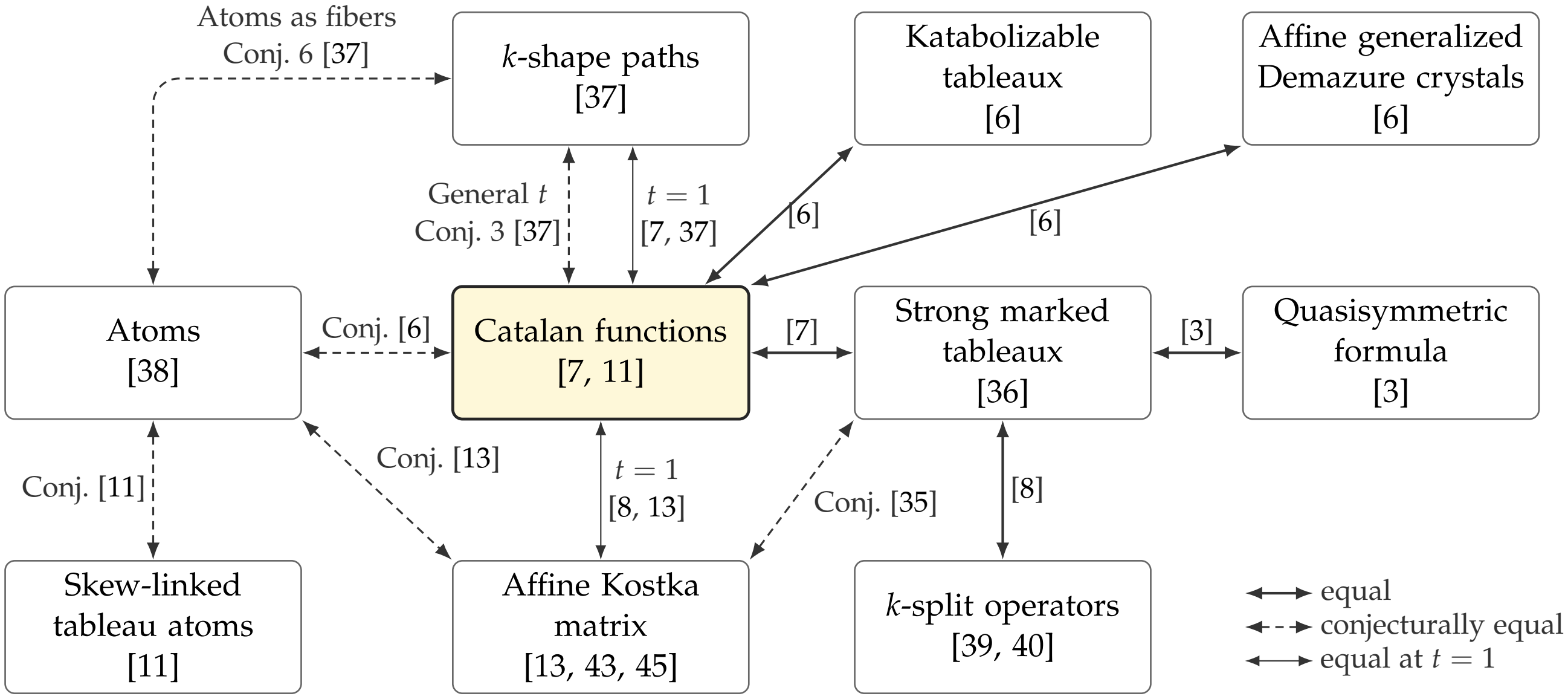
\begin{figure}[ht]
\centering
\begingroup
\hypersetup{citecolor=black}%
\begin{tikzpicture}[
  font=\footnotesize,
  model/.style={draw=black!60, line width=.5pt, rounded corners=3pt,
    fill=white, align=center, text width=3.1cm, minimum height=1.45cm,
    inner sep=2pt},
  focus/.style={model, draw=black!85, line width=.9pt, fill=Goldenrod!20},
  lab/.style={font=\scriptsize, align=center, inner sep=2pt},
  rel/.style={{Latex[length=1.9mm]}-{Latex[length=1.9mm]}, line width=.8pt,
    black!80},
  conj/.style={rel, line width=.6pt, dash pattern=on 2.6pt off 1.8pt},
  spec/.style={{Latex[length=1.6mm]}-{Latex[length=1.6mm]}, line width=.4pt,
    black!80},
]

\node[model] (atom)   at (0,0)     {Atoms\\\cite{LLM}};
\node[focus] (cat)    at (4.9,0)   {Catalan functions\\\cite{BMPS,Chen}};
\node[model] (strong) at (9.3,0)   {Strong marked\\tableaux\\\cite{LLMS}};
\node[model] (qsf)    at (13.55,0) {Quasisymmetric\\formula\\\cite{AB}};
\node[model] (paths)  at (4.9,3)   {$k$-shape paths\\\cite{LLMSShape}};
\node[model] (kat)    at (9.3,3)   {Katabolizable\\tableaux\\\cite{BMP}};
\node[model] (dem)    at (13.55,3) {Affine generalized\\Demazure crystals\\\cite{BMP}};
\node[model] (skew)   at (0,-3)    {Skew-linked\\tableau atoms\\\cite{Chen}};
\node[model] (kostka) at (4.9,-3)  {Affine Kostka\\matrix\\\cite{DMFPSAC,LP,MS}};
\node[model] (split)  at (9.3,-3)  {$k$-split operators\\\cite{LMsplit,LMrect}};

\draw[conj] (atom) -- node[lab,above] {Conj.~\cite{BMP}} (cat);
\draw[conj] (atom) -- node[lab,left] {Conj.~\cite{Chen}} (skew);
\draw[conj, rounded corners=8pt] (atom.north) |-
  node[lab,above,pos=.74] {Atoms as fibers\\Conj.~6~\cite{LLMSShape}} (paths.west);
\draw[conj] (atom.south east) --
  node[lab,above right,pos=.45] {Conj.~\cite{DMFPSAC}} (kostka.north west);

\draw[conj] (kostka.north east) --
  node[lab,below right,pos=.55] {Conj.~\cite{Survey}} (strong.south west);

\draw[rel] (cat) -- node[lab,above] {\cite{BMPS}} (strong);
\draw[rel] (strong) -- node[lab,above] {\cite{AB}} (qsf);
\draw[rel] (strong) -- node[lab,right] {\cite{BMPSExp}} (split);

\draw[conj] ([xshift=-3.5mm]paths.south) --
  node[lab,left] {General $t$\\Conj.~3~\cite{LLMSShape}} ([xshift=-3.5mm]cat.north);
\draw[spec] ([xshift=3.5mm]paths.south) --
  node[lab,right] {$t=1$\\\cite{BMPS,LLMSShape}} ([xshift=3.5mm]cat.north);

\draw[spec] (cat) -- node[lab,right] {$t=1$\\\cite{BMPSExp,DMFPSAC}} (kostka);

\draw[rel] ([xshift=-5mm]cat.north east) -- node[lab,right] {\cite{BMP}} (kat.south west);
\draw[rel] (cat.north east) -- node[lab,below,pos=.6] {\cite{BMP}} (dem.south west);

\begin{scope}[shift={(11.95,-2.63)}]
  \draw[rel]  (0,0)     -- (.75,0)     node[lab,right] {equal};
  \draw[conj] (0,-.37)  -- (.75,-.37)  node[lab,right] {conjecturally equal};
  \draw[spec] (0,-.74)  -- (.75,-.74)  node[lab,right] {equal at $t=1$};
\end{scope}
\end{tikzpicture}
\endgroup
\caption{Known relations between candidate $k$-Schur functions.}
\label{fig:kschur-definitions}
\end{figure}

Lapointe, Lascoux and Morse \cite{LLM} initiated   a program in order to substantially refine the Macdonald positivity conjecture.
For every fixed positive integer $k$, they constructed a family of symmetric functions in $X$ and with an extra parameter $t$, and conjectured that these functions satisfy  the following properties:
\begin{itemize}
\item[(i)] they form a basis of the space $\Lambda^k=\mathrm{span}_{\mathbb{Q}(q,t)}\{H_\lambda[X;q,t]\colon \lambda_1\leq k\},$

\item[(ii)] they are Schur positive,

\item[(iii)] for each partition $\lambda$ with $\lambda_1\leq k$, the coefficients in the  expansion of $H_\lambda[X;q,t]$ in this basis lie in $\mathbb{N}[q,t]$.
\end{itemize}
Roughly speaking, candidates satisfying the above conditions are called $k$-Schur functions. Over the past two decades, several candidate definitions of $k$-Schur functions have been proposed.
However, no candidate has yet been shown to satisfy all three desired conditions (i)--(iii).
See Figure \ref{fig:kschur-definitions} for the relations among the proposed $k$-Schur functions.

The $k$-Schur functions (in the case $t=1$) have also found their place in affine  Schubert calculus.
For instance,  Lam \cite{Lam} discovered  that $k$-Schur functions are the  symmetric function representatives of Schubert classes in the homology of the affine Grassmannian of type $A$; Lapointe and Morse \cite{LapointeMorse08} found the multiplication coefficients of $k$-Schur functions also encode the genus-zero, three-point Gromov–Witten invariants of Grassmannians.
We refer  to the monograph \cite{Survey} for further information.

In Chen's thesis \cite{Chen}, Chen and Haiman proposed an  insightful route   to approach the $k$-Schur positivity of Macdonald polynomials. A crucial   ingredient suggested  in   \cite{Chen} is the  category of $k$-bounded modules over
$$A_m=\mathbb{C}[x_1,\ldots,x_m]\rtimes\mathbb{C}[S_m],\qquad wx_iw^{-1}=x_{w(i)}\quad(w\in S_m).$$
Here $S_m$ is the symmetric group of permutations of $\{1,2,\ldots,m\}$.
Specifically,   \emph{$k$-bounded modules} are finitely generated graded $A_m$-modules with a finite resolution by direct sums of shifts of the modules $P_\lambda=\mathbb{C}[x_1,\ldots,x_m]\otimes L_\lambda$ with $\lambda_1\leq k$, where $L_\lambda$ is the Specht module \cite[Definition~5.1.1]{Chen}.

Another central object    in \cite{Chen}  is the Catalan functions. In this paper, we use  the descriptions of Catalan functions, as well as  $k$-Schur functions, from  the  work of  Blasiak, Morse, Pun and Summers \cite{BMPS}. Let $\Delta_\ell^+=\{(i,j)\colon 1\leq i<j\leq\ell\}$ be the set of  positive  roots of type $A$.
The Catalan function $H(\Psi;\gamma)[X;t]$,  indexed by  a root ideal $\Psi\subseteq\Delta_\ell^+$ and a vector $\gamma\in\mathbb{Z}^\ell$, is the $GL_\ell$-equivariant Euler characteristic of a line bundle on a homogeneous vector bundle over the flag variety \cite{Chen,Panyushev}. A partition $\lambda$ is $k$-bounded if the largest part $\lambda_1\leq k$.
The $k$-Schur function  $s^{(k)}_\lambda$ for a $k$-bounded partition is defined as
$s^{(k)}_\lambda=H(\Delta^k(\lambda);\lambda),$
where $\Delta^k(\lambda)$ is the root ideal in    $\Delta_\ell^+$ determined  by 
\[\Delta^k(\lambda)=\{(i,j)\colon 1\leq i<j\leq\ell,\ j\geq i+k+1-\lambda_i\}.\]

\subsection*{Main results}
Our first theorem establishes the $k$-Schur positivity of the character of every $k$-bounded $A_m$-module, as  predicted by Chen and Haiman \cite[Section 5.1]{Chen}.

\begin{Thm}\label{Thm:A}
Let $M$ be a $k$-bounded $A_m$-module.
Then
$$\Frob_t(M)=\sum_\nu\Big(\sum_jt^j\operatorname{rank}\big(p_\nu:M_j\to M_{j+d_\nu}\big)\Big)s^{(k)}_\nu,$$
where $\nu$ runs over the $k$-bounded partitions of $m$, and $p_\nu\in A_m$ is the separating operator of Definition~\ref{def:separating}, an explicit element of degree $d_\nu$.
Here, for a $k$-bounded partition $\nu$,  $d_\nu$ is defined in \eqref{x-ngk-0}, which equals the number of cells of hook length $>k$ in the $(k+1)$-core associated with $\nu$.
In particular, $\Frob_t(M)$ is $k$-Schur positive.
\end{Thm}

Theorem~\ref{Thm:A} then reduces $k$-Schur positivity to a homological question: to prove  that $\Frob_t(M)$ is $k$-Schur positive, it suffices to show that the Specht modules occurring in the groups $\Tor_\bullet(\mathbb{C},M)$ over $\mathbb{C}[x_1,\ldots,x_m]$ are $k$-bounded. 

For a root ideal $\Psi\subseteq\Delta_\ell^+$ and $\gamma\in\mathbb{Z}^\ell$, we introduce a complex $C_\Psi(\gamma)$ of graded $A_m$-modules whose Euler characteristic is $H(\Psi;\gamma)$, and the \emph{Catalan module} $M_\Psi(\gamma)=H^0C_\Psi(\gamma)$ (see Section~\ref{sec:catalanmodules}).
When $\gamma$ is a partition, 
the complex has no higher cohomology by a result of Kato \cite{Kato}, so that $\Frob_tM_\Psi(\gamma)=H(\Psi;\gamma)$.
In this case, $M_\Psi(\gamma)$ corresponds, under Schur--Weyl duality, to a module over the current algebra studied by Kato \cite{KatoCat}.
We stress that our argument requires the complexes $C_\Psi(\gamma)$ for all $\gamma\in\mathbb{Z}^\ell$, not only for partitions: we work with complexes throughout, and take $H^0$ only at the last step.

\begin{Thm}\label{Thm:B}
Let $\lambda$ be a $k$-bounded partition with $\ell(\lambda)\leq\ell$, and $\Psi\supseteq\Delta^k(\lambda)$ a root ideal.
Then the Catalan module $M_\Psi(\lambda)$ is $k$-bounded, and thus 
$H(\Psi;\lambda)[X;t]\in\sum_\nu\mathbb{N}[t]\,s^{(k)}_\nu$. 
\end{Thm}

The second part of Theorem~\ref{Thm:B}, the $k$-Schur positivity of $H(\Psi;\lambda)$, follows from the first part and Theorem \ref{Thm:A}, resolving a  conjecture by Blasiak, Morse, Pun and Summers \cite[Conjecture 1.5]{BMPSExp}. It should be pointed out that the condition 
$\Psi\supseteq\Delta^k(\lambda)$ is equivalent to the row-band condition used in \cite[Conjecture 1.5]{BMPSExp}. 
Notice also that  for $k$ sufficiently large, $\Delta^k(\lambda)$ is empty and $s_\nu^{(k)}$ is the classical Schur function  $s_\nu$ \cite[(2.8)]{BMPS}. Hence Theorem \ref{Thm:B} strengthens the Schur positivity of Catalan functions for partitions established  by  Blasiak,  Morse and  Pun \cite{BMP}.   

For a partition  $\lambda\vdash m$, let $\mathsf{GH}_\lambda\subseteq\mathbb{C}[u_1,\ldots,u_m,y_1,\ldots,y_m]$ be the Garsia--Haiman module, the span of all partial derivatives of the polynomial $\Delta_\lambda(u,y)$ of Garsia and Haiman \cite{GH}.
Its slice $M_{\lambda,a}$ of $u$-degree $a$, graded by the order of the $y$-derivatives, is a graded $A_m$-module, on which $x_i$ acts by $\partial/\partial y_i$.
By Haiman's theorem \cite{HaimanJAMS}, $$\sum_aq^a\Frob_t(M_{\lambda,a})=H_\lambda[X;q,t].$$  

\begin{Thm}\label{Thm:C}
Let $\lambda$ be a $k$-bounded partition.  Then every $M_{\lambda,a}$ is $k$-bounded, and thus
$$H_\lambda[X;q,t]
=\sum_{\nu}K^{(k)}_{\nu,\lambda}(q,t)\cdot s^{(k)}_\nu[X;t],\qquad 
K^{(k)}_{\nu,\lambda}(q,t)\in\mathbb{N}[q,t].$$
\end{Thm}

The first part of Theorem \ref{Thm:C} is essentially due to Haiman \cite[Proposition~5.4.2]{Haiman}; see also \cite[\S3.9]{HaimanJAMS}.
The second part of Theorem~\ref{Thm:C}, the $k$-Schur positivity of Macdonald polynomials, follows from the first part and Theorem~\ref{Thm:A}.
It is known that  $s_\lambda^{(k)}$   satisfies  conditions
(i) and (ii) \cite{BMPS}. Theorem \ref{Thm:C} establishes condition (iii)
for $s_\lambda^{(k)}$, thereby giving the first known realization in full generality
of the $k$-Schur program proposed by Lapointe, Lascoux  and Morse \cite{LLM}.

\begin{remark}
Kato \cite[Conjecture~10.1]{KatoCat} conjectured that if a finite-dimensional graded $A_m$-module $M$
and a graded submodule $N\subseteq M$ both admit filtrations by grading
shifts of $k$-Schur modules, then $M/N$ admits such a filtration as well. 
Under this assumption, Kato established the $k$-Schur positivity of $H_\lambda[X;q,t]$ for a   $k$-bounded partition 
\cite[Theorem 11.2 and Corollary 11.10]{KatoCat}. Kato   established \cite[Conjecture 10.1]{KatoCat} when
$m\leq\max\{2k,19\}$ \cite[Theorem 11.1]{KatoCat},
using a theoretical proof for $m\leq2k$ and computer
verification for $m\leq19$.
Instead of filtrations, we will use explicit elements of $A_m$ to detect the $k$-Schur functions in the character of a $k$-bounded module. 
\end{remark}

Finally, we establish the following product positivity conjecture for $k$-Schur functions, recorded in
 \cite[Chapter 2, Section 4.9]{Survey}.

\begin{Thm}\label{Thm:D}
Let $\lambda$ be a $k$-bounded partition, and $\mu$ be a $k'$-bounded partition.
Then
$$s^{(k)}_\lambda s^{(k')}_\mu\in\sum_\nu\mathbb{N}[t]\,s^{(k+k')}_\nu .$$
\end{Thm}

For $\mu=\varnothing$, Theorem \ref{Thm:D} says that $s^{(k)}_\lambda$ is $k''$-Schur positive for every $k''\geq k$, which was proved for $k''=k+1$ with an explicit formula  by Blasiak, Morse, Pun and Summers  \cite[Theorem~2.6]{BMPS}.

\subsection*{Further results}

Our approach also yields  
results of independent interest, which we describe below. 
\begin{enumerate}[(a)]
\item For a $k$-bounded partition $\lambda$, the Catalan module $M_{\Delta^k(\lambda)}(\gamma)$ is the span of all partial derivatives of explicit tensors (Theorem~\ref{thm:derivativeslogon}).
This generalizes the description of Hall--Littlewood modules by Garsia and Procesi \cite{GP}  and Bergeron and Garsia \cite{BG}.

\item 
The skew-linked modules are precisely the Catalan
modules in (a), up to graded isomorphism (Theorem \ref{thm:skew}).
This identification gives a representation-theoretic
refinement of a result of Chueluecha and Morse
\cite[Theorem 3.2.1]{ChMo}.
Consequently, the graded Frobenius characters of
skew-linked modules are Catalan functions, as conjectured
by Chen and Haiman
(see \cite[Corollary~5.4.6]{Chen} and
\cite[\S10]{BMPS}).
In particular, the $k$-Schur module
$S_\nu=M_{\Delta^k(\nu)}(\nu)$ is isomorphic to the
skew-linked module $M_{\nu,(\nu^\omega)'}$,
which proves \cite[Conjecture~4.4.3]{Chen}
(see also \cite[Corollary~4.13]{KatoCat}).

\item The recurrences and the $k$-Schur straightening of Blasiak, Morse, Pun and Summers \cite{BMPS} lift to Catalan complexes.
As a consequence, many Catalan modules, including the Hall--Littlewood modules of $k$-bounded partitions, have filtrations by shifted $k$-Schur modules, indexed by the paths of an explicit graph (Theorem~\ref{thm:lifttomod}).

\item The $k$-Schur modules   have no proper nonzero $k$-bounded submodules (Corollary~\ref{cor:irreducible}).
This proves one half of the conjecture  \cite[Conjecture~5.1.2]{Chen}.
\end{enumerate}

\subsection*{Strategy}
For each partition $\nu$ we construct an element $p_\nu\in A_m$, test modules with the submodule $A_mp_\nu$ of the projective module $P_\nu$, and prove the following.
\begin{enumerate}[(1)]
\item The $k$-Schur modules $S_\nu$ are $k$-bounded (Section~\ref{sec:Skbounded}).
This uses (c) and Springer theory: the projective module $P_\lambda$ is filtered by free families of Hall--Littlewood modules.
\item Orthogonality (Section~\ref{sec:orthogonality}): the space of maps $t^bA_mp_\nu\to t^aS_\lambda$ is one-dimensional if $(\nu,b)=(\lambda,a)$, and zero otherwise.  This uses the socle of $S_\lambda$ and an inequality for $(k+1)$-cores.
\item Vanishing (Section~\ref{sec:vanishing}): $\Ext^i_{A_m}(P_\nu/A_mp_\nu,M)=0$ for $i>0$ and every $k$-bounded module $M$.
We obtain $\Ext^1$ against $k$-Schur modules from (2), and propagate it with the duality of (b) and Springer theory.
\end{enumerate}
By (3), $M\mapsto p_\nu M$ is exact on $k$-bounded modules.
By (2), the formula of Theorem \ref{Thm:A} holds for   $S_\lambda$, hence for   $P_\lambda$ by (1), hence for all $k$-bounded modules.
Theorem~\ref{Thm:B} follows from a generation theorem of Achar \cite{AcharAJ} and a Koszul resolution, Theorem~\ref{Thm:C} from Haiman's work on the isospectral Hilbert scheme \cite{HaimanJAMS}, and Theorem~\ref{Thm:D} from Theorem~\ref{Thm:A},  following \cite{Chen}.
The socles of $k$-Schur modules and geometric versions of the recurrences in (c) also appear in Kato's study of $k$-Schur modules over the current algebra \cite{KatoCat}; our proofs do not rely on \cite{KatoCat}.

After the first version of the present paper
appeared on the arXiv, Kato posted a preprint
\cite{KatoMac} in which he  established
the $k$-Schur positivity of the graded Frobenius
characters of   $k$-bounded modules.
He also obtained the positivity results of
Theorems~\ref{Thm:C} and~\ref{Thm:D}, with a different
normalization of Macdonald polynomials, as well as
the coproduct positivity of $k$-Schur functions.
Both approaches build on the representation-theoretic
framework proposed by Chen and Haiman \cite{Chen}.
The two approaches differ in the construction of the
modules used to extract the $k$-Schur coefficients.

This paper is structured as follows. 
In Section~\ref{sec:prelim}, we  collect  preliminaries on Catalan functions, cores and $k$-bounded modules.
Section \ref{sec:catalanmodules} constructs the Catalan modules and their derivative model, and identifies them with the  skew-linked modules in \cite{Chen}.
Section~\ref{sec:pathwall} constructs the filtrations by $k$-Schur modules.
Section~\ref{sec:proofA} provides a proof of  Theorem~\ref{Thm:A}. In  Section~\ref{sec:proofB}, we finish the proofs of  Theorems \ref{Thm:B}, \ref{Thm:C} and \ref{Thm:D}.

\subsection*{Acknowledgments}
This work is supported by the National Key R\&D Program of China (No. 2024YFA1014700), the National Natural Science Foundation of China (No. 12371329), and the Fundamental Research Funds for the Central Universities (No. 63263094).

\subsection*{AI disclosure}
We used ChatGPT and Claude interactively to understand the framework for proving $k$-Schur positivity proposed by Chen and Haiman in  \cite{Chen}, and as aids in locating the missing pieces of that puzzle.
We also used these tools to help prepare the exposition, the diagrams, and the \LaTeX{} source. 
The description of Catalan modules in terms of Garnir tensors (Definition~\ref{def:Garnirtensor}) was developed entirely by the authors. All AI-assisted material  was reviewed and verified by the authors, who take full responsibility for its content.

\section{Preliminaries}\label{sec:prelim}

In this section, we lay out the necessary terminology and notation used in this paper. 

\subsection{Catalan and $k$-Schur  functions}\label{sec:catalanfunctions}
A partition $\lambda=(\lambda_1\geq \lambda_2\geq \cdots)\vdash m$ of $m$ is a weakly decreasing sequence of nonnegative integers such that $\lambda_1+\lambda_2+\cdots=m$. The length $\ell(\lambda)$ is   the number of positive parts of $\lambda$.  We use $\lambda'$ to denote its conjugate.
For two partitions $\lambda,\mu\vdash m$, write $\lambda\unrhd\mu$ for the dominance order, namely, $\lambda_1+\cdots+\lambda_i\geq \mu_1+\cdots+\mu_i$ for all $i$. We will  use    the same notation $\unrhd$ for vectors in $\mathbb{Z}^\ell$ of the same sum.  A partition $\lambda$ is \emph{$k$-bounded} if $\lambda_1\leq k$.
Let $\epsilon_1,\ldots,\epsilon_\ell$ be the standard basis of $\mathbb{Z}^\ell$.

Symmetric functions are in the variables $X=(x_1,x_2,\ldots)$, with Schur functions $s_\lambda$ and complete homogeneous symmetric functions $h_r$.
For $\lambda\vdash m$, let $L_\lambda$ be the Specht module of $S_m$, so that $L_{(m)}$ is trivial.
For a graded $S_m$-module $M=\bigoplus_bM_b$ with finite-dimensional pieces, the Frobenius characteristic map is 
$$\Frob_t(M)=\sum_bt^b\sum_{\lambda\vdash m}[M_b:L_\lambda]\,s_\lambda .$$
Note that $\Frob_t(\mathbb{C}[x_1,\ldots,x_m]\otimes L_\lambda)=s_\lambda\big[\tfrac{X}{1-t}\big]$ in plethystic notation, where $\deg x_i=1$.

Fix a positive integer $\ell$. 
Let $\Delta_\ell^+=\{(i,j):1\leq i<j\leq\ell\}$, where $(i,j)$ stands for the root $\epsilon_i-\epsilon_j$ and the matrix unit $E_{ij}$.
A \emph{root ideal} is a subset $\Psi\subseteq\Delta_\ell^+$ such that for every $(i,j)\in\Psi$, if $(a,b)\in \Delta_\ell^+$ satisfies $a\leq i$ and $j\leq b$, then  $(a,b)\in\Psi$. The following figure depicts the  root ideal $\Psi=\{(1,3), (1,4), (1,5), (2,4), (2,5), (3,4), (3,5)\}$ in $\Delta_5^+$:
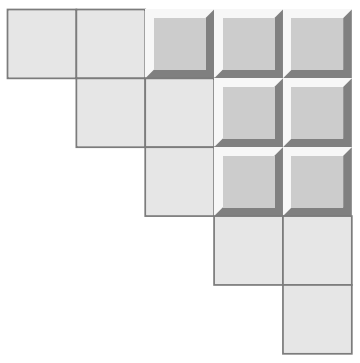
\vspace{5pt}
\[
\scalebox{0.9}{%
\sweeper{%
\O{}\O{}\X{}\X{}\X{}\\
\M{}\O{}\O{}\X{}\X{}\\
\M{}\M{}\O{}\X{}\X{}\\
\M{}\M{}\M{}\O{}\O{}\\
\M{}\M{}\M{}\M{}\O{}
}
}
\]

For $\gamma\in\mathbb{Z}^\ell$, let \[s_\gamma=\det(h_{\gamma_i-i+j})_{1\leq i,j\leq\ell},\] with $h_0=1$ and $h_r=0$ for $r<0$.
For $1\leq i<j\leq \ell$, the \emph{raising operator}
\begin{equation}\label{eq:raising}
R_{ij}\,s_\gamma=s_{\gamma+\epsilon_i-\epsilon_j} 
\end{equation}
acts on the indices, not on the symmetric functions.
Similarly, for  $h_\gamma=h_{\gamma_1}\cdots h_{\gamma_\ell}$, 
\[R_{ij}\, h_\gamma=h_{\gamma+\epsilon_i-\epsilon_j}.\]

\begin{definition}[\cite{Chen,Panyushev,BMPS}]
For a root ideal $\Psi\subseteq\Delta_\ell^+$ and $\gamma\in\mathbb{Z}^\ell$, the \emph{Catalan function} is
$$H(\Psi;\gamma)[X;t]=\prod_{(i,j)\in\Psi}(1-tR_{ij})^{-1}\,s_\gamma .$$
\end{definition}

For $\Psi=\varnothing$, we see that  $H(\varnothing;\gamma)=s_\gamma$, which, combined with  \cite[Corollary 4.8]{BMPS}, gives  
\[s_\gamma=\prod_{1\leq i<j\leq \ell}(1-R_{ij})\, h_\gamma.
\]
When $\Psi=\Delta_\ell^+$ and $\gamma$ is a partition $\lambda$,  we obtain the Hall--Littlewood function $H_\lambda[X;t]=H(\Delta_\ell^+;\lambda)[X;t]$ \cite[Proposition 4.6]{BMPS}.

For a $k$-bounded partition $\lambda$ with $\ell(\lambda)\leq\ell$, let
\begin{equation}\label{eq:fgamma}
f_\lambda(i)=i+k+1-\lambda_i\ \ \text{for $i\geq 1$},\qquad \Delta^k(\lambda)=\{(i,j)\in\Delta_\ell^+:\ j\geq f_\lambda(i)\}.
\end{equation}
Since $f_\lambda$ is strictly increasing, it follows that $\Delta^k(\lambda)$ is a root ideal, which will be called the \emph{$k$-Schur root ideal}. Following \cite[Theorem 2.4]{BMPS}, the $k$-Schur function of $\lambda$ can be defined by \[s^{(k)}_\lambda[X;t]=H(\Delta^k(\lambda);\lambda)[X;t].\]
It should be noted that according to  \cite[Proposition 4.12]{BMPS}, it  does not depend on $\ell$.

\begin{example}
\label{ex:run}
Take $k=2$ and $\ell=3$.
Consider the  $2$-bounded partitions  $(1,1,1)$ and    $(2,1)$. 
It can be directly checked that 
 $\Delta^2(2,1)=\{(1,2),(1,3)\}$ and $\Delta^2(1,1,1)=\{(1,3)\}$.
Note that  $s_\gamma=0$ for $\gamma\in\mathbb{Z}^3$ with  $\gamma_3<0$. Hence we get
$$s^{(2)}_{(1,1,1)}=(1-tR_{13})^{-1}s_{(1,1,1)}=s_{(1,1,1)}+t\,s_{(2,1)}+t^2s_{(3,1,-1)}+\cdots=s_{(1,1,1)}+t\,s_{(2,1)},$$
and similarly $s^{(2)}_{(2,1)}=s_{(2,1)}+t\,s_{(3)}$.
We also compute the Hall--Littlewood function
$$H_{(1,1,1)}[X;t]=H(\Delta_3^+;\lambda)[X;t]=s_{(1,1,1)}+(t+t^2)\,s_{(2,1)}+t^3s_{(3)}=s^{(2)}_{(1,1,1)}+t^2s^{(2)}_{21}$$
which is $2$-Schur positive. This will be further discussed in Section \ref{njd-9j} from the representation-theoretic point of view.
\end{example}

\subsection{Chains and cores}\label{sec:chains}

Fix a $k$-bounded partition $\lambda$.
The map $f_\lambda$ in \eqref{eq:fgamma} is strictly increasing on $\mathbb{Z}_{\geq1}$, with $f_\lambda(i)>i$, and $f_\lambda(i)=i+k+1$ for $i>\ell(\lambda)$.
So it is readily checked that  exactly $k+1$ positive integers are not in its image, say $a_{10}<a_{20}<\cdots<a_{k+1,0}$.
The arrows $i\to f_\lambda(i)$ partition  $\mathbb{Z}_{\geq1}$ into exactly $k+1$  {chains}
\begin{equation}\label{eq:chains}
\left\{\begin{array}{l}
a_{10}\longrightarrow a_{11}\longrightarrow a_{12}\longrightarrow\cdots\\
a_{20}\longrightarrow a_{21}\longrightarrow a_{22}\longrightarrow\cdots\\
\qquad\cdots\\
a_{k+1,0}\longrightarrow a_{k+1,1}\longrightarrow a_{k+1,2}\longrightarrow\cdots
\end{array}\right.,
\end{equation}
where, for $1\leq c\leq k+1$ and $d\geq 0$, $a_{cd}=f_\lambda^d(a_{c0})$. 
If $i=a_{cd}$, we call $c$ the \emph{color} and $d$ the \emph{depth} of $i$, and write $\operatorname{color}_\lambda(i)=c$ and $\operatorname{depth}_\lambda(i)=d$.  Because  $f_\lambda$ is strictly increasing, it is easily seen  that  $a_{cd}<a_{c+1,d}$ for $1\leq c <k+1$.

Fix another partition $\mu$. Define $\theta_\lambda(\mu)\in\mathbb{N}^{k+1}$ by letting 
\[
\theta_\lambda(\mu)_c=\mu_{a_{c0}}+\mu_{a_{c1}}+\mu_{a_{c2}}+\cdots, \ \ 1\leq c\leq k+1.
\]
Recalling that  $a_{cd}<a_{c+1,d}$, $\theta_\lambda(\mu)\in\mathbb{N}^{k+1}$ is a partition of $|\mu|$.
We also define a vector $\rho_\lambda(\mu)$ by setting 
\[
\rho_\lambda(\mu)_i=\mu_i+\mu_{f_\lambda(i)}+\mu_{f_\lambda^2(i)}+\cdots, \ \ i\geq 1.
\]
By descending induction on $i$, one sees that
$$\rho_\lambda(\mu)_i-\rho_\lambda(\mu)_{i+1}=(\mu_i-\mu_{i+1})+\big(\rho_\lambda(\mu)_{f_\lambda(i)}-\rho_\lambda(\mu)_{f_\lambda(i+1)}\big)\geq0,$$
so    $\rho_\lambda(\mu)$ is   a partition. Let $\eta_\lambda(\mu)$ be the partition by setting 
\[
\eta_\lambda(\mu)_i=\rho_\lambda(\mu)_{f_\lambda(i)}=\rho_\lambda(\mu)_i-\mu_i, \ \ i\geq 1. 
\]
So the diagram of  $\eta_\lambda(\mu)$ is  contained  in  that of $\rho_\lambda(\mu)$. 
Write 
\begin{equation}\label{xbj-9-ok}
d_\lambda(\mu)=\sum_{i\geq1}\operatorname{depth}_\lambda(i)\,\mu_i.   
\end{equation}
Noticing that  $i=a_{cd}$ is equal to $f_\lambda^e(j)$ for exactly $d$ pairs $(j,e)$ with $e\geq1$, we have
\begin{equation}\label{eq:etad}
|\eta_\lambda(\mu)|=\sum_j\sum_{e\geq1}\mu_{f^e_\lambda(j)}=\sum_i\operatorname{depth}_\lambda(i)\,\mu_i=d_\lambda(\mu).
\end{equation}

\begin{remark}\label{rmk:steep}
Here are some remarks on the chain decomposition in \eqref{eq:chains} and the construction of the partitions $\theta_\lambda(\mu)$ and $\rho_\lambda(\mu)$. 
\begin{itemize}
    \item The chain construction in \eqref{eq:chains} is closely related to the string construction of M\'esz\'aros, see  \cite[Chapter 2, Section 1.3]{Survey} and \cite[Lemma 2.3]{MS}. The decomposition of the positive integers into $k+1$ chains also appears in the proof of \cite[Lemma A.2]{KatoCat}.

    \item 
    The construction of the partitions $\theta_\lambda(\mu)$
and $\rho_\lambda(\mu)$  is a reformulation 
of the downpath construction of Chueluecha and Morse
\cite[Definition 3.1.3 and Lemma 3.1.7]{ChMo}
for steep root ideals.
     A root ideal is called steep if every nonempty row contains strictly more roots than the row below it. Such root ideals are called shallow by Kato \cite[Definition 3.10]{KatoCat}. Clearly, $\Delta^k(\lambda)$   is steep. Conversely, if $k\geq\ell$, every steep root ideal $\Psi\subseteq\Delta_\ell^+$  is of the form $\Delta^k(\lambda)$, where
\[
\lambda_i=
\begin{cases}
i+k+1-\min\{j:(i,j)\in\Psi\},
&\text{if row }i\text{ is nonempty},\\
0,&\text{otherwise}.
\end{cases}
\]
Suppose that $\ell\geq\max\{\ell(\lambda),\ell(\mu)\}$. The nonempty intersections of the chains in \eqref{eq:chains} with $\{1,2,\ldots, \ell\}$  are precisely the downpaths of $\Delta^k(\lambda)$   starting at their tops \cite [Definitions 5.1--5.2 and Proposition 7.3]{BMPS}. The column shape of the indexed root ideal $(\Delta^k(\lambda),\mu)$   is $\theta_\lambda(\mu)'$, and the outer shape of the corresponding skew-linked diagram is $\rho_\lambda(\mu)$  \cite [Definition 3.1.3 and Lemma 3.1.7]{ChMo}.
\end{itemize}

\end{remark}

For a $k$-bounded partition $\nu$, we use the following abbreviations:
$$\theta_\nu=\theta_\nu(\nu),\qquad\rho_\nu=\rho_\nu(\nu),\qquad\eta_\nu=\eta_\nu(\nu),$$
and we also simply  write 
\begin{equation}\label{x-ngk-0}
  d_\nu=d_\nu(\nu),  
\end{equation}
which, as will be seen in  Remark \ref{rmk-o-0}, is also equal to the number of cells in $\rho_\nu$ of hook length $>k$. 
It follows  from  \cite[Theorem 7]{LMcores}   that  the map $\nu\rightarrow \rho_\nu$ is a bijection from $k$-bounded partitions to $(k+1)$-cores, which will be recalled in  Proposition \ref{prop:core}. 

The \emph{beads} of a partition $\rho$ are the integers
$\beta_i=i-\rho_i$ for $i\geq 1$.
By \cite[I.(1.7)]{Mac}, the non-beads are precisely the
integers $\alpha_j=\rho_j'-j+1$ for $j\geq 1$.
Note that $(i,j)$ is a cell of $\rho$ (in row $i$ and column $j$) if and only if
$\alpha_j>\beta_i$, in which case its hook length is given by
\[
h_\rho(i,j)=\rho_i+\rho_j'-i-j+1=\alpha_j-\beta_i.
\]
It follows that $\rho$ is a \emph{$(k+1)$-core}, that is,
no hook length of $\rho$ is divisible by $k+1$, if and only if
the set of beads is closed under addition of $k+1$.

The following result is due to  Lapointe and Morse \cite[Theorem 7]{LMcores}. We give an alternative proof using the chain decomposition in \eqref{eq:chains}  and the bead description of cores.

\begin{proposition}[\cite{LMcores}]\label{prop:core}
Let $\nu$ be a $k$-bounded partition, and write $\beta^\nu_i=i-(\rho_{\nu})_i$ for $i\geq 1$.  Then $\beta^\nu_{f_\nu(i)}=\beta^\nu_i+k+1$, and $\rho_\nu$ is a $(k+1)$-core whose $i$-th 
row  contains exactly $\nu_i$ cells of hook length $\leq k$. Moreover,  every $(k+1)$-core arises in this way from a unique $k$-bounded partition.
\end{proposition}

\begin{proof}
By the definitions of $\beta^\nu_i$,  $\rho_\nu$ and $f_\nu$, it follows that 
\[\beta^\nu_{f_\nu(i)}-\beta^\nu_i=f_\nu(i)-i-(\rho_\nu)_{f_\nu(i)}+(\rho_\nu)_i=f_\nu(i)-i+\nu_i=k+1,
\]
which is the first assertion, and so  the beads are closed under adding $k+1$. This implies that $\rho_\nu$ is a $(k+1)$-core. The cells in row $i$   of $\rho_\nu$   with hook length at most $k$   correspond to the non-beads in the interval $(\beta^\nu_i,\beta^\nu_i+k+1).$
Since $\beta^\nu_i+k+1=\beta^\nu_{f_\nu(i)}$, the beads in this interval are precisely
$\beta^\nu_{i+1},\ldots,\beta^\nu_{f_\nu(i)-1}.$
Hence the number of such cells is $k-(f_\nu(i)-i-1)=\nu_i.$

Conversely, let $\rho$   be a $(k+1)$-core with beads $\beta_i=i-\rho_i$. Since its beads are closed under adding $k+1$, for each $i\geq1$ there exists a unique positive integer $f(i)$   such that
$\beta_{f(i)}=\beta_i+k+1.$
Define $\nu_i=i+k+1-f(i).$
Since the beads form a strictly increasing sequence of integers, $f$   is strictly increasing and
$i<f(i)\leq i+k+1.$
It follows that $0\leq\nu_i\leq k$   and
$\nu_i-\nu_{i+1}=f(i+1)-f(i)-1\geq0.$
Moreover, $\nu_i=0$  for $i>\ell(\rho)$. Thus $\nu$   is a $k$-bounded partition with $f_\nu=f$. Rewriting the equality $\beta_{f(i)}=\beta_i+k+1$ gives $\rho_i=\nu_i+\rho_{f_\nu(i)}.$
Iterating this identity yields $\rho_i=\nu_i+\nu_{f_\nu(i)}+\nu_{f_\nu^2(i)}+\cdots
=(\rho_{\nu})_i$, and hence
 $\rho=\rho_\nu$. The uniqueness of $\nu$   follows from   that $\nu_i$  is the number of cells in row $i$  of $\rho$   with hook length    $\leq k$.
\end{proof}

\begin{remark}\label{rmk-o-0}
By Proposition \ref{prop:core}, row $i$ of $\rho_\nu$ has $(\rho_{\nu})_i-\nu_i=(\eta_{\nu})_i$ cells of hook length $>k$. So, in view of  \eqref{eq:etad},  the number of  cells in $\rho_\nu$ of hook length $>k$  is equal to $d_\nu$.    
\end{remark}

Since transposition preserves cores and hook lengths, $\rho_\nu'=\rho_{\nu^\omega}$ for a unique $k$-bounded partition $\nu^\omega$, called the \emph{$k$-conjugate} of $\nu$ \cite[Definition 8]{LMcores}.  We will see in Section \ref{sec:skew} that $\nu^\omega=\theta_\nu'$ \cite[Lemma 2.3(1)]{MS}.
In the case when  $k\geq|\nu|$, there is no cell in $\nu$ with hook length $>k$, and so   we have  $\rho_\nu=\theta_\nu=\nu$, $\eta_\nu=\varnothing$, and so $d_\nu=0$ and $\nu^\omega=\nu'$.

\begin{example}
\label{ex:run-chains}
Let $k=2$. 
Consider the $2$-bounded partition  $\nu=(2,1)$. We see that  $f_\nu=(2,4,6,7,8,\ldots)$, and the three chains are $1\to2\to4\to7\to\cdots$, $3\to6\to\cdots$ and $5\to8\to\cdots$. The  initial segments of these  three chains in $\{1,\ldots,8\}$   can be read off from $\Delta^2(\nu)$ for $\ell=8$, as illustrated on the left  in Figure \ref{bouncediag}.
\begin{figure}[hhhh]
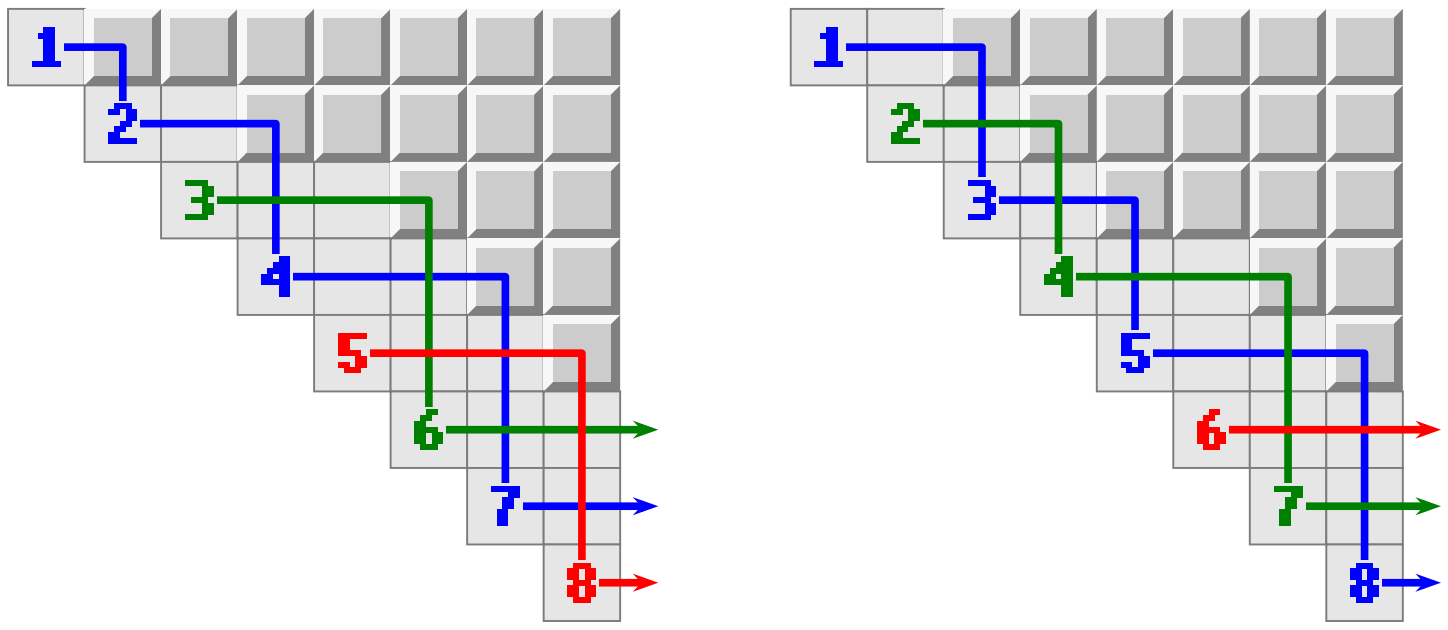

$$
\sweeper{%
\o[1]{1}\X{}\X{}\x{}\x{}\x{}\x{}\x{}\\
\M{}\o[1]{2}\O{}\X{}\x{}\x{}\x{}\x{}\\
\M{}\M{}\o[2]{3}\O{}\O{}\x{}\x{}\x{}\\
\M{}\M{}\M{}\o[1]{4}\O{}\O{}\x{}\x{}\\
\M{}\M{}\M{}\M{}\o[3]{5}\O{}\O{}\x{}\\
\M{}\M{}\M{}\M{}\M{}\o[2]{6}\O{}\O{}\\
\M{}\M{}\M{}\M{}\M{}\M{}\o[1]{7}\O{}\\
\M{}\M{}\M{}\M{}\M{}\M{}\M{}\o[3]{8}
\SweeperPath[color=1]{1}{1}{rdrrddrrrdddrr}
\SweeperPath[color=2]{3}{3}{rrrdddrrr}
\SweeperPath[color=3]{5}{5}{rrrdddr}}
\qquad 
\sweeper{%
\o[1]{1}\o{}\X{}\x{}\x{}\x{}\x{}\x{}\\
\M{}\o[2]{2}\O{}\X{}\x{}\x{}\x{}\x{}\\
\M{}\M{}\o[1]{3}\o{}\X{}\x{}\x{}\x{}\\
\M{}\M{}\M{}\o[2]{4}\O{}\O{}\x{}\x{}\\
\M{}\M{}\M{}\M{}\o[1]{5}\O{}\O{}\x{}\\
\M{}\M{}\M{}\M{}\M{}\o[3]{6}\O{}\O{}\\
\M{}\M{}\M{}\M{}\M{}\M{}\o[2]{7}\O{}\\
\M{}\M{}\M{}\M{}\M{}\M{}\M{}\o[1]{8}
\SweeperPath[color=1]{1}{1}{rrddrrddrrrdddr}
\SweeperPath[color=2]{2}{2}{rrddrrrdddrr}
\SweeperPath[color=3]{6}{6}{rrr}}
$$
\caption{Chains of $2$-bounded partitions $\nu=(2,1)$ and   $\nu=(1,1,1)$.}\label{bouncediag}
\end{figure}
By definition, we have 
  $\theta_\nu=(3)$,   $\rho_\nu=(3,1)$ and $\eta_\nu=(1)$. So we have $d_\nu=1$; indeed, the cell $(1,1)$ of $\rho_\nu=(3,1)$ is the only cell of hook length $>2$. Moreover, we have $\nu^\omega=\theta_\nu'=(1,1,1)$. 

If we consider the $2$-bounded partition  $\nu=(1,1,1)$, then  we have $f_\nu=(3,4,5,7,8,\ldots)$, and the three chains  are $1\to3\to5\to8\to\cdots$, $2\to4\to\cdots$ and $6\to\cdots$. So we have  $\theta_\nu=(2,1)$, $\rho_\nu=(2,1,1)$, $\eta_\nu=(1)$, and so $d_\nu=1$ and $\nu^\omega=\theta_\nu'=(2,1)$.  
\end{example}

\subsection{Young symmetrizers}\label{sec:young}
Let $\lambda\vdash m$. A  {numbering} of $\lambda$ is a bijection
$T$ from the boxes of $\lambda$ to $\{1,\ldots,m\}$.
Let $R_T$ and $C_T$ be the subgroups of $S_m$ consisting of
permutations that preserve the set of entries in each row and
each column of $T$, respectively.
The  {row symmetrizer} and  {column antisymmetrizer}
of $T$ are the elements of $\mathbb{C}[S_m]$ given by
\begin{equation}\label{eq:symmetrizer}
    \operatorname{Sym}_T=\sum_{w\in R_T}w,
    \qquad
    \operatorname{Alt}_T=\sum_{w\in C_T}\operatorname{sgn}(w)\,w.
\end{equation}
The product
$c_T=\operatorname{Sym}_T\operatorname{Alt}_T$
is called the  \emph{Young symmetrizer} associated with $T$.

Let $T_\lambda$ be the numbering obtained by filling the boxes
of $\lambda$ with $1,\ldots,m$ from left to right along each row,
proceeding from top to bottom.
By \cite[Theorem~4.3 and Lemma~4.26]{FH},
$$
e_\lambda=\frac{\dim L_\lambda}{m!}\,c_{T_\lambda}
$$
is a primitive idempotent of $\mathbb{C}[S_m]$ and
$\mathbb{C}[S_m]e_\lambda\simeq L_\lambda$
as left $S_m$-modules.

Let $M=\bigoplus_j M_j$ be a graded $S_m$-module with
finite-dimensional graded pieces.
Evaluation at $e_\lambda$ gives an isomorphism of vector spaces
$$
\operatorname{Hom}_{S_m}(\mathbb{C}[S_m]e_\lambda,M_j)
\xrightarrow{\sim} e_\lambda M_j,
\qquad
\varphi\longmapsto\varphi(e_\lambda).
$$
Since $c_T=w c_{T_\lambda}w^{-1}$ whenever
$T=w\circ T_\lambda$ for some $w\in S_m$, it follows that
for any numbering $T$ of $\lambda$,
$$
\dim\bigl(\operatorname{Sym}_T\operatorname{Alt}_T M_j\bigr)
=\dim(e_\lambda M_j)=[M_j:L_\lambda].
$$

\subsection{$k$-bounded modules}\label{sec:kboundedmodules}

Recall that $A_m$ is the skew group algebra
$$
A_m=\mathbb C[x]\rtimes\mathbb C[S_m],
\qquad
\mathbb C[x]=\mathbb C[x_1,\ldots,x_m],
$$
where $S_m$ acts on $\mathbb C[x]$ by permuting the variables.
Thus $wx_iw^{-1}=x_{w(i)}$ for $w\in S_m$.
We equip $A_m$ with the grading given by $\deg x_i=1$
and $\deg w=0$ for $w\in S_m$.
Throughout, we work in the category of $\mathbb Z$-graded
left $A_m$-modules with degree-preserving morphisms.
All $\operatorname{Hom}$ and $\operatorname{Ext}$ groups
are taken in this category unless otherwise specified.

For a graded module $M$ and $a\in\mathbb{Z}$, let $t^aM$ be the shift with $(t^aM)_b=M_{b-a}$.
We view $L_\lambda$ as a graded $A_m$-module in degree $0$ with $x_i$ acting by $0$, and write 
$$P_\lambda=A_me_\lambda\simeq\mathbb{C}[x]\otimes L_\lambda .$$

Let $\mathfrak m=(x_1,\ldots,x_m)$ and identify
$\mathbb C$ with $\mathbb C[x]/\mathfrak m$.
Let $M$ be a finitely generated graded $A_m$-module.
Since $\mathbb C[S_m]$ is semisimple, the natural projection
$M\to M/\mathfrak mM$ admits a graded $S_m$-equivariant
section. By the graded Nakayama lemma, such a section
induces a surjection
$$
A_m\otimes_{\mathbb C[S_m]}(M/\mathfrak mM)
\twoheadrightarrow M
$$
from a graded projective $A_m$-module.
Repeating this construction for the successive kernels
yields a minimal graded projective resolution
$Q_\bullet$ of $M$.
Since each $Q_i$ is free over $\mathbb C[x]$ and the
differentials of $Q_\bullet$ vanish after tensoring
with $\mathbb C$ over $\mathbb C[x]$, we have
$$
Q_i\simeq A_m\otimes_{\mathbb C[S_m]}
\operatorname{Tor}_i^{\mathbb C[x]}(\mathbb C,M).
$$
By Hilbert's syzygy theorem
\cite[Corollary 19.7]{Eisenbud},
the resolution has length at most $m$.
We call a partition $\lambda\vdash m$ a \emph{label}
of $M$ if $L_\lambda$ occurs in
$\operatorname{Tor}_i^{\mathbb C[x]}(\mathbb C,M)$
for some $i\geq 0$.

\begin{definition}[$k$-bounded modules {\cite[Definition 5.1.1]{Chen}}]\label{def:kbounded}
A finitely generated graded $A_m$-module is \emph{$k$-bounded} if it has a finite resolution by finite direct sums of modules $t^aP_\lambda$ with $a\in\mathbb{Z}$ and $\lambda_1\leq k$.
\end{definition}

\begin{lemma}\label{lem:kbounded}
A finitely generated graded module is $k$-bounded if and only if all its labels are $k$-bounded.
In a short exact sequence of finitely generated graded modules, if two terms are $k$-bounded, so is the third.
\end{lemma}
\begin{proof}
If all the labels of $M$ are $k$-bounded, then the
description of its minimal graded projective resolution
shows that $M$ is $k$-bounded.
Conversely, suppose that $M$ is $k$-bounded and let
$Q_\bullet$ be a resolution as in Definition \ref{def:kbounded}.
Since each $Q_i$ is free over $\mathbb C[x]$ and
$\mathbb C\otimes_{\mathbb C[x]}t^aP_\lambda
\simeq t^aL_\lambda,$
every irreducible constituent of the homology of
$\mathbb C\otimes_{\mathbb C[x]}Q_\bullet$ is indexed
by a $k$-bounded partition. Hence all the labels of $M$
are $k$-bounded.
The second assertion follows from the first one and
the $S_m$-equivariant long exact sequence of
$\operatorname{Tor}$.
\end{proof}

The same argument applies to any set of partitions
of $m$ in place of the set of $k$-bounded partitions.
Moreover, taking the alternating sum of the graded
Frobenius characters of the terms of a resolution
as in Definition \ref{def:kbounded}, we see that
$\operatorname{Frob}_t(M)$ is a
$\mathbb Z[t,t^{-1}]$-linear combination of
$s_\lambda\left[\frac{X}{1-t}\right]$
with $\lambda_1\leq k$ whenever $M$ is $k$-bounded.

We call a bounded complex of finitely generated graded
$A_m$-modules \emph{$k$-bounded} if it lies in the smallest
triangulated subcategory of the bounded derived category
of finitely generated graded $A_m$-modules that contains
all $t^aP_\lambda$ with $a\in\mathbb Z$ and
$\lambda_1\leq k$ and is closed under direct summands. 
A finitely generated graded $A_m$-module $M$ is
$k$-bounded if and only if it is $k$-bounded when
regarded as a complex concentrated in degree $0$.
Indeed, the forward implication follows immediately
from  Definition \ref{def:kbounded}. For the converse, observe that
$\mathbb C\otimes_{\mathbb C[x]}^{\mathbf L}
t^aP_\lambda\simeq t^aL_\lambda.$
The property that all irreducible constituents of the
cohomology of a complex of graded $S_m$-modules are
indexed by $k$-bounded partitions is preserved under
cohomological shifts, mapping cones and direct summands.
It follows that all irreducible constituents of
$$
H^{-i}\left(
\mathbb C\otimes_{\mathbb C[x]}^{\mathbf L}M
\right)
\simeq \operatorname{Tor}_i^{\mathbb C[x]}(\mathbb C,M)
$$
are indexed by $k$-bounded partitions.
Thus $M$ is $k$-bounded by Lemma \ref{lem:kbounded}.

For a graded module $M$ with finite-dimensional graded pieces, let $M^\vee=\bigoplus_b(M_{-b})^*$ be its graded dual, on which $x_i$ acts by the transpose of $x_i$ and $w\in S_m$ by the transpose of $w^{-1}$, and write 
$$\mathbb{D}M=\operatorname{sgn}\otimes M^\vee .$$
Then $\mathbb{D}$ is an exact contravariant functor satisfying
$$
\mathbb{D}^2M\simeq M,\qquad
\mathbb{D}(t^aM)\simeq t^{-a}\mathbb{D}M,\qquad
\mathbb{D}L_\lambda\simeq L_{\lambda'}.
$$
The modules $P_\lambda^\vee$ are co-free over
$\mathbb C[x]$ in the sense of  
\cite[Definition~4.1.4]{Chen}.
Since Specht modules are self-dual, we fix an
$S_m$-equivariant isomorphism
$L_\lambda^*\simeq L_\lambda$ for each $\lambda\vdash m$.
As $P_\lambda\simeq
A_m\otimes_{\mathbb C[S_m]}L_\lambda$,
the module $t^aP_\lambda^\vee$ is coinduced from
$L_\lambda$ placed in degree $a$.
More precisely, for every graded $A_m$-module $M$,
restriction to the degree $a$ component gives a
natural isomorphism
\begin{equation}\label{eq:injective}
\operatorname{Hom}_{A_m}(M,t^aP_\lambda^\vee)
\simeq
\operatorname{Hom}_{S_m}(M_a,L_\lambda^*)
\simeq
\operatorname{Hom}_{S_m}(M_a,L_\lambda).
\end{equation}
Indeed, given an $S_m$-equivariant map
$\varphi\colon M_a\to L_\lambda^*$, its unique extension
to a graded $A_m$-module homomorphism
$\widetilde{\varphi}\colon M\to t^aP_\lambda^\vee$
is given by
$\widetilde{\varphi}(v)(f\otimes u)
=\varphi(fv)(u),$
where $v\in M_b$, $f\in\mathbb C[x]_{a-b}$ and
$u\in L_\lambda$.
Since taking graded components is exact and
$\mathbb C[S_m]$ is semisimple, it follows that
$t^aP_\lambda^\vee$ and
$t^aDP_\lambda\simeq t^aP_{\lambda'}^\vee$
are injective in the category of graded $A_m$-modules.

\section{Catalan complexes and Catalan modules}
\label{sec:catalanmodules}

In this section, we give a representation-theoretic interpretation
of Catalan functions. For each root ideal $\Psi\subseteq\Delta_\ell^+$
and each weight $\gamma\in\mathbb{Z}^\ell$ with $|\gamma|=m$,
we construct a complex $C_\Psi(\gamma)$ of graded $A_m$-modules
whose graded Euler character  is $H(\Psi;\gamma)$.
We call the zeroth cohomology
$M_\Psi(\gamma)=H^0C_\Psi(\gamma)$ the  {Catalan module}.
When $\gamma$ is a partition, it follows from a vanishing
theorem of Kato \cite{Kato} that $C_\Psi(\gamma)$ has
cohomology only in degree $0$.

Before giving the general construction, we present an explicit
description  for the Catalan modules associated with $k$-Schur root ideals.
Let $\lambda$ be a $k$-bounded partition and $\mu\vdash m$
a partition, both with at most $\ell$ parts.
We realize $M_{\Delta^k(\lambda)}(\mu)$ as the span of all partial
derivatives of a family of tensors, which we call
\emph{Garnir tensors}.

Recall from Section~\ref{sec:chains} that $\mathbb{Z}_{\geq1}$ splits into exactly $k+1$ chains \eqref{eq:chains}, with $a_{c,d+1}=f_\lambda(a_{cd})$, and that $i=a_{cd}$ has color $c$ and depth $d$.
Let $\mathbb{U}=\mathbb{C}^{k+1}$, with standard basis $\mathbf{u}_1,\ldots,\mathbf{u}_{k+1}$.

\begin{definition}
\label{def:Garnirtensor}
Let $T$ be a numbering of $\mu$.
For each $1\leq r\leq m$, let $i_r$ be the row index
of the box of $T$ containing $r$, and set
$$
c_r=\operatorname{color}_\lambda(i_r),
\qquad
d_r=\operatorname{depth}_\lambda(i_r).
$$
The \emph{Garnir tensor} associated with $T$ is defined by
$$
g_{\lambda,T}(y)
=\operatorname{Alt}_T\big(
y_1^{d_1}\mathbf{u}_{c_1}\otimes\cdots\otimes
y_m^{d_m}\mathbf{u}_{c_m}\big)
\in\mathbb{U}^{\otimes m}[y_1,\ldots,y_m],
$$
where the column antisymmetrizer $\operatorname{Alt}_T$
in \eqref{eq:symmetrizer} acts by simultaneously permuting
the tensor factors and the variables.
As $T$ ranges over all numberings of $\mu$, the resulting
tensors are called the \emph{Garnir tensors of $\mu$}
with respect to $\lambda$.
\end{definition}

Since row $i$ of $T$ contains exactly $\mu_i$ entries,
we have
$$
\sum_{r=1}^m d_r
=\sum_{i\geq1}\operatorname{depth}_\lambda(i)\mu_i
=d_\lambda(\mu).
$$
Thus all Garnir tensors of $\mu$ are homogeneous of
total degree $d_\lambda(\mu)$ in the variables
$y_1,\ldots,y_m$.
Throughout, we grade a span of partial derivatives of homogeneous polynomials by the {order} of the derivatives: a derivative of order $j$ of a polynomial of degree $d$ has degree $j$ (and polynomial degree $d-j$).
So $\partial/\partial y_i$ raises the degree by $1$, and the derivatives of the Garnir tensors of $\mu$ live in degrees $0,\ldots,d_\lambda(\mu)$.

\begin{theorem}\label{thm:derivativeslogon}
Let $\lambda$ be a $k$-bounded partition and $\mu\vdash m$ a partition, both with at most $\ell$ parts.
The span of all partial derivatives of the Garnir tensors of $\mu$ has graded Frobenius character $H(\Delta^k(\lambda);\mu)$.
\end{theorem}

We prove Theorem \ref{thm:derivativeslogon} in Section \ref{njd-9j}.
In fact, it will be shown in Theorem \ref{thm:derimod} that  the Catalan module $M_{\Delta^k(\lambda)}(\mu)$ is isomorphic to this space as a graded $A_m$-module, where $S_m$ permutes tensor factors and variables simultaneously and $x_i$ acts by $\partial/\partial y_i$. Then the character formula follows from Corollary \ref{coro:surj}.

The following examples recover the Schur and Hall--Littlewood constructions.

\begin{example}
Let $\lambda=(0,\ldots,0)$ and $k\geq\ell-1$.
Then $\Delta^k(\lambda)=\varnothing$, and hence
$H(\Delta^k(\lambda);\mu)=s_\mu$.
Since $f_\lambda(i)=i+k+1$, we have $\operatorname{color}_\lambda(i)=i$ and $\operatorname{depth}_\lambda(i)=0$ for $1\leq i\leq\ell$. 
Thus, for a numbering $T$ of $\mu$, the Garnir tensor
reduces to
$$
g_{\lambda,T}(y)
=\operatorname{Alt}_T\big(
\mathbf{u}_{i_1}\otimes\cdots\otimes\mathbf{u}_{i_m}
\big),
$$
where $i_r$ is the row index of the box of $T$
containing $r$.
As $T$ ranges over all numberings of $\mu$, these
constant tensors span a copy of the Specht module
$L_\mu$ concentrated in degree $0$.
\end{example}

\begin{example}\label{ex:Garnirpoly}
Let $\lambda=(k^\ell)$.
Then $\Delta^k(\lambda)=\Delta_\ell^+$, and hence
$H(\Delta^k(\lambda);\mu)=H_\mu[X;t]$
is the Hall--Littlewood function.
Since $f_\lambda(i)=i+1$ for $1\leq i\leq\ell$,
the integers $1,\ldots,\ell$ lie in the same chain, and $\operatorname{color}_\lambda(i)=1$, $\operatorname{depth}_\lambda(i)=i-1$ for $1\leq i\leq\ell$. 
Thus, for a numbering $T$ of $\mu$, the Garnir tensor
takes the form $g_{\lambda,T}(y)=g_T(y)\,\mathbf{u}_1^{\otimes m}.$
Since $\operatorname{Alt}_T$ antisymmetrizes the variables
within each column of $T$ independently, we have
$$
\begin{aligned}
g_T(y)
=\prod_{s=1}^{\mu_1}
\det\bigl(y_{T(i,s)}^{j-1}\bigr)_{1\leq i,j\leq\mu'_s}=\prod_{s=1}^{\mu_1}
\prod_{1\leq i<j\leq\mu'_s}
\bigl(y_{T(j,s)}-y_{T(i,s)}\bigr).
\end{aligned}
$$
The polynomial $g_T(y)$ is known as the
\emph{Garnir polynomial} associated with $T$ \cite{GH}.
Thus, in this case, Theorem \ref{thm:derivativeslogon}
recovers the classical realization of the Hall--Littlewood
function $H_\mu[X;t]$ as the graded Frobenius character
of the span of all partial derivatives of the Garnir
polynomials of shape $\mu$, graded by the order of
differentiation \cite{GP,BG}.
\end{example}

\subsection{Catalan complexes and modules}
Let $G=GL_\ell$, $B$ its upper triangular Borel subgroup, $U$ the unipotent radical of $B$, and $\mathfrak{n}=\operatorname{Lie}(U)$.
Weights are taken with respect to the diagonal torus of $G$.
Recall that for a Lie algebra $\mathfrak{g}$ and a $\mathfrak{g}$-module $V$, the cohomology $H^\bullet(\mathfrak{g},V)$, whose degree $0$ part is $V^{\mathfrak{g}}$, is computed by the Chevalley--Eilenberg complex $CE^p(\mathfrak{g},V)=\Hom_{\mathbb{C}}(\bigwedge^p\mathfrak{g},V)$ \cite[\S7.7]{Weibel}.

For a root ideal $\Psi\subseteq\Delta_\ell^+$, we define the ideal
$$\mathfrak{n}_\Psi=\operatorname{span}(E_{ij}:(i,j)\in\Psi)\trianglelefteq\mathfrak{n}.$$
Its coordinate ring is $\mathbb{C}[\mathfrak{n}_\Psi]=\operatorname{Sym}^*(\mathfrak{n}_\Psi^*)=\mathbb{C}[z_{ij}:(i,j)\in\Psi]$.
Let $\mathbb{V}=\mathbb{C}^\ell$ be the natural representation of $\mathfrak{gl}_\ell$, with standard basis $\mathbf{e}_1,\ldots,\mathbf{e}_\ell$.
The space of regular maps from $\mathfrak{n}_\Psi$ to $\mathbb{V}^{\otimes m}$ is
$$\operatorname{Map}(\mathfrak{n}_\Psi,\mathbb{V}^{\otimes m})=\mathbb{V}^{\otimes m}\otimes\mathbb{C}[\mathfrak{n}_\Psi]=\mathbb{V}^{\otimes m}[z_{ij}:(i,j)\in\Psi].$$
It is a graded $S_m$-module: $S_m$ permutes the tensor factors, and the grading is the degree of polynomials.
Let us extend it to a graded $A_m$-module by requiring that $x_r$ acts by
$$\sum_{(i,j)\in\Psi}z_{ij}(\cdots1\otimes E_{ij}\otimes1\cdots),$$
where $E_{ij}$ appears at the $r$-th factor; that is, $x_r$ multiplies a map by the tautological matrix acting on the $r$-th factor.
This defines a graded $A_m$-module structure on
$\operatorname{Map}(\mathfrak{n}_\Psi,\mathbb{V}^{\otimes m})$.
The action of $A_m$ commutes with the action of $B$ given by
$$
(b\cdot F)(Z)=b^{\otimes m}F(b^{-1}Zb),
\qquad b\in B,\quad Z\in\mathfrak{n}_\Psi.
$$
Consequently, the Chevalley--Eilenberg differential is
$A_m$-linear and preserves both the polynomial degree
and the weights of the diagonal torus.
For a representation $W$ of the diagonal torus, we denote
by $W_\gamma$ its weight space of weight $\gamma$.

\begin{definition}\label{def:Catalancomp}
Let $\Psi\subseteq\Delta_\ell^+$ be a root ideal and let
$\gamma\in\mathbb{Z}^\ell$ with $|\gamma|=m$.
We define the \emph{Catalan complex} associated with 
$(\Psi,\gamma)$ to be the complex of graded $A_m$-modules
$$
C_\Psi(\gamma)=
\left(
CE^\bullet\left(\mathfrak{n},
\operatorname{Map}(\mathfrak{n}_\Psi,\mathbb{V}^{\otimes m})
\right)
\right)_\gamma.
$$
We call its zeroth cohomology
$$
M_\Psi(\gamma)
=H^0C_\Psi(\gamma)
=\left(
\operatorname{Map}(\mathfrak{n}_\Psi,\mathbb{V}^{\otimes m})
^{\mathfrak{n}}
\right)_\gamma
$$
the \emph{Catalan module} associated with $(\Psi,\gamma)$.
For a partition $\mu\vdash m$  with $\ell(\mu)\leq\ell$, we call $K_\mu=M_{\Delta_\ell^+}(\mu)$ the 
\emph{Hall--Littlewood module}, and if $\mu$ is $k$-bounded, we call
$S_\mu=M_{\Delta^k(\mu)}(\mu)$ the 
\emph{$k$-Schur module}.
\end{definition}

As a graded $S_m$-module, the $p$-th term of the 
Catalan complex is
$$
C^p_\Psi(\gamma)=
\left(
\mathbb{V}^{\otimes m}\otimes
\mathbb{C}[\mathfrak{n}_\Psi]\otimes
\bigwedge^p\mathfrak{n}^*
\right)_\gamma,
$$
where $\bigwedge^p\mathfrak{n}^*$ is placed in 
internal degree $0$.
Each term is finite-dimensional. Indeed, the linear functional
$\alpha\mapsto\sum_{i=1}^\ell i\alpha_i$
takes the positive value $j-i$ on the weight
$\epsilon_j-\epsilon_i$ of each variable $z_{ij}$.
Hence only finitely many monomials in
$\mathbb{C}[\mathfrak{n}_\Psi]$ have any given weight.

\begin{proposition}\label{lem:euler}
For a root ideal $\Psi\subseteq\Delta_\ell^+$and 
$\gamma\in\mathbb{Z}^\ell$ with $|\gamma|=m$, we have 
$$
\sum_{p\geq0}(-1)^p\Frob_t(C^p_\Psi(\gamma))
=H(\Psi;\gamma).
$$
\end{proposition}

\begin{proof}
For $\alpha\in\mathbb{Z}_{\geq0}^\ell$ with $|\alpha|=m$,
the weight space $(\mathbb{V}^{\otimes m})_\alpha$
has a basis consisting of all pure tensors in the standard
basis vectors in which $\mathbf{e}_i$ occurs exactly
$\alpha_i$ times for each $i$.
Thus, as an $S_m$-module,
$$
(\mathbb{V}^{\otimes m})_\alpha
\simeq
\operatorname{Ind}_{S_{\alpha_1}\times\cdots\times
S_{\alpha_\ell}}^{S_m}\mathbb{C}_{\rm triv},
$$
whose Frobenius character is $h_\alpha$.
For $(i,j)\in\Psi$, the coordinate $z_{ij}$ has
degree $1$ and weight $\epsilon_j-\epsilon_i$.
For $(i,j)\in\Delta_\ell^+$, the basis vector of
$\mathfrak{n}^*$ dual to $E_{ij}$ has the same weight
and internal degree $0$.
Writing $e^\alpha$ for the formal character of weight
$\alpha$ and taking the graded character of
$\mathbb{C}[\mathfrak{n}_\Psi]$ and the alternating
character of $\bigwedge^\bullet\mathfrak{n}^*$, we obtain
$$
\sum_{\substack{\gamma\in\mathbb{Z}^\ell\\|\gamma|=m}}
e^\gamma\sum_{p\geq0}(-1)^p\Frob_t(C^p_\Psi(\gamma))
=
\frac{\prod_{1\leq i<j\leq\ell}
(1-e^{\epsilon_j-\epsilon_i})}
{\prod_{(i,j)\in\Psi}
(1-t\,e^{\epsilon_j-\epsilon_i})}
\sum_{\substack{\alpha\in\mathbb{Z}_{\geq0}^\ell\\
|\alpha|=m}}h_\alpha e^\alpha.
$$
Observe that
$$
[e^\gamma]\left(
e^{\epsilon_j-\epsilon_i}
\sum_{\substack{\alpha\in\mathbb{Z}_{\geq0}^\ell\\
|\alpha|=m}}h_\alpha e^\alpha
\right)
=h_{\gamma+\epsilon_i-\epsilon_j}
=R_{ij}h_\gamma.
$$
Thus, extracting the coefficient of $e^\gamma$
and using the raising operators introduced in
Section~\ref{sec:catalanfunctions}, we obtain
$$
\sum_{p\geq0}(-1)^p\Frob_t(C^p_\Psi(\gamma))
=\frac{\prod_{1\leq i<j\leq\ell}(1-R_{ij})}
{\prod_{(i,j)\in\Psi}(1-tR_{ij})}\,h_\gamma
=\prod_{(i,j)\in\Psi}(1-tR_{ij})^{-1}s_\gamma=H(\Psi;\gamma).
\qedhere
$$
\end{proof}

\subsection{The geometric model}\label{sec:geomodel}

Consider the vector bundle
$$
E_\Psi=G\times_B\mathfrak{n}_\Psi\longrightarrow G/B.
$$
We identify each weight $\gamma\in\mathbb{Z}^\ell$
with the character of $B$ given by $b\mapsto b_{11}^{\gamma_1}\cdots b_{\ell\ell}^{\gamma_\ell}.$
Recall that $\gamma$ is \emph{dominant} if
$\gamma_1\geq\cdots\geq\gamma_\ell$ and
\emph{strictly dominant} if
$\gamma_1>\cdots>\gamma_\ell$.
Let $\mathbb{C}_{-\gamma}$ denote the one-dimensional
$B$-module of weight $-\gamma$, and let
$\mathcal{O}(\gamma)$ be the line bundle on $G/B$
with total space $G\times_B\mathbb{C}_{-\gamma}$.
With this convention, $\mathcal{O}(\gamma)$ is ample
if and only if $\gamma$ is strictly dominant.
We use the same notation for its pullback to $E_\Psi$.

\begin{theorem}\label{thm:Catandcot}
Let $\Psi\subseteq\Delta_\ell^+$ be a root ideal and let
$\gamma\in\mathbb{Z}^\ell$ with $|\gamma|=m$.
There is a natural isomorphism in the derived category
of graded $A_m$-modules
$$
C_\Psi(\gamma)\simeq
\left(
R\Gamma(E_\Psi,\mathcal{O}(\gamma))
\otimes\mathbb{V}^{\otimes m}
\right)^G.
$$
On the right-hand side, the grading is given by the
polynomial degree along the fibers of $E_\Psi\to G/B$,
$S_m$ permutes the tensor factors, and $x_r$ acts on
the $r$-th tensor factor by the tautological matrix
$$
E_\Psi\longrightarrow\operatorname{End}(\mathbb{V}),
\qquad [g,Z]\longmapsto gZg^{-1}.
$$
\end{theorem}

\begin{proof}
Let $T$ be the diagonal torus of $G$, and let
$\pi:E_\Psi\to G/B$ be the bundle projection.
Set
$$
M=\operatorname{Map}(\mathfrak{n}_\Psi,
\mathbb{V}^{\otimes m})\otimes\mathbb{C}_{-\gamma}.
$$
All induction and $\Hom$ functors below are taken in
the categories of rational representations, one
polynomial degree at a time.

Since $\pi$ is affine, we have
$$
R\Gamma(E_\Psi,\mathcal{O}(\gamma))
\simeq
R\Gamma(G/B,\pi_*\mathcal{O}(\gamma)).
$$
The $G$-equivariant sheaf $\pi_*\mathcal{O}(\gamma)$
on $G/B$ is associated with the $B$-module
$\mathbb{C}[\mathfrak{n}_\Psi]\otimes
\mathbb{C}_{-\gamma}$.
Thus, by the projection formula and the geometric
realization of derived induction, we obtain
$$
R\Gamma(E_\Psi,\mathcal{O}(\gamma))
\otimes\mathbb{V}^{\otimes m}
\simeq R\operatorname{Ind}_B^G M.
$$
Since restriction from $G$ to $B$ is exact, its right
adjoint $\operatorname{Ind}_B^G$ preserves injectives.
By derived adjunction and the exactness of taking
$G$-invariants, we have
$$
\begin{aligned}
\big(R\operatorname{Ind}_B^G M\big)^G
\simeq R\Hom_G\big(\mathbb{C}_{\rm triv},
R\operatorname{Ind}_B^G M\big)\simeq R\Hom_B(\mathbb{C}_{\rm triv},M).
\end{aligned}
$$
Since $B=U\rtimes T$ and taking $T$-invariants is exact,
we have
$$
R\Hom_B(\mathbb{C}_{\rm triv},M)
\simeq
\big(R\Hom_U(\mathbb{C}_{\rm triv},M)\big)^T.
$$
As $U$ is unipotent, the comparison between rational
group cohomology and Lie algebra cohomology
\cite[Theorem~5.1]{Hochschild} yields a natural
$T$-equivariant quasi-isomorphism from the complex
of rational $U$-cochains with coefficients in $M$
to $CE^\bullet(\mathfrak{n},M)$.
Consequently,
$$
R\Hom_B(\mathbb{C}_{\rm triv},M)
\simeq CE^\bullet(\mathfrak{n},M)^T.
$$
Because $\mathbb{C}_{-\gamma}$ is trivial as an
$\mathfrak{n}$-module, we obtain
$$
\begin{aligned}
CE^\bullet(\mathfrak{n},M)^T
&\simeq
\left(
CE^\bullet\left(\mathfrak{n},
\operatorname{Map}(\mathfrak{n}_\Psi,
\mathbb{V}^{\otimes m})\right)
\otimes\mathbb{C}_{-\gamma}
\right)^T\\
&\simeq
\left(
CE^\bullet\left(\mathfrak{n},
\operatorname{Map}(\mathfrak{n}_\Psi,
\mathbb{V}^{\otimes m})\right)
\right)_\gamma=C_\Psi(\gamma).
\end{aligned}
$$
Under the geometric realization of induction, the
action of $Z$ on the $r$-th tensor factor over
$\mathfrak{n}_\Psi$ corresponds to the action of
$gZg^{-1}$ on the same factor at $[g,Z]\in E_\Psi$.
All subsequent comparisons are natural in the
coefficient module and hence commute with the tensor
permutations and the operators $x_r$.
Thus the resulting isomorphism respects the graded
$A_m$-module structures.
\end{proof}

To determine the cohomology of the Catalan complex
$C_\Psi(\gamma)$ when $\gamma$ is dominant, we combine
Theorem \ref{thm:Catandcot} with the following results
of Kato \cite{Kato}.

\begin{theorem}[Kato {\cite[Theorem~A and Corollary~D]{Kato}}]
\label{thm:Kato}
Let $\Psi\subseteq\Delta_\ell^+$ be a root ideal and let
$\gamma\in\mathbb{Z}^\ell$ be a dominant weight.
Then
$$
H^i(E_\Psi,\mathcal{O}(\gamma))=0
\qquad\text{for all }i>0.
$$
Moreover, for any root ideal $\Phi\subseteq\Psi$,
the restriction map
$$
H^0(E_\Psi,\mathcal{O}(\gamma))
\longrightarrow H^0(E_\Phi,\mathcal{O}(\gamma))
$$
is surjective.
\end{theorem}

Kato stated both results for partitions.
For an arbitrary dominant weight $\gamma$, choose
a nonnegative integer $r$ such that
$\lambda=\gamma+r(1,\ldots,1)$ is a partition.
Since $\mathcal{O}(\lambda)
\simeq\mathcal{O}(\gamma)\otimes\det^{-r}$
as $G$-equivariant line bundles, both assertions follow
from the case of partitions.

The vanishing assertion in Theorem \ref{thm:Kato}
has been studied extensively.
When $\Psi=\varnothing$, it follows from the
Borel--Weil--Bott theorem \cite{Bott}.
When $\Psi=\Delta_\ell^+$, we have $E_\Psi=T^*(G/B)$.
In this case, Hesselink \cite{Hesselink} proved the
vanishing for the structure sheaf, and Broer \cite{Broer}
established a necessary and sufficient condition for
the vanishing in characteristic zero.
For related results in positive characteristic,
see \cite{AJ,KLT}.
Shimozono and Weyman \cite{SW} studied the parabolic
case, and Panyushev \cite{Panyushev} proved the vanishing
under an explicit dominance condition depending on $\Psi$.
The vanishing assertion for arbitrary root ideals,
known as the Chen--Haiman vanishing conjecture,
was formulated in \cite[Conjecture 5.4.3(2)]{Chen}
and proved by Kato \cite[Theorem A]{Kato}.

Combining Proposition \ref{lem:euler} with
Theorems \ref{thm:Catandcot} and \ref{thm:Kato},
we obtain the following corollary.
In particular, it recovers the Schur positivity of
Catalan functions indexed by partitions, previously
established by Blasiak, Morse and Pun
\cite[Theorem 2.18]{BMP} using Demazure crystals.

\begin{corollary}\label{coro:surj}
Let $\Psi\subseteq\Delta_\ell^+$ be a root ideal and let
$\gamma\in\mathbb{Z}^\ell$ be a dominant weight with
$|\gamma|=m$.
Then $C_\Psi(\gamma)$ has cohomology only in degree $0$,
and
$$
\Frob_t(M_\Psi(\gamma))=H(\Psi;\gamma).
$$
Moreover, for any root ideal $\Phi\subseteq\Psi$,
restriction induces a surjective homomorphism of
graded $A_m$-modules
\begin{equation}\label{eq:suronCatalanmodule}
M_\Psi(\gamma)\twoheadrightarrow M_\Phi(\gamma).
\end{equation}
\end{corollary}

\begin{proof}
Since $G$ is reductive, taking $G$-invariants is exact.
Thus, by Theorem \ref{thm:Catandcot}, we have
$$
H^iC_\Psi(\gamma)
\simeq
\left(
H^i(E_\Psi,\mathcal{O}(\gamma))
\otimes\mathbb{V}^{\otimes m}
\right)^G.
$$
It follows from Theorem \ref{thm:Kato} that
$H^iC_\Psi(\gamma)=0$ for all $i>0$.
Hence, by the Euler--Poincar\'e principle and
Proposition~\ref{lem:euler}, we obtain
$$
\Frob_t(M_\Psi(\gamma))
=\sum_{p\geq0}(-1)^p\Frob_t(C^p_\Psi(\gamma))
=H(\Psi;\gamma).
$$

For $\Phi\subseteq\Psi$, tensoring the surjection
in Theorem \ref{thm:Kato} with $\mathbb{V}^{\otimes m}$
and taking $G$-invariants yields the surjection
\eqref{eq:suronCatalanmodule} by the naturality of
the isomorphism in Theorem \ref{thm:Catandcot}.
Since restriction preserves the polynomial degree
and commutes with the tensor permutations and the
action of the tautological matrix on each tensor factor,
this is a homomorphism of graded $A_m$-modules.
\end{proof}

\begin{remark}
For a partition $\mu\vdash m$ with $\ell(\mu)\leq\ell$,
the Catalan module $M_\Psi(\mu)$ coincides with the
graded $A_m$-module $Q_{\mathfrak{n}_\Psi,\mu}$
considered by Kato \cite[Lemma 2.5]{KatoMac}.
Via Schur--Weyl duality, Kato relates this module to
the polynomial part of $H^0(E_\Psi,\mathcal{O}(\mu))$,
viewed as a module over the current algebra
$\mathfrak{gl}_\ell[z]$.
\end{remark}

\subsection{The derivative model}\label{njd-9j}
Throughout this subsection, $\Psi=\Delta^k(\lambda)$ for a $k$-bounded partition $\lambda$ with $\ell(\lambda)\leq\ell$.
Recall that  $f_\lambda(i)=i+k+1-\lambda_i$, and let
$$J=\sum_{1\leq i\leq\ell,\ f_\lambda(i)\leq\ell}E_{i,f_\lambda(i)}\in\mathfrak{n}_\Psi .$$
Let us equip $\mathbb{V}^{\otimes m}$ with the structure of an $A_m$-module, with $S_m$ permuting the tensor factors and $x_r$ acting by $J$ on the $r$-th factor.

\begin{lemma}\label{lem:ev}
Let $\mu\vdash m$ be a partition with $\ell(\mu)\leq\ell$.
The evaluation map
$$M_\Psi(\mu)\longrightarrow\mathbb{V}^{\otimes m},\qquad F\longmapsto F(J),$$
is an injective $A_m$-morphism.
\end{lemma}
\begin{proof}
For $(i,j)\in\Psi$, strict increase of $f_\lambda$ gives
$$[E_{f_\lambda(i),j},J]=E_{f_\lambda(i),f_\lambda(j)}-E_{ij},$$
where the first term is absent if $f_\lambda(j)>\ell$.
The first term, when present, lies in $\mathfrak{n}_\Psi$ and has column $f_\lambda(j)>j$; descending induction on $j$ gives $[\mathfrak{b},J]=\mathfrak{n}_\Psi$, so $B\cdot J$ is dense in $\mathfrak{n}_\Psi$.
The elements of $M_\Psi(\mu)$ are $U$-invariant of weight $\mu$, so they are determined by their values on $B\cdot J$, and the evaluation at $J$ is injective.
When evaluating at $J$, the action of $x_r$ becomes
$$\sum_{(i,j)\in\Psi}z_{ij}(J)(\cdots1\otimes E_{ij}\otimes1\cdots)=\cdots1\otimes J\otimes1\cdots .$$
Thus the map is $A_m$-equivariant.
\end{proof}

We have an embedding of $\mathbb{C}[x]$-modules
\begin{equation}\label{eq:iota}
\iota:(\mathbb{V},J)\longrightarrow\big(\mathbb{U}[y],\tfrac{\partial}{\partial y}\big),\qquad\mathbf{e}_i\longmapsto\frac{y^d}{d!}\mathbf{u}_c,
\end{equation}
where $c$ and $d$ are the color and the depth of $i$.
Note that $g_{\lambda,T}(y)$ is a nonzero multiple of the image
$$\iota^{\otimes m}(\operatorname{Alt}_T\mathbf{e}_T)\in(\mathbb{U}[y])^{\otimes m}=\mathbb{U}^{\otimes m}[y_1,\ldots,y_m],$$
where $\mathbf{e}_T\in\mathbb{V}^{\otimes m}$ is the tensor whose $T(i,j)$-th factor is $\mathbf{e}_i$ for every box $(i,j)$ of $\mu$.
Since $\operatorname{Alt}_T\mathbf{e}_T$ has no cancellation, it is nonzero, and so is $g_{\lambda,T}(y)$.

\begin{theorem}\label{thm:derimod}
Let $\mu\vdash m$ be a partition with $\ell(\mu)\leq\ell$.
The Catalan module $M_{\Delta^k(\lambda)}(\mu)$ is generated by its degree $0$ component, which is isomorphic to $L_\mu$.
Moreover, under the evaluation map of Lemma~\ref{lem:ev} and the embedding \eqref{eq:iota}, $M_{\Delta^k(\lambda)}(\mu)$ is isomorphic to the span of all partial derivatives of the Garnir tensors of $\mu$.
\end{theorem}
\begin{proof}
The degree $0$ component consists of the constant maps, so the evaluation map restricted to it is the inclusion of the highest weight space of $\mathbb{V}^{\otimes m}$ of weight $\mu$.
By Schur--Weyl duality, this space is isomorphic to $L_\mu$ and is spanned by the tensors $\operatorname{Alt}_T\mathbf{e}_T$ for the numberings $T$ of $\mu$.
So the degree $0$ component of $M_\Psi(\mu)$ corresponds to the span of the Garnir tensors, and the image of $M_\Psi(\mu)$ contains the span of their derivatives.

It remains to prove that $M_{\Delta^k(\lambda)}(\mu)$ is generated by its degree $0$ component.
By Corollary~\ref{coro:surj}, it suffices to prove this for $M_{\Delta_\ell^+}(\mu)$, that is, for $\lambda=(k,\ldots,k)$.
By Example~\ref{ex:Garnirpoly}, the image of $M_{\Delta_\ell^+}(\mu)$ contains the span of all derivatives of the Garnir polynomials, which has dimension $m!/\prod_i\mu_i!$ \cite{GP,BG}.
As $H(\Delta_\ell^+;\mu)[X;1]=h_\mu$, this is also the dimension of $M_{\Delta_\ell^+}(\mu)$.  So they coincide, and $M_{\Delta_\ell^+}(\mu)$ is generated by its degree $0$ component.
\end{proof}

Now, combining Theorem \ref{thm:derimod} with the character
formula in Corollary \ref{coro:surj}, we obtain a proof of 
Theorem \ref{thm:derivativeslogon}.

Observe that the Garnir tensors of $\mu$ with respect
to $\lambda$ depend only on the colors and depths of
the rows of $\mu$.
Thus, for fixed $\lambda$ and $\mu$, the isomorphism
class of the graded $A_m$-module
$M_{\Delta^k(\lambda)}(\mu)$ is independent of the
choice of $\ell\geq\max\{\ell(\lambda),\ell(\mu)\}$.
In particular, this holds for the $k$-Schur module
$S_\mu$ when $\mu$ is $k$-bounded.
The same holds for the Hall--Littlewood module $K_\mu$,
since in this case row $i$ of $\mu$ always has color $1$
and depth $i-1$, as seen in Example~\ref{ex:Garnirpoly}.

The derivative model also allows us to determine the
socle of $M_{\Delta^k(\lambda)}(\mu)$ in terms of the
colors and depths of the rows of $\mu$.
Recall from Section~\ref{sec:chains} that
$$
\theta_\lambda(\mu)_c
=\sum_{d\geq0}\mu_{a_{cd}},
\qquad 1\leq c\leq k+1,
$$
counts the number of boxes of $\mu$ in rows of color $c$.

\begin{corollary}\label{coro:soc}
Let $\mu\vdash m$ be a partition with $\ell(\mu)\leq\ell$, and $\theta=\theta_\lambda(\mu)$.
Then
$$\operatorname{soc}M_{\Delta^k(\lambda)}(\mu)\simeq t^{d_\lambda(\mu)}L_\theta,$$
and every nonzero submodule of $M_{\Delta^k(\lambda)}(\mu)$ contains the socle.
In particular, $S_\nu$ has the simple essential socle $t^{d_\nu}L_{\theta_\nu}$.
\end{corollary}
\begin{proof}
Let $\mathfrak{n}'\subseteq\mathfrak{gl}(\mathbb{U})$ be the Lie algebra of strictly upper triangular matrices, and $T'\subseteq GL(\mathbb{U})$ the diagonal torus.  As $f_\lambda$ is strictly increasing, $a_{bd}<a_{cd}$ for $b<c$.
So for $i=a_{cd}$,
$$\mathfrak{n}'\cdot\iota(\mathbf{e}_i)=\mathfrak{n}'\cdot\frac{y^d}{d!}\mathbf{u}_c\subseteq\operatorname{span}\Big(\frac{y^d}{d!}\mathbf{u}_b:b<c\Big)=\iota\big(\operatorname{span}(\mathbf{e}_{a_{bd}}:b<c)\big).$$
Hence the image of $\iota$, and so the image of $\iota^{\otimes m}$, is stable under $\mathfrak{n}'$, and the action of $\mathfrak{n}'$ lifts to $\mathfrak{n}$: the matrix unit $E'_{bc}$ of $\mathfrak{gl}(\mathbb{U})$ with $b<c$ acts as $\sum_dE_{a_{bd},a_{cd}}\in\mathfrak{n}$.
Similarly, the action of $T'$ lifts to the diagonal torus of $G$, along the homomorphism which repeats the $c$-th diagonal entry at the positions $i$ of color $c$.  So a vector of weight $\mu$ has weight $\theta$ for $T'$, as $\theta_c=\sum_d\mu_{a_{cd}}$.

The action of $\mathfrak{gl}(\mathbb{U})$ on $\mathbb{U}^{\otimes m}[y_1,\ldots,y_m]$ commutes with $A_m$.
Under the embeddings of Theorem~\ref{thm:derimod}, $M_{\Delta^k(\lambda)}(\mu)$ is generated by its degree $0$ component, which is killed by $\mathfrak{n}$ and has weight $\mu$.  So $M_{\Delta^k(\lambda)}(\mu)$ is killed by $\mathfrak{n}'$ and has weight $\theta$ for $T'$.

Now let us compute the socle.
Since $M_{\Delta^k(\lambda)}(\mu)$ is a nonzero graded module of bounded degree,
$$\operatorname{soc}M_{\Delta^k(\lambda)}(\mu)=\{F\in M_{\Delta^k(\lambda)}(\mu):x_1F=\cdots=x_mF=0\}.$$
In the derivative model, it consists of the constant tensors, which have degree $d_\lambda(\mu)$.
So the socle is a nonzero $S_m$-submodule of the space of highest weight vectors of weight $\theta$ in $\mathbb{U}^{\otimes m}$, which is isomorphic to $L_\theta$ by Schur--Weyl duality.
Finally, a nonzero homogeneous element of maximal degree of a nonzero submodule is killed by all $x_r$; as the socle is simple, it is contained in the submodule.
\end{proof}

For the corresponding modules over the current algebra, Kato proved by different methods that the socle is simple \cite[Theorem~3.11]{KatoCat}.

\begin{example}\label{ex:run-garnir}
We continue with Examples \ref{ex:run}
and \ref{ex:run-chains}.
Take $k=2$ and $\ell=3$.
Let $\lambda=\mu=(2,1)$, so that
$M_{\Delta^2(\lambda)}(\mu)=S_{(2,1)}$.
By Example \ref{ex:run-chains}, rows $1$ and $2$
both have color $1$ and have depths $0$ and $1$,
respectively.
For 
$T=\sweeper{\o{1}\o{2}\\\o{3}}$,
the corresponding Garnir tensor is
$$
\begin{aligned}
g_{\lambda,T}(y)
=\operatorname{Alt}_T\big(
\mathbf{u}_1\otimes\mathbf{u}_1\otimes
y_3\mathbf{u}_1\big)=(y_3-y_1)\mathbf{u}_1^{\otimes3}.
\end{aligned}
$$
As $T$ ranges over all numberings of $(2,1)$,
the resulting Garnir tensors span the space
$$
\operatorname{span}\big\{
(y_i-y_j)\mathbf{u}_1^{\otimes3}:
1\leq i<j\leq3
\big\},
$$
which is isomorphic to $L_{(2,1)}$.
Their first derivatives span the trivial representation
$\mathbb{C}\mathbf{u}_1^{\otimes3}$.
Thus, as a graded $S_3$-module,
$S_{(2,1)}\simeq L_{(2,1)}\oplus tL_{(3)},$
with socle $tL_{(3)}$, in agreement with
Corollary~\ref{coro:soc}.

Next, let $\lambda=\mu=(1,1,1)$.
By Example \ref{ex:run-chains}, rows $1,2,3$ have
colors $1,2,1$ and depths $0,0,1$, respectively.
For $1\leq i\leq3$, let $\mathbf{v}_i$ denote the
tensor in $\mathbb{U}^{\otimes3}$ whose $i$-th factor
is $\mathbf{u}_2$ and whose other two factors are
$\mathbf{u}_1$.
For the numbering
$T=\sweeper{\o{1}\\\o{2}\\\o{3}}$,
we have
$$
\begin{aligned}
g_{\lambda,T}(y)
=\operatorname{Alt}_T\big(
\mathbf{u}_1\otimes\mathbf{u}_2\otimes
y_3\mathbf{u}_1\big)=(y_2-y_3)\mathbf{v}_1
 +(y_3-y_1)\mathbf{v}_2
 +(y_1-y_2)\mathbf{v}_3.
\end{aligned}
$$
All other numberings yield the same Garnir tensor
up to sign.
Thus the Garnir tensors span the sign representation
$L_{(1,1,1)}$.
The three first partial derivatives of $g_{\lambda,T}(y)$
are
$\mathbf{v}_3-\mathbf{v}_2,
\mathbf{v}_1-\mathbf{v}_3,
\mathbf{v}_2-\mathbf{v}_1,$
which span a copy of $L_{(2,1)}$.
Consequently, as a graded $S_3$-module, 
$S_{(1,1,1)}\simeq L_{(1,1,1)}\oplus tL_{(2,1)},$
with socle $tL_{(2,1)}$, again in agreement with
Corollary \ref{coro:soc}.

Finally, by Example~\ref{ex:Garnirpoly} and
Theorem~\ref{thm:derimod}, the Hall--Littlewood module
$K_{(1,1,1)}$ is isomorphic to the span of all partial
derivatives of the Vandermonde polynomial
$(y_2-y_1)(y_3-y_1)(y_3-y_2).$
Its graded Frobenius character is
$$
H_{(1,1,1)}[X;t]
=s_{(1,1,1)}+(t+t^2)s_{(2,1)}+t^3s_{(3)},
$$
as computed in Example \ref{ex:run}. In particular, we recover the identity
$$
\Frob_t(K_{(1,1,1)})
=\Frob_t(S_{(1,1,1)})+t^2\Frob_t(S_{(2,1)})
$$
from Example \ref{ex:run}.
\end{example}

\subsection{Skew-linked modules}\label{sec:skew}

In this subsection, we identify the Catalan modules
$M_{\Delta^k(\lambda)}(\mu)$ with the skew-linked
modules introduced by Chen \cite[Chapter~4]{Chen}.
The key ingredients are the descriptions of the
generators and the socle of $M_{\Delta^k(\lambda)}(\mu)$
given in Theorem~\ref{thm:derimod} and
Corollary~\ref{coro:soc}, respectively.

Following Chen \cite[Definition~2.1.1]{Chen},
we call a skew diagram $\rho/\eta$ a
\emph{skew-linking diagram} if both its row lengths
and its column lengths are weakly decreasing.
In this case, we say that $\rho/\eta$ \emph{links}
$\mu$ to $\theta$, where
$\mu=\rho-\eta$ and $\theta'=\rho'-\eta'.$
The partitions $\mu$ and $\theta$ are said to be
\emph{skew-linked}.
See also \cite[\S10]{BMPS}, where a slightly different
convention is used.

Recall the graded duals $P_\theta^\vee$ introduced
in Section~\ref{sec:kboundedmodules}.
The following theorem gives a characterization of
skew-linked modules in our notation.

\begin{cited}[\cite{Chen}]\label{cit:chen}
Let $\rho/\eta$ be a skew-linking diagram linking
$\mu\vdash m$ to $\theta\vdash m$.
Then
$$
\dim\Hom_{A_m}(P_\mu,t^dP_\theta^\vee)
=
\begin{cases}
0,&\text{if }d<|\eta|,\\
1,&\text{if }d=|\eta|.
\end{cases}
$$
Let $\mathsf{M}_{\mu,\theta}$ be the image of a
nonzero homomorphism
$P_\mu\longrightarrow t^{|\eta|}P_\theta^\vee.$
Then, up to isomorphism, $\mathsf{M}_{\mu,\theta}$
is the unique nonzero graded $A_m$-module $M$
admitting a surjection and an injection
$$
P_\mu\twoheadrightarrow M
\hookrightarrow t^{|\eta|}P_\theta^\vee.
$$
Moreover, its degree-zero and highest-degree
components are given by
$$
(\mathsf{M}_{\mu,\theta})_0\simeq L_\mu,
\qquad
(\mathsf{M}_{\mu,\theta})_{|\eta|}\simeq L_\theta
$$
as $S_m$-modules.
\end{cited}

Theorem~\ref{cit:chen} follows from
\cite[Theorem 4.2.2, Corollary 4.2.6 and
Proposition 4.3.1]{Chen}.
The module $\mathsf{M}_{\mu,\theta}$ is called the
\emph{skew-linked module} associated with the pair
$(\mu,\theta)$.
Recall that the skew-linking diagram $\rho/\eta$
is uniquely determined by $\mu$ and $\theta$
\cite[Lemma 2.1.4]{Chen}.
The first assertion in  Theorem \ref{cit:chen}
can also be proved directly by an argument similar
to that used in the proof of
Proposition \ref{prop:first}\,(b) below.
The remaining assertions follow from the
one-dimensionality of the Hom space, together with
the facts that $P_\mu$ is generated by its degree-zero
component $L_\mu$ and that every nonzero submodule
of $t^{|\eta|}P_\theta^\vee$ contains its
highest-degree component $L_\theta$.

To apply Theorem~\ref{cit:chen}, we first associate a skew
diagram with each pair $(\lambda,\mu)$, where $\lambda$ is
a $k$-bounded partition and $\mu$ is a partition.
Recall the function $f_\lambda(i)=i+k+1-\lambda_i$ and the
partitions $\theta_\lambda(\mu)$, $\rho_\lambda(\mu)$ and
$\eta_\lambda(\mu)$ from Section~\ref{sec:chains}.
We call $\rho_\lambda(\mu)/\eta_\lambda(\mu)$ the
\emph{skew diagram of $(\lambda,\mu)$}.
Its $i$-th row has length $\mu_i$, and
$|\eta_\lambda(\mu)|=d_\lambda(\mu)$ by \eqref{eq:etad}.
When $\lambda=\mu=\nu$, this diagram is $\rho_\nu/\eta_\nu$,
where $\rho_\nu$ is the $(k+1)$-core corresponding to $\nu$
under the bijection of Proposition~\ref{prop:core}, and
$\eta_\nu$ consists of the cells of $\rho_\nu$ of hook length
greater than $k$.

The following lemma describes, in terms of the chain
decomposition in Section \ref{sec:chains}, the surjection
from steep root ideals to skew-linking diagrams with fixed
row lengths established by Chueluecha and Morse
\cite[Lemma 3.1.7]{ChMo}.
This surjection induces the bijection in
\cite[Theorem~3.1.6]{ChMo}.
See also Remark \ref{rmk:steep}.
For completeness, we give a   proof in our notation.

\begin{lemma}\label{lem:skew}
\begin{enumerate}[(a)]
\item Let $\lambda$ be a $k$-bounded partition and let $\mu$
be a partition. Then the skew diagram of $(\lambda,\mu)$
links $\mu$ to $\theta_\lambda(\mu)$.

\item Conversely, let $\rho/\eta$ be a nonempty skew-linking
diagram with row lengths $\mu=\rho-\eta$ and column lengths
$\zeta=\rho'-\eta'$.
For any integer $k\geq\ell(\rho)$, define
$$
\lambda_i=
\begin{cases}
k+1-\zeta_{\eta_i}, & 1\leq i\leq\ell(\eta),\\
0, & i>\ell(\eta).
\end{cases}
$$
Then $\lambda$ is a $k$-bounded partition, and $\rho/\eta$
is the skew diagram of $(\lambda,\mu)$.
\end{enumerate}
\end{lemma}

\begin{proof}
(a) 
Write $\rho=\rho_\lambda(\mu)$, $\eta=\eta_\lambda(\mu)$
and $\theta=\theta_\lambda(\mu)$.
By definition, row $i$ of $\rho/\eta$ has length
$\rho_i-\eta_i=\mu_i$.
Consider the chain
$a_{c0}\to a_{c1}\to\cdots$ in \eqref{eq:chains}.
By the definitions of $\rho$, $\eta$ and $\theta$, we have
$\eta_{a_{cd}}=\rho_{a_{c,d+1}}$ and $\rho_{a_{c0}}=\theta_c.$
Thus row $a_{cd}$ of $\rho/\eta$ occupies the columns
in $(\rho_{a_{c,d+1}},\rho_{a_{cd}}]$.
As $d$ ranges over the nonnegative integers, these intervals
partition $(0,\theta_c]$.
It follows that column $j$ of $\rho/\eta$ has length
$\#\{c:\theta_c\geq j\}=\theta'_j.$
Hence $\rho/\eta$ links $\mu$ to $\theta$.

(b)
We first show that $\lambda$ is a $k$-bounded partition.
Since $\rho/\eta$ is nonempty and $\mu=\rho-\eta$ is a
partition, we have $\rho_1>\eta_1$.
Thus column $\eta_1+1$ of $\rho/\eta$ is nonempty.
Since $\zeta$ is a partition, it follows that
$1\leq\zeta_{\eta_i}\leq\ell(\rho)\leq k$ for $1\leq i\leq\ell(\eta).$
Hence $1\leq\lambda_i\leq k$ for $1\leq i\leq\ell(\eta)$.
Moreover, since both $\eta$ and $\zeta$ are weakly decreasing,
the sequence $\zeta_{\eta_1},\ldots,\zeta_{\eta_{\ell(\eta)}}$
is weakly increasing.
Therefore $\lambda$ is a $k$-bounded partition.

We next show that $\eta_i=\rho_{f_\lambda(i)}$ for all
$i\geq1$.
For $1\leq i\leq\ell(\eta)$, set $c=\eta_i$.
Then $\eta'_{c+1}<i\leq\eta'_c$.
Since $\zeta_{c+1}\leq\zeta_c$, we have
$$
\rho'_{c+1}
=\eta'_{c+1}+\zeta_{c+1}
<i+\zeta_c
\leq\eta'_c+\zeta_c
=\rho'_c.
$$
Consequently,
$\rho_{f_\lambda(i)}
=\rho_{i+\zeta_c}
=c=\eta_i.$
For $i>\ell(\eta)$, we have
$f_\lambda(i)=i+k+1>\ell(\rho)$, so that
$\rho_{f_\lambda(i)}=0=\eta_i$.
It follows that
$\rho_i=\mu_i+\rho_{f_\lambda(i)}.$
Iterating this identity and using $f_\lambda(i)>i$, we obtain
$$
\rho_i=\sum_{d\geq0}\mu_{f_\lambda^d(i)}
=\rho_\lambda(\mu)_i.
$$
Hence $\rho=\rho_\lambda(\mu)$ and
$\eta=\rho-\mu=\eta_\lambda(\mu)$, as desired.
\end{proof}

In Lemma \ref{lem:skew}(b), taking $\ell=\ell(\rho)$
in \eqref{eq:fgamma}, we have
$$
\Delta^k(\lambda)
=\{(i,j)\in\Delta_\ell^+:
i\leq\ell(\eta),\ j\geq i+\zeta_{\eta_i}\}
=\Phi(\rho/\eta),
$$
where $\Phi(\rho/\eta)$ denotes the Chen--Haiman root ideal
associated with $\rho/\eta$ \cite[\S5.3]{Chen},
following the notation of \cite[Definition 10.1]{BMPS}.
This root ideal is denoted by $\mathrm{CH}(\rho/\eta)$
in \cite[Definition 2.0.2]{ChMo}.

Chueluecha and Morse \cite[Theorem 3.2.1]{ChMo} proved that,
for a $k$-bounded partition $\lambda$ and a partition $\mu$,
the Catalan function $H(\Delta^k(\lambda);\mu)$ depends
only on $\mu$ and $\theta_\lambda(\mu)$.
The following theorem gives a representation-theoretic
refinement of this result by showing that the Catalan module
$M_{\Delta^k(\lambda)}(\mu)$ is also determined, up to
graded isomorphism, by $\mu$ and $\theta_\lambda(\mu)$.

\begin{theorem}\label{thm:skew}
Let $\mu\vdash m$ be a partition.
\begin{enumerate}[(a)]
\item Let $\rho/\eta$ be a skew-linking diagram linking
$\mu$ to $\theta$. Then there is an isomorphism of graded
$A_m$-modules
$\mathsf{M}_{\mu,\theta}\simeq M_{\Phi(\rho/\eta)}(\mu).$
In particular,
$$
\Frob_t(\mathsf{M}_{\mu,\theta})
=H(\Phi(\rho/\eta);\mu).
$$

\item Let $\lambda$ be a $k$-bounded partition and suppose
that both $\lambda$ and $\mu$ have at most $\ell$ parts.
Then there is an isomorphism of graded $A_m$-modules
$$
M_{\Delta^k(\lambda)}(\mu)
\simeq\mathsf{M}_{\mu,\theta_\lambda(\mu)}.
$$
\end{enumerate}
\end{theorem}

\begin{proof}
We first prove (b). Write
$M=M_{\Delta^k(\lambda)}(\mu)$, $\theta=\theta_\lambda(\mu)$, and $d=d_\lambda(\mu).$
By Theorem~\ref{thm:derimod}, $M$ is generated by its
degree $0$ component $M_0\simeq L_\mu$.
Hence there is a surjective homomorphism $P_\mu\twoheadrightarrow M.$
By Corollary~\ref{coro:soc}, we have
$\operatorname{soc}M\simeq t^dL_\theta$.
Since $t^dP_\theta^\vee$ is injective by
\eqref{eq:injective}, the inclusion of
$\operatorname{soc}M$ into $t^dP_\theta^\vee$
as its degree $d$ component extends to a homomorphism
$\varphi\colon M\longrightarrow t^dP_\theta^\vee.$
Noticing that $\ker\varphi\cap\operatorname{soc}M=0$ and every
nonzero submodule of $M$ contains $\operatorname{soc}M$
by Corollary \ref{coro:soc}, we conclude that $\varphi$
is injective.
By Lemma \ref{lem:skew}(a), the skew diagram
$\rho_\lambda(\mu)/\eta_\lambda(\mu)$ links $\mu$ to $\theta$.
Moreover, $|\eta_\lambda(\mu)|=d$ by \eqref{eq:etad}.
Thus Theorem \ref{cit:chen} identifies the image of the
nonzero composite 
$P_\mu\twoheadrightarrow M\hookrightarrow t^dP_\theta^\vee$
with $\mathsf{M}_{\mu,\theta}$.
Hence $M\simeq\mathsf{M}_{\mu,\theta}$.

It remains to  prove (a). Set $\ell=\ell(\rho)$ and choose
$k\geq\ell$.
By Lemma~\ref{lem:skew}(b) and the description of
$\Phi(\rho/\eta)$ above, there exists a $k$-bounded
partition $\lambda$ with at most $\ell$ parts such that
$\rho/\eta=\rho_\lambda(\mu)/\eta_\lambda(\mu)$
and $\Phi(\rho/\eta)=\Delta^k(\lambda).$
Comparing the column lengths of these diagrams and applying
Lemma~\ref{lem:skew}(a), we obtain
$\theta=\theta_\lambda(\mu)$.
It follows from (b) that
$$
\mathsf{M}_{\mu,\theta}
\simeq M_{\Delta^k(\lambda)}(\mu)
=M_{\Phi(\rho/\eta)}(\mu).
$$
The character formula now follows from
Corollary~\ref{coro:surj}.
\end{proof}

The character formula in Theorem \ref{thm:skew}(a)
confirms a conjecture of Chen and Haiman
(see \cite[\S10]{BMPS}).
As shown in \cite[Corollary~5.4.6]{Chen}, this formula
follows from Conjectures 5.3.2 and 5.4.3 therein.
For a $k$-bounded partition $\nu$, the skew diagram
$\rho_\nu/\eta_\nu$ is precisely the $k$-skew diagram
of $\nu$ in the terminology of \cite[\S2.2]{BMPS}.
Combining parts (a) and (b) of Theorem~\ref{thm:skew},
we obtain an isomorphism
$$
M_{\Phi(\rho_\nu/\eta_\nu)}(\nu)
\simeq M_{\Delta^k(\nu)}(\nu)=S_\nu,
$$
which lifts the identity
$$
H(\Phi(\rho_\nu/\eta_\nu);\nu)
=H(\Delta^k(\nu);\nu)=s_\nu^{(k)}
$$
proved by Blasiak, Morse, Pun and Summers
\cite[Theorem 10.4]{BMPS}.

The following corollary also describes the duality
of $k$-Schur modules under $\mathbb{D}$.
Recall from Section \ref{sec:chains} that the
$k$-conjugate $\nu^\omega$ of $\nu$ is characterized by
$\rho_{\nu^\omega}=\rho_\nu'$.

\begin{corollary}\label{cor:kSchurskew}
Let $\nu\vdash m$ be a $k$-bounded partition.
\begin{enumerate}[(a)]
\item There is an isomorphism $S_\nu\simeq\mathsf{M}_{\nu,\theta_\nu}$ of graded $A_m$-modules.

\item We have
$\nu^\omega=\theta_\nu'$, $\theta_{\nu^\omega}=\nu'$ and $d_{\nu^\omega}=d_\nu.$

\item There is an isomorphism $\mathbb{D}S_\nu\simeq t^{-d_\nu}S_{\nu^\omega}$ of graded $A_m$-modules.

\end{enumerate}
\end{corollary}

\begin{proof}
(a) This follows from Theorem~\ref{thm:skew}(b)
by taking $\lambda=\mu=\nu$.

(b) By the definition of $k$-conjugation, we have
$\rho_{\nu^\omega}=\rho_\nu'$.
Since transposition preserves hook lengths, we also have
$\eta_{\nu^\omega}=\eta_\nu'$.
Thus the skew diagrams $\rho_\nu/\eta_\nu$ and
$\rho_{\nu^\omega}/\eta_{\nu^\omega}$ are transposes
of each other.
By Lemma~\ref{lem:skew}(a), the former has row lengths
$\nu$ and column lengths $\theta_\nu'$, while the latter
has row lengths $\nu^\omega$ and column lengths
$\theta_{\nu^\omega}'$.
It follows that $\nu^\omega=\theta_\nu'$ and $\qquad
\theta_{\nu^\omega}=\nu'.$
Moreover, by \eqref{eq:etad}, $d_{\nu^\omega}=|\eta_{\nu^\omega}|
=|\eta_\nu'|=|\eta_\nu|=d_\nu.$

(c) By (a) and Theorem~\ref{cit:chen}, we have $P_\nu\twoheadrightarrow S_\nu
\hookrightarrow t^{d_\nu}P^\vee_{\theta_\nu}$. 
Applying $t^{d_\nu}\mathbb{D}$ to this diagram and using
$\mathbb{D}P_\lambda\simeq P^\vee_{\lambda'}$ and $\mathbb{D}(P_\lambda^\vee)\simeq P_{\lambda'},$
we obtain
$P_{\theta_\nu'}\twoheadrightarrow
t^{d_\nu}\mathbb{D}S_\nu
\hookrightarrow t^{d_\nu}P^\vee_{\nu'}.$
By (b), this can be rewritten as $P_{\nu^\omega}\twoheadrightarrow
t^{d_\nu}\mathbb{D}S_\nu
\hookrightarrow
t^{d_{\nu^\omega}}P^\vee_{\theta_{\nu^\omega}}.$
Hence the uniqueness assertion in Theorem \ref{cit:chen},
together with (a), gives
$t^{d_\nu}\mathbb{D}S_\nu
\simeq\mathsf{M}_{\nu^\omega,\theta_{\nu^\omega}}
\simeq S_{\nu^\omega},$
as desired.
\end{proof}

Combining parts (a) and (b) of
Corollary~\ref{cor:kSchurskew} with
Corollary~\ref{coro:surj} and \cite[Theorem~2.4]{BMPS},
we obtain
$$
\Frob_t(\mathsf{M}_{\nu,(\nu^\omega)'})
=\Frob_t(S_\nu)
=H(\Delta^k(\nu);\nu)
=s_\nu^{(k)}[X;t],
$$
confirming  
\cite[Conjecture 4.4.3]{Chen}.
Part (c) is a special case of the duality for
skew-linked modules established in the proof of
\cite[Proposition~4.3.3(4)]{Chen}.
Kato also obtained the isomorphisms in (a) and (c),
as well as the above character formula
\cite[Theorem  4.12 and Corollaries 4.13 and 4.15]{KatoCat}.

\begin{example}\label{ex:run-skew}
We continue with Examples~\ref{ex:run-chains}
and~\ref{ex:run-garnir}.
Take $k=2$ and $\nu=(2,1)$, so that
$\nu^\omega=(1,1,1)$.
The skew diagrams of $\nu$ and $\nu^\omega$ are
$$
\rho_\nu/\eta_\nu
=(3,1)/(1)
=\sweeper{\M{}\o{}\o{}\\\o{}}
\qquad\text{and}\qquad
\rho_{\nu^\omega}/\eta_{\nu^\omega}
=(2,1,1)/(1)
=\sweeper{\M{}\o{}\\\o{}\\\o{}},
$$
respectively.
The former has row lengths $(2,1)$ and column lengths
$(1,1,1)$, and hence links $(2,1)$ to $(3)$.
Its transpose links $(1,1,1)$ to $(2,1)$.
Thus $\theta_{(2,1)}=(3)$, $
\theta_{(1,1,1)}=(2,1)$, and 
$d_{(2,1)}=d_{(1,1,1)}=1.$ 
By Corollary~\ref{cor:kSchurskew}(a), we have $S_{(2,1)}\simeq\mathsf{M}_{(2,1),(3)}$ and 
$S_{(1,1,1)}\simeq\mathsf{M}_{(1,1,1),(2,1)}.$
Moreover, Corollary \ref{cor:kSchurskew}(c)
gives an isomorphism of graded $A_3$-modules
$$
\mathbb{D}S_{(2,1)}\simeq t^{-1}S_{(1,1,1)}.
$$
In agreement with this isomorphism,
Example \ref{ex:run-garnir} shows that both sides
are isomorphic to
$L_{(2,1)}\oplus t^{-1}L_{(1,1,1)}$
as graded $S_3$-modules.
\end{example}

\section{Filtrations by $k$-Schur modules}\label{sec:pathwall}

In this section, we lift several recurrence relations for
Catalan functions and extend a $k$-Schur straightening rule
in \cite[\S\S5--7]{BMPS}
to Catalan complexes.
We construct a directed graph $\mathcal{G}$ and show that,
for each vertex $(\lambda,\gamma)$ of $\mathcal{G}$,
the complex $C_{\Delta^k(\lambda)}(\gamma)$ has cohomology
only in degree $0$ and the Catalan module
$M_{\Delta^k(\lambda)}(\gamma)$ admits a filtration by
shifted $k$-Schur modules.
The subquotients are indexed by the paths from
$(\lambda,\gamma)$ to $k$-Schur vertices in $\mathcal{G}$
(Theorem \ref{thm:lifttomod}).
Taking graded Frobenius characters yields a positive formula
for the $k$-Schur expansion of $H(\Delta^k(\lambda);\gamma)$.
In particular, for a $k$-bounded partition $\mu$ with at
most $\ell$ parts, we obtain a filtration of the kernel of
the restriction $K_\mu\twoheadrightarrow S_\mu$ by shifted
$k$-Schur modules (Corollary~\ref{coro:KtoS}).
This is the only case needed in Section~\ref{sec:proofA}.
For a positive formula for the $k$-Schur expansion of
$H_\mu[X;t]$ in terms of strong marked tableaux,
see \cite[Theorem~4.1]{BMPSExp}.
Kato obtained a filtration of $K_\mu$ by shifted $k$-Schur
modules via a $k$-branching rule
\cite[Corollaries~8.5 and~8.6]{KatoCat}.
The corresponding filtration of the kernel of
$K_\mu\twoheadrightarrow S_\mu$ is established in the proof
of \cite[Corollary~8.9]{KatoCat}.

The geometric counterparts of Lemma~\ref{lem:corner},
Lemma~\ref{lem:wall}(a) and Corollary~\ref{cor:wallremove}
appear in Kato's work on line bundles over $E_\Psi$
\cite[(6.1) in the proof of Theorem~6.3, Lemmas~6.4,
7.1 and~7.2]{KatoCat}.
We include short proofs for completeness.

\subsection{Recurrences for Catalan complexes}
Let $\Psi\subseteq\Delta_\ell^+$ be a root ideal.
Following \cite[\S5]{BMPS}, a root $\alpha\in\Psi$ is  {removable} if $\Psi\setminus\alpha$ is a root ideal. 
We say that $\Psi$ has a  {wall in rows $i,i+1$} if these two rows contain the same number of roots, and a  {ceiling in columns $i,i+1$} if these two columns contain the same number of roots \cite[Definition~5.4]{BMPS}.
In the pictures below, the diagonal shows the weight, yellow boxes are roots in $\Psi$, gray boxes are roots not in $\Psi$, and only the relevant boxes are drawn.  Throughout, $\gamma\in\mathbb{Z}^\ell$ and $|\gamma|=m$.

\begin{lemma}\label{lem:corner}
Let $\alpha=(i,j)$ be a removable root of $\Psi$.
Then there is a short exact sequence of complexes of graded $A_m$-modules
\begin{equation}\label{eq:corner}
0\longrightarrow t\,C_\Psi(\gamma+\epsilon_i-\epsilon_j)\stackrel{z_{ij}}{\longrightarrow}C_\Psi(\gamma)\longrightarrow C_{\Psi\setminus\alpha}(\gamma)\longrightarrow0,
\end{equation}
where the second map restricts maps from $\mathfrak{n}_\Psi$ to $\mathfrak{n}_{\Psi\setminus\alpha}$.
\end{lemma}
\begin{proof}
As $\Psi\setminus\alpha$ is a root ideal, neither $(i+1,j)$ nor $(i,j-1)$ lies in $\Psi$.
Hence no element of $[\mathfrak{n},\mathfrak{n}_\Psi]$ has a nonzero $(i,j)$-entry, that is, the coordinate $z_{ij}$ is $\mathfrak{n}$-invariant.
So multiplication by $z_{ij}$ on $\operatorname{Map}(\mathfrak{n}_\Psi,\mathbb{V}^{\otimes m})$ commutes with $\mathfrak{n}$ and with $A_m$; it raises the degree by $1$, adds $\epsilon_j-\epsilon_i$ to the weight, and is injective with cokernel $\operatorname{Map}(\mathfrak{n}_{\Psi\setminus\alpha},\mathbb{V}^{\otimes m})$.
Apply the exact functor $CE^\bullet(\mathfrak{n},-)$ and take weight $\gamma$ parts.
\end{proof}

Taking Euler characteristics gives the recurrence
$$H(\Psi;\gamma)=H(\Psi\setminus\alpha;\gamma)+t\,H(\Psi;\gamma+\epsilon_i-\epsilon_j)$$
of \cite[Proposition~5.6]{BMPS}.
In pictures:
$$
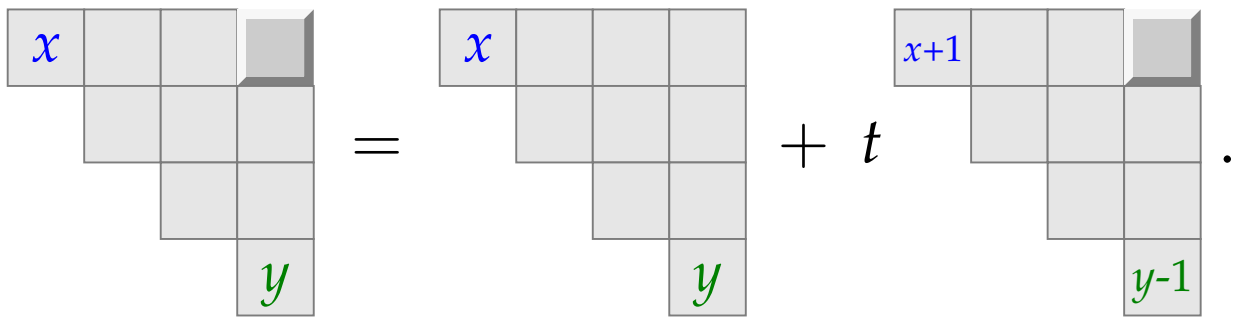
\sweeper{%
\O[1]{x}\O{}\O{}\X{}\\
\M{}\O{}\O{}\O{}\\
\M{}\M{}\O{}\O{}\\
\M{}\M{}\M{}\O[2]{y}
}\;=\;
\sweeper{%
\O[1]{x}\O{}\O{}\O{}\\
\M{}\O{}\O{}\O{}\\
\M{}\M{}\O{}\O{}\\
\M{}\M{}\M{}\O[2]{y}
}\;+\;t\,
\sweeper{%
\O[1]{x\text{+}1}\O{}\O{}\X{}\\
\M{}\O{}\O{}\O{}\\
\M{}\M{}\O{}\O{}\\
\M{}\M{}\M{}\O[2]{y\text{-}1}}\;.
$$

\begin{lemma}\label{lem:wall}
Let $1\leq i<\ell$, and suppose that $\Psi$ has a wall in rows $i,i+1$ and a ceiling in columns $i,i+1$.
\begin{enumerate}[(a)]
\item 
If $\gamma_{i+1}=\gamma_i+1$, then $C_\Psi(\gamma)\simeq0$.
\item If $\gamma_{i+1}=\gamma_i+2$, then $C_\Psi(\gamma)\simeq C_\Psi(\gamma+\epsilon_i-\epsilon_{i+1})[-1]$.
\end{enumerate}
\end{lemma}
\begin{proof}
As $\Psi$ is a root ideal, the wall and the ceiling mean that $(i,i+1)\notin\Psi$, and that for $j\neq i,i+1$ we have $(i,j)\in\Psi$ if and only if $(i+1,j)\in\Psi$, and $(j,i)\in\Psi$ if and only if $(j,i+1)\in\Psi$.
So $\mathfrak{n}_\Psi$ is stable under $[E_{i+1,i},-]$, hence under the minimal parabolic subgroup $P\supseteq B$ with Lie algebra $\mathfrak{p}=\mathfrak{b}+\mathbb{C}E_{i+1,i}$.
Thus
$$q:E_\Psi=G\times_B\mathfrak{n}_\Psi\longrightarrow G\times_P\mathfrak{n}_\Psi$$
is the pull-back of the $\mathbb{P}^1$-bundle $G/B\to G/P$, and $\mathcal{O}(\gamma)$ has degree $\gamma_i-\gamma_{i+1}$ on its fibres.
The tautological matrix is pulled back along $q$, so by Theorem~\ref{thm:Catandcot} it suffices to prove the corresponding statements for $R\Gamma(E_\Psi,-)$, compatibly with the tautological matrix.

(a) Here $\mathcal{O}(\gamma)$ has degree $-1$ on the fibres, and $H^\bullet(\mathbb{P}^1,\mathcal{O}(-1))=0$.  So $Rq_*\mathcal{O}(\gamma)=0$ and $R\Gamma(E_\Psi,\mathcal{O}(\gamma))=0$.

(b) Put $\gamma'=\gamma+\epsilon_i-\epsilon_{i+1}$.
As $\gamma'_i=\gamma'_{i+1}$, the character $\gamma'$ of $B$ extends to $P$, so $\mathcal{O}(\gamma')=q^*\mathcal{L}$ for a line bundle $\mathcal{L}$ on $G\times_P\mathfrak{n}_\Psi$.
The relative tangent bundle of $q$ is induced from $\mathfrak{p}/\mathfrak{b}\simeq\mathbb{C}E_{i+1,i}$, of weight $\epsilon_{i+1}-\epsilon_i$, so it is $\mathcal{O}(\epsilon_i-\epsilon_{i+1})$, and the relative dualizing sheaf is $\omega_q=\mathcal{O}(\epsilon_{i+1}-\epsilon_i)$.  So $\mathcal{O}(\gamma)=q^*\mathcal{L}\otimes\omega_q$.
By the projection formula and relative duality, $Rq_*\mathcal{O}(\gamma')\simeq\mathcal{L}$ and $Rq_*\mathcal{O}(\gamma)\simeq\mathcal{L}[-1]$, compatibly with the tautological matrix.
Hence $R\Gamma(E_\Psi,\mathcal{O}(\gamma))\simeq R\Gamma(E_\Psi,\mathcal{O}(\gamma'))[-1]$.
\end{proof}

Part (a) lifts \cite[Lemma~6.2]{BMPS}, and (b) lifts the corresponding case of \cite[Lemma~6.1]{BMPS}; both are instances of Demazure's proof of the Borel--Weil--Bott theorem \cite{Demazure}.
For example, (a) reads
$$\sweeper{
\X{}\floor\X{}\floor\\
\O{}\O{}\\
\O[1]{x}\O{}\O{}\O{}\wall\X{}\\
\M{}\O[2]{x\text{+}1}\O{}\O{}\wall\X{}\\}\,=\,0.
$$

\begin{corollary}\label{cor:wallremove}
In the situation of Lemma~\ref{lem:wall}, let $\gamma_{i+1}=\gamma_i+1$, let $(a,i)$ be a removable root of $\Psi$, and put $\widetilde{\gamma}=\gamma+\epsilon_a-\epsilon_{i+1}$.
Then
$$C_{\Psi\setminus(a,i)}(\gamma)\simeq t\,C_\Psi(\widetilde{\gamma}).$$
If moreover $\beta$ is a removable root of $\Psi$ in row $i+1$, then $C_\Psi(\widetilde{\gamma})\simeq C_{\Psi\setminus\beta}(\widetilde{\gamma})$.
\end{corollary}
\begin{proof}
By Lemma~\ref{lem:corner}, there is a short exact sequence
$$0\longrightarrow t\,C_\Psi(\gamma+\epsilon_a-\epsilon_i)\longrightarrow C_\Psi(\gamma)\longrightarrow C_{\Psi\setminus(a,i)}(\gamma)\longrightarrow0 .$$
Here $C_\Psi(\gamma)\simeq0$ by Lemma~\ref{lem:wall} (a), and $C_\Psi(\gamma+\epsilon_a-\epsilon_i)\simeq C_\Psi(\widetilde{\gamma})[-1]$ by Lemma~\ref{lem:wall} (b), as $a<i$.
So $C_{\Psi\setminus(a,i)}(\gamma)\simeq t\,C_\Psi(\gamma+\epsilon_a-\epsilon_i)[1]\simeq t\,C_\Psi(\widetilde{\gamma})$.  For the second claim, let $\beta=(i+1,c)$.
By Lemma~\ref{lem:corner}, the kernel of the restriction $C_\Psi(\widetilde{\gamma})\to C_{\Psi\setminus\beta}(\widetilde{\gamma})$ is $t\,C_\Psi(\gamma+\epsilon_a-\epsilon_c)$, which is $\simeq0$ by Lemma~\ref{lem:wall} (a), as $\gamma+\epsilon_a-\epsilon_c$ agrees with $\gamma$ in the positions $i$ and $i+1$.
\end{proof}

The second statement lifts the case $y=w$ of \cite[Lemma~6.5]{BMPS}.
For example,
$$\sweeper{%
\O[3]{y}\O{}\O{}\X{}\M{}\M{}\M{}\\
\M{}\M{}\O{}\O{}\M{}\M{}\M{}\\
\M{}\M{}\O[1]{x}\O{}\O{}\O{}\wall\X{}\\
\M{}\M{}\M{}\O[2]{x\text{+}1}\O{}\O{}\wall\X{}\\
\M{}\M{}\M{}\M{}\M{}\M{}\O{}
}\;=\;t\;
\sweeper{%
\O[3]{y\text{+}1}\O{}\X{}\floor\X{}\floor\M{}\M{}\M{}\\
\M{}\M{}\O{}\O{}\M{}\M{}\M{}\\
\M{}\M{}\O[1]{x}\O{}\O{}\O{}\X{}\\
\M{}\M{}\M{}\O[2]{x}\O{}\O{}\O{}\\
\M{}\M{}\M{}\M{}\M{}\M{}\O{}
}\;.
$$

\subsection{The graph}
Following \cite[(7.1)]{BMPS}, we will  call $\lambda\in\mathbb{Z}^\ell$ a \emph{$k$-bounded pseudo-partition} if $\lambda_i\leq k$ and $\lambda_{i+1}\leq\lambda_i+1$ for all $i$.
We define $f_\lambda$ and $\Delta^k(\lambda)$ by \eqref{eq:fgamma} as before.  Now,  $f_\lambda$ is  weakly increasing, but $\Delta^k(\lambda)$ is still a root ideal.
An \emph{ascent} of $\lambda$ is an index $b\geq2$ with $\lambda_b=\lambda_{b-1}+1$, that is, $f_\lambda(b-1)=f_\lambda(b)$; then $\Delta^k(\lambda)$ has a wall in rows $b-1,b$.
By \cite[Proposition~7.3]{BMPS}, the removable roots of $\Delta^k(\lambda)$ are the roots $(i,f_\lambda(i))$ such that $i+1$ is not an ascent.

The \emph{bounce graph} of a root ideal $\Psi$ has an edge $i\to j$ for every removable root $(i,j)$ of $\Psi$ \cite[Definition~5.2]{BMPS}.
A removable root is the first root of its row and the last root of its column, so every index has at most one outgoing and at most one incoming edge.
The \emph{downpath} from $b$ is the maximal path $b=v_0\to v_1\to\cdots\to v_r$ in the bounce graph.

Let $\mathcal{G}$ be the graph whose vertices are the pairs $(\lambda,\gamma)\in\mathbb{Z}^\ell\times\mathbb{Z}^\ell$ such that $\lambda$ is a $k$-bounded pseudo-partition and $\lambda-\gamma$ is nonnegative and weakly increasing (we set $\lambda_0-\gamma_0=0$).
The arrows of $\mathcal{G}$ carry weights $t^j$, and are defined as follows.  Let $(\lambda,\gamma)$ be a vertex and $\Psi=\Delta^k(\lambda)$.
\begin{description}
\item[(S)] If $\lambda=\gamma$ is a partition, there are no arrows.  We call $(\lambda,\lambda)$ a \emph{$k$-Schur vertex}.
\item[(O)] If $\gamma_\ell<0$, there are no arrows.
\end{description}
Otherwise, we choose an index $b$.
If $\lambda$ has no ascent, let $b$ be the smallest index with $\lambda_b-\gamma_b>\lambda_{b-1}-\gamma_{b-1}$.
It exists, since otherwise $\lambda=\gamma$, and $\lambda$ would be a partition, as $\lambda_\ell=\gamma_\ell\geq0$ and $\lambda$ has no ascent.
If $\lambda$ has an ascent, start with the largest ascent $b$, and replace $b$ by $a$ as long as there is an edge $a\to b$ in the bounce graph of $\Psi$ with $a$ an ascent.
Let $b=v_0\to\cdots\to v_r$ be the downpath from $b$.
\begin{description}
\item[(P)] If $\lambda_b-\gamma_b>\lambda_{b-1}-\gamma_{b-1}$, there are the arrows
$$(\lambda,\gamma)\stackrel{t^j}{\longrightarrow}(\lambda-\epsilon_{v_j},\ \gamma+\epsilon_b-\epsilon_{v_j})\qquad(0\leq j\leq r),$$
ordered from left to right by $j$.
\item[(Z)] If $\lambda_b-\gamma_b=\lambda_{b-1}-\gamma_{b-1}$ and there is no edge into $b$, there are no arrows.
\item[(W)] If $\lambda_b-\gamma_b=\lambda_{b-1}-\gamma_{b-1}$ and $a\to b$ is an edge, there is one arrow
$$(\lambda,\gamma)\stackrel{t}{\longrightarrow}(\lambda+\epsilon_a-\epsilon_b,\ \gamma+\epsilon_a-\epsilon_b).$$
\end{description}
As $\lambda-\gamma$ is weakly increasing, these cases cover all vertices.
In the cases (Z) and (W), $b$ is an ascent, and in the case (W), $a$ is not.
We call the vertices of types (O) and (Z)  {zero vertices}, and the product of the weights of the arrows of a path its  {weight}.
We   state the properties of $\mathcal{G}$ and the main theorem of this section now, and give the proofs in Section~\ref{sec:proofs4} below.

\begin{lemma}\label{lem:graph}
\begin{enumerate}[(a)]
\item In the cases (P), (Z) and (W), every $v_j$ is equal to $\ell$ or $v_j+1$ is not an ascent, and $f_\lambda(v_r)>\ell$.
\item The targets of the arrows are vertices of $\mathcal{G}$.
\item $\mathcal{G}$ has no directed cycles, and only finitely many vertices can be reached from a given vertex.
\item For every arrow $(\lambda,\gamma)\to(\widetilde{\lambda},\widetilde{\gamma})$, we have $\widetilde{\gamma}\unrhd\gamma$, with equality if and only if the arrow has weight $1$.
\end{enumerate}
\end{lemma}

\begin{proposition}\label{prop:complexes}
Let $(\lambda,\gamma)$ be a vertex of $\mathcal{G}$ which is not a $k$-Schur vertex, and $\Psi=\Delta^k(\lambda)$.
\begin{enumerate}[(a)]
\item If $(\lambda,\gamma)$ is a zero vertex, then $C_\Psi(\gamma)\simeq0$.
\item In the case (P), there is a filtration by subcomplexes
$$C_\Psi(\gamma)=F_0\supseteq F_1\supseteq\cdots\supseteq F_{r+1}=0$$
such that $F_j/F_{j+1}\simeq t^j\,C_{\Delta^k(\widetilde{\lambda})}(\widetilde{\gamma})$, where $(\lambda,\gamma)\to(\widetilde{\lambda},\widetilde{\gamma})$ is the arrow of weight $t^j$.
The quotient map $F_0\to F_0/F_1$ is the restriction $C_\Psi(\gamma)\to C_{\Delta^k(\lambda-\epsilon_b)}(\gamma)$.
\item In the case (W), $C_\Psi(\gamma)\simeq t\,C_{\Delta^k(\widetilde{\lambda})}(\widetilde{\gamma})$ for the arrow $(\lambda,\gamma)\stackrel{t}{\longrightarrow}(\widetilde{\lambda},\widetilde{\gamma})$.
\end{enumerate}
\end{proposition}

Part (b) lifts \cite[Corollary~5.7]{BMPS}, the case (Z) of (a) lifts the vanishing in \cite[Remark~7.7]{BMPS}, and (c) lifts the $k$-Schur straightening \cite[Lemma~7.4]{BMPS}.

\begin{theorem}\label{thm:lifttomod}
Let $(\lambda,\gamma)$ be a vertex of $\mathcal{G}$.
Then $C_{\Delta^k(\lambda)}(\gamma)$ has cohomology only in degree $0$, and the Catalan module $M_{\Delta^k(\lambda)}(\gamma)$ has a filtration with one subquotient $t^wS_\nu$ for each path of weight $t^w$ from $(\lambda,\gamma)$ to a $k$-Schur vertex $(\nu,\nu)$.
If $\gamma$ is a partition, then the top quotient is the restriction $M_{\Delta^k(\lambda)}(\gamma)\twoheadrightarrow M_{\Delta^k(\gamma)}(\gamma)=S_\gamma$ of \eqref{eq:suronCatalanmodule}.
\end{theorem}

\begin{proposition}\label{prop:trick}
Let a path from $(\lambda,\gamma)$ to a $k$-Schur vertex $(\nu,\nu)$ have weight $t^w$.
Then $\nu\unrhd\gamma$, and $w=0$ if and only if $\nu=\gamma$.
If $\gamma$ is a partition, there is exactly one path from $(\lambda,\gamma)$ to $(\gamma,\gamma)$, namely the path of leftmost arrows.
\end{proposition}

\begin{figure}[!htbp]
\centering
\begin{tikzpicture}[
  v/.style={inner sep=0pt},
  g/.style={font=\small, inner sep=0pt, anchor=north, yshift=-4pt},
  w/.style={font=\small, inner sep=2pt},
  ar/.style={-{Stealth[length=2.2mm]}, line width=.6pt, black!80,
    shorten <=2pt, shorten >=2pt},
  res/.style={inner sep=0pt, anchor=north, yshift=-6pt},
]
\node[v] (A) at (0,0) {
\sweeper{%
\o{1}\O{}\X{}\x{}\x{}\x{}\\
\M{}\o{1}\X{}\X{}\x{}\x{}\\
\M{}\M{}\o{1}\X{}\X{}\x{}\\
\M{}\M{}\M{}\o{1}\X{}\X{}
\SweeperLine{1}{1}{rrrrddddlulululu}
\SweeperPath{2}{2}{rdrdr}}};
\node[g] (a) at (A.south) {$\lambda=1222$};

\node[v] (B) at (-4.5,-3.6) {
\sweeper{%
\o{1}\O{}\X{}\x{}\x{}\x{}\\
\M{}\o{1}\O{}\X{}\x{}\x{}\\
\M{}\M{}\o{1}\X{}\X{}\x{}\\
\M{}\M{}\M{}\o{1}\X{}\X{}
\SweeperLine{1}{1}{rrrrddddlulululu}
\SweeperPath{3}{3}{rdr}}};
\node[g] (b) at (B.south) {$\lambda=1122$};

\node[v] (C) at (0,-3.6) {
\sweeper{%
\o{1}\O{}\X{}\x{}\x{}\x{}\\
\M{}\o{2}\X{}\X{}\x{}\x{}\\
\M{}\M{}\o{0}\O{}\X{}\x{}\\
\M{}\M{}\M{}\o{1}\X{}\X{}
\SweeperLine{1}{1}{rrrrddddlulululu}
}};
\node[g] (c) at (C.south) {$\lambda=1212$};

\node[v] (D) at (4.5,-3.6) {
\sweeper{%
\o{1}\O{}\X{}\x{}\x{}\x{}\\
\M{}\o{2}\X{}\X{}\x{}\x{}\\
\M{}\M{}\o{1}\X{}\X{}\x{}\\
\M{}\M{}\M{}\o{0}\o{}\X{}
\SweeperLine{1}{1}{rrrrddddlulululu}
}};
\node[g] (d) at (D.south) {$\lambda=1221$};

\node[v] (E) at (-6.75,-7.2) {
\sweeper{%
\o{1}\O{}\X{}\x{}\x{}\x{}\\
\M{}\o{1}\O{}\X{}\x{}\x{}\\
\M{}\M{}\o{1}\O{}\X{}\x{}\\
\M{}\M{}\M{}\o{1}\X{}\X{}
\SweeperLine{1}{1}{rrrrddddlulululu}
\SweeperPath{4}{4}{r}}};
\node[g] (e) at (E.south) {$\lambda=1112$};

\node[v] (F) at (-2.25,-7.2) {
\sweeper{%
\o{1}\O{}\X{}\x{}\x{}\x{}\\
\M{}\o{1}\O{}\X{}\x{}\x{}\\
\M{}\M{}\o{2}\X{}\X{}\x{}\\
\M{}\M{}\M{}\o{0}\o{}\X{}
\SweeperLine{1}{1}{rrrrddddlulululu}
\SweeperPath{3}{3}{rdrr}}};
\node[g] (f) at (F.south) {$\lambda=1121$};

\node[v] (G) at (-6.75,-10.8) {
\sweeper{%
\o{1}\O{}\X{}\x{}\x{}\x{}\\
\M{}\o{1}\O{}\X{}\x{}\x{}\\
\M{}\M{}\o{1}\O{}\X{}\x{}\\
\M{}\M{}\M{}\o{1}\o{}\X{}
\SweeperLine{1}{1}{rrrrddddlulululu}}};
\node[g] (g) at (G.south) {$\lambda=1111$};

\node[v] (H) at (-2.25,-10.8) {
\sweeper{%
\o{2}\X{}\X{}\x{}\x{}\x{}\\
\M{}\o{1}\O{}\X{}\x{}\x{}\\
\M{}\M{}\o{1}\O{}\X{}\x{}\\
\M{}\M{}\M{}\o{0}\o{}\X{}
\SweeperLine{1}{1}{rrrrddddlulululu}
\SweeperPath{4}{4}{rr}}};
\node[g] (h) at (H.south) {$\lambda=2111$};

\node[v] (I) at (2.25,-10.8) {
\sweeper{%
\o{2}\X{}\X{}\x{}\x{}\x{}\\
\M{}\o{1}\O{}\X{}\x{}\x{}\\
\M{}\M{}\o{1}\O{}\X{}\x{}\\
\M{}\M{}\M{}\o{0}\o{}\o{}
\SweeperLine{1}{1}{rrrrddddlulululu}}};
\node[g] (i) at (I.south) {$\lambda=2110$};

\draw[ar] (a.south) -- node[w,above left]  {$1$}   (B.north);
\draw[ar] (a.south) -- node[w,right]       {$t$}   (C.north);
\draw[ar] (a.south) -- node[w,above right] {$t^2$} (D.north);
\draw[ar] (b.south) -- node[w,above left]  {$1$}   (E.north);
\draw[ar] (b.south) -- node[w,above right] {$t$}   (F.north);
\draw[ar] (e.south) -- node[w,left]        {$1$}   (G.north);
\draw[ar] (f.south) -- node[w,right]       {$t$}   (H.north);
\draw[ar] (H.east)  -- node[w,above]       {$1$}   (I.west);

\node[res] at (c.south) {$0$};
\node[res] at (d.south) {$0$};
\node[res] at (g.south) {$s^{(2)}_{(1,1,1,1)}$};
\node[res] at (i.south) {$s^{(2)}_{(2,1,1)}$};
\end{tikzpicture}
\caption{The vertices of $\mathcal{G}$ reachable from $\big((1,2,2,2),(1,1,1,1)\big)$.
}
\label{fig:reductiongraph}
\end{figure}
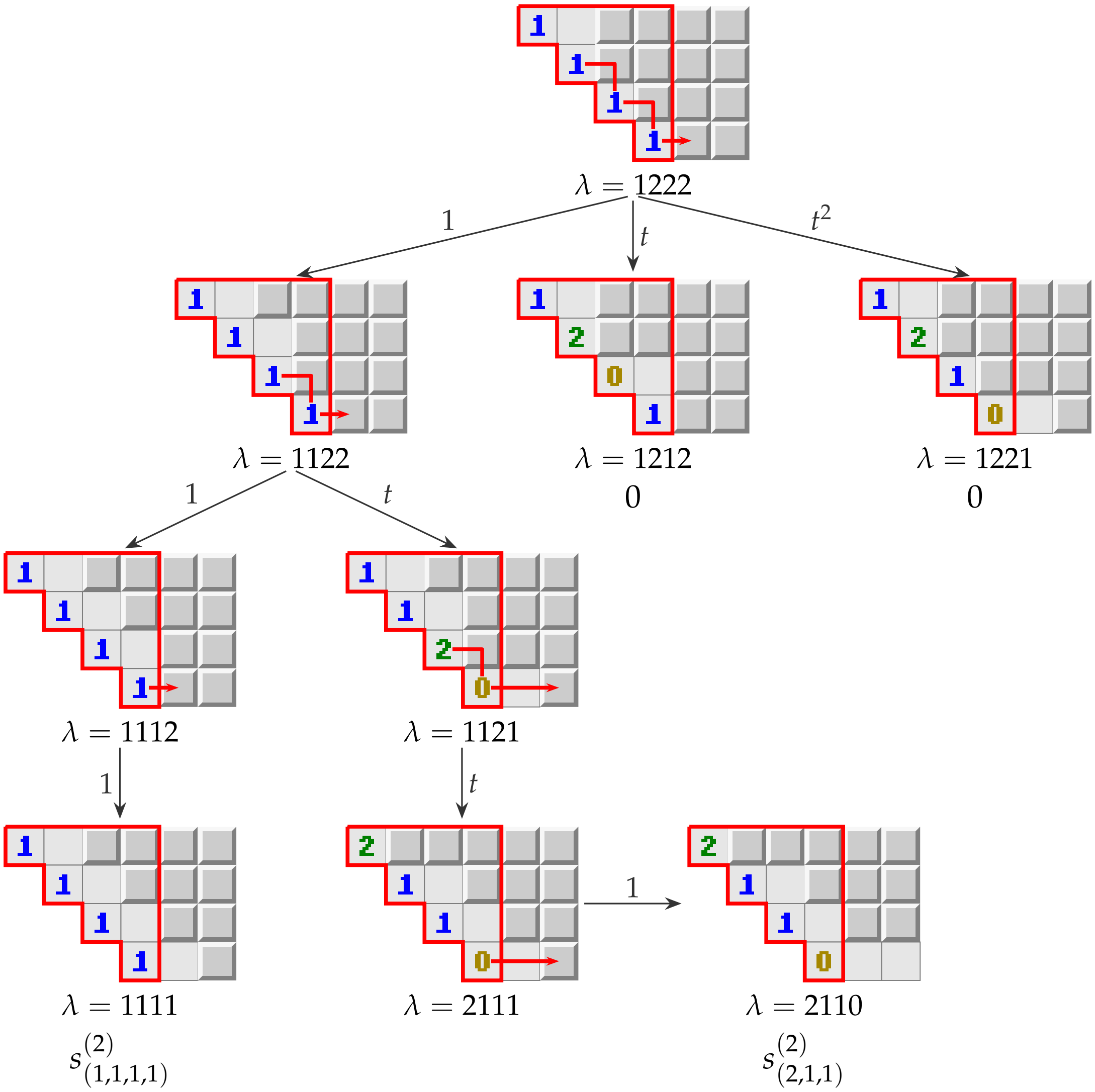

\begin{example}
Let $k=2$, $\ell=4$, $\lambda=(1,2,2,2)$ and $\gamma=(1,1,1,1)$.
The vertices reachable from $(\lambda,\gamma)$ are shown in Figure~\ref{fig:reductiongraph}.
Here $b=2$ has the downpath $2\to3\to4$, so there are three arrows of type (P), and two of their targets are zero vertices of type (Z).
There are two paths to $k$-Schur vertices, so we get an exact sequence $0\to t^2S_{(2,1,1)}\to M_{\Delta^2(\lambda)}(\gamma)\to S_{(1,1,1,1)}\to0$, and
$$H(\Delta^2(\lambda);\gamma)=s_{(1,1,1,1)}^{(2)}+t^2s_{(2,1,1)}^{(2)}.$$
\end{example}

Recall from Section~\ref{sec:catalanmodules} the Hall--Littlewood modules $K_\mu=M_{\Delta_\ell^+}(\mu)$ and the $k$-Schur modules $S_\mu=M_{\Delta^k(\mu)}(\mu)$.

\begin{corollary}\label{coro:KtoS}
Let $\mu$ be a $k$-bounded partition with $\ell(\mu)\leq\ell$.
Then the kernel of the restriction $K_\mu\twoheadrightarrow S_\mu$ has a finite filtration with subquotients $t^aS_\nu$, where $a>0$ and $\nu\rhd\mu$ is $k$-bounded.
\end{corollary}
\begin{proof}
The pair $((k^\ell),\mu)$ is a vertex of $\mathcal{G}$, as $k-\mu_i$ is nonnegative and weakly increasing in $i$, and $\Delta^k((k^\ell))=\Delta_\ell^+$.  Apply Theorem~\ref{thm:lifttomod} and Proposition~\ref{prop:trick}.
\end{proof}

\subsection{Proofs}\label{sec:proofs4}
\begin{proof}[Proof of Lemma~\ref{lem:graph}]
(a) If $\lambda$ has no ascent, the first claim is clear.
Otherwise, for $j<r$ the root $(v_j,v_{j+1})$ is removable, so $v_j+1$ is not an ascent; and the downpath from $b$ passes through the largest ascent, so $v_r+1$ is not an ascent either.  As there is no edge out of $v_r$, the description of the removable roots gives $f_\lambda(v_r)>\ell$.

(b) In the case (P), $\lambda-\epsilon_{v_j}$ is a $k$-bounded pseudo-partition by (a), and the new difference $(\lambda-\gamma)-\epsilon_b$ is nonnegative and weakly increasing, as $\lambda_b-\gamma_b>\lambda_{b-1}-\gamma_{b-1}$.
In the case (W), we have $f_\lambda(a)=b$, as $(a,b)$ is removable, and $a\neq b-1$, as $f_\lambda(b-1)=f_\lambda(b)>b$.  So $a\leq b-2$ and $\lambda_a=a+k+1-b<k$.
As $a$ is not an ascent and, by (a), $b+1$ is not an ascent, $\lambda+\epsilon_a-\epsilon_b$ is a $k$-bounded pseudo-partition.  The difference is unchanged.

(c) Every arrow preserves $|\gamma|$.
The arrows of type (P) lower $\sum_i(\lambda_i-\gamma_i)$ by $1$, and the arrows of type (W) preserve $\lambda-\gamma$ and lower $\sum_ii\lambda_i$ by $b-a>0$.  So there are no directed cycles.
A vertex $(\widetilde{\lambda},\widetilde{\gamma})$ that can be reached from $(\lambda,\gamma)$ satisfies $|\widetilde{\gamma}|=|\gamma|\leq|\widetilde{\lambda}|\leq|\lambda|$.
As $\widetilde{\lambda}_i\leq k$ for all $i$, there are finitely many such $\widetilde{\lambda}$, and for each of them finitely many $\widetilde{\gamma}$, as $\widetilde{\lambda}-\widetilde{\gamma}$ is nonnegative.

(d) In the case (P), $\widetilde{\gamma}=\gamma+\epsilon_b-\epsilon_{v_j}$ with $v_j\geq b$, and $v_j=b$ if and only if $j=0$.
In the case (W), $\widetilde{\gamma}=\gamma+\epsilon_a-\epsilon_b$ with $a<b$, and the weight is $t$.
\end{proof}

\begin{proof}[Proof of Proposition~\ref{prop:complexes}]
(O) If $\gamma_\ell<0$, then $C_\Psi(\gamma)=0$, as all weights of $\mathbb{V}^{\otimes m}$, $\mathbb{C}[\mathfrak{n}_\Psi]$ and $\bigwedge^\bullet\mathfrak{n}^*$ have nonnegative last coordinate.

(Z) As $b$ is an ascent, $f_\lambda(b-1)=f_\lambda(b)>b$, and $\Psi$ has a wall in rows $b-1,b$.
If $f_\lambda(i)=b$ for some $i$, then the largest such $i$ satisfies $f_\lambda(i+1)>b$, so $(i,b)$ is a removable root, and $i\to b$ is an edge.
Hence in the case (Z), no $i$ satisfies $f_\lambda(i)=b$, and both columns $b-1$ and $b$ of $\Psi$ consist of the roots in the rows $i$ with $f_\lambda(i)\leq b-1$.  So $\Psi$ has a ceiling in columns $b-1,b$.
As $\lambda_b-\gamma_b=\lambda_{b-1}-\gamma_{b-1}$ and $\lambda_b=\lambda_{b-1}+1$, we have $\gamma_b=\gamma_{b-1}+1$, and Lemma~\ref{lem:wall} (a) gives $C_\Psi(\gamma)\simeq0$.

(P) Put $K_j=C_\Psi(\gamma+\epsilon_b-\epsilon_{v_j})$ for $0\leq j\leq r$, so that $K_0=C_\Psi(\gamma)$.
For $j<r$, the root $(v_j,v_{j+1})=(v_j,f_\lambda(v_j))$ is removable, and removing it from $\Psi$ gives $\Delta^k(\lambda-\epsilon_{v_j})$.
So Lemma~\ref{lem:corner} gives exact sequences
$$0\longrightarrow t\,K_{j+1}\longrightarrow K_j\longrightarrow C_{\Delta^k(\lambda-\epsilon_{v_j})}(\gamma+\epsilon_b-\epsilon_{v_j})\longrightarrow0,$$
where the second map is the restriction.
By Lemma~\ref{lem:graph} (a), $f_\lambda(v_r)>\ell$, so $\Delta^k(\lambda-\epsilon_{v_r})=\Psi$, and $K_r$ is the complex of the target of the last arrow.  Let $F_j$ be the image of $t^jK_j$ in $K_0$.

(W) Put $i=b-1$ and $\Psi^+=\Psi\cup\{(a,i)\}$.
As in the proof of Lemma~\ref{lem:graph}, $f_\lambda(a)=b$ and $a<i$, and as $a$ is not an ascent, $f_\lambda(a-1)\leq i$ if $a>1$.
So $\Psi^+$ is a root ideal, $(a,i)$ is a removable root of $\Psi^+$, and both columns $i$ and $i+1$ of $\Psi^+$ consist of the roots in rows $1,\ldots,a$.
So $\Psi^+$ has a ceiling in columns $i,i+1$, and, as $b$ is an ascent, a wall in rows $i,i+1$.  As in the case (Z), $\gamma_{i+1}=\gamma_i+1$.
Let $\widetilde{\lambda}=\lambda+\epsilon_a-\epsilon_b$ and $\widetilde{\gamma}=\gamma+\epsilon_a-\epsilon_b$.
By Corollary~\ref{cor:wallremove},
$$C_\Psi(\gamma)=C_{\Psi^+\setminus(a,i)}(\gamma)\simeq t\,C_{\Psi^+}(\widetilde{\gamma}).$$
Let $F=f_\lambda(b)$.  If $F>\ell$, then $\Psi^+=\Delta^k(\widetilde{\lambda})$.
If $F\leq\ell$, then $(b,F)$ is a removable root of $\Psi^+$, as $b+1$ is not an ascent, and $\Psi^+\setminus(b,F)=\Delta^k(\widetilde{\lambda})$; so $C_{\Psi^+}(\widetilde{\gamma})\simeq C_{\Delta^k(\widetilde{\lambda})}(\widetilde{\gamma})$ by Corollary~\ref{cor:wallremove}.
\end{proof}

\begin{proof}[Proof of Proposition~\ref{prop:trick}]
By Lemma~\ref{lem:graph} (d), $\nu\unrhd\gamma$, with equality if and only if every arrow of the path has weight $1$, that is, is a leftmost arrow of type (P).  Let $\gamma$ be a partition.
Then no vertex $(\widetilde{\lambda},\gamma)$ is of type (O), (Z) or (W), as these would require $\gamma_\ell<0$ or $\gamma_b=\gamma_{b-1}+1$.
So following the leftmost arrows from $(\lambda,\gamma)$, we stay at the weight $\gamma$, and by Lemma~\ref{lem:graph} (c) we arrive at a vertex of type (S), namely $(\gamma,\gamma)$.
\end{proof}

\begin{proof}[Proof of Theorem~\ref{thm:lifttomod}]
We argue by induction along $\mathcal{G}$, which is possible by Lemma~\ref{lem:graph} (c).
For the vertices without arrows, the claim follows from Corollary~\ref{coro:surj} and Proposition~\ref{prop:complexes} (a).
Otherwise, Proposition~\ref{prop:complexes} filters $C_{\Delta^k(\lambda)}(\gamma)$ by subcomplexes whose subquotients are the shifted complexes of the targets of the arrows, from left to right.
By induction, they have cohomology only in degree $0$; hence so has $C_{\Delta^k(\lambda)}(\gamma)$, and taking $H^0$ gives a filtration of $M_{\Delta^k(\lambda)}(\gamma)$ by the shifted modules of the targets, which we refine by induction.
If $\gamma$ is a partition, the top quotient comes from the path of leftmost arrows (Proposition~\ref{prop:trick}), whose quotient maps are restrictions (Proposition~\ref{prop:complexes} (b)).
\end{proof}

\section{Proof of Theorem \ref{Thm:A}}\label{sec:proofA}

Throughout this section, we fix $m,k\geq1$, take $\ell=m$, and let $\lambda,\mu,\nu$ denote $k$-bounded partitions of $m$.
Recall that the $k$-Schur module $S_\nu=M_{\Delta_m(\nu)}(\nu)$ has $\Frob_t(S_\nu)=s^{(k)}_\nu$, is generated by $(S_\nu)_0\simeq L_\nu$, and has the simple essential socle $t^{d_\nu}L_{\theta_\nu}$ (Corollaries~\ref{coro:surj} and~\ref{coro:soc}).
We prove that the $S_\nu$ are $k$-bounded (Section~\ref{sec:Skbounded}), define the separating operators $p_\nu$ and prove that they are orthogonal to the $S_\lambda$ (Section~\ref{sec:orthogonality}), prove the vanishing of the relevant $\Ext$ groups (Section~\ref{sec:vanishing}), and deduce the rank formula (Section~\ref{sec:rank}).

\subsection{$k$-Schur modules are $k$-bounded}\label{sec:Skbounded}
Recall the Hall--Littlewood module $K_\lambda=M_{\Delta_m^+}(\lambda)$ and the cotangent bundle $E_{\Delta_m^+}=G\times_B\mathfrak{n}$ of $G/B$, where $G=GL_m$.
Let $\mathcal{N}$ be the nilpotent cone of $\mathfrak{gl}_m$, and $\pi:E_{\Delta_m^+}\to\mathcal{N}$, $[g,N]\mapsto gNg^{-1}$, the Springer resolution.
All the complexes in this subsection are considered in the $G$-equivariant derived category of constructible sheaves over $\mathcal{N}$.
Let $\mathsf{Spr}=R\pi_*\mathbb{C}[\dim\mathcal{N}]$ be the Springer sheaf. 
For $\lambda\vdash m$, let $\mathbb{O}_\lambda\subseteq\mathcal{N}$ be the nilpotent orbit of Jordan type $\lambda$, with inclusion $j_\lambda:\mathbb{O}_\lambda\to\mathcal{N}$, and put
$$\mathbb{C}_\lambda=(j_\lambda)_!\,\mathbb{C}_{\mathbb{O}_\lambda}[\dim\mathbb{O}_\lambda],\qquad\operatorname{IC}_\lambda=(j_\lambda)_{!*}\,\mathbb{C}_{\mathbb{O}_\lambda}[\dim\mathbb{O}_\lambda].$$
With these shifts, $\operatorname{IC}_\lambda$ is the perverse intersection cohomology complex of $\overline{\mathbb{O}_\lambda}$, and $\mathsf{Spr}$ is perverse since $\pi$ is semismall.
Let $G_\lambda\subseteq G$ be the centralizer of an element $N\in\mathbb{O}_\lambda$, and $\mathcal{B}_\lambda=\pi^{-1}(N)$ the Springer fibre.
We use cohomological degree $2b$ as internal degree $b$, and put
$$\tilde{K}_\lambda=\Ext^{2\bullet}(\mathbb{C}_\lambda,\mathsf{Spr}).$$
As $\pi^{-1}(\mathbb{O}_\lambda)=G\times_{G_\lambda}\mathcal{B}_\lambda$, $\tilde{K}_\lambda$ is the $G_\lambda$-equivariant homology of $\mathcal{B}_\lambda$.

\begin{cited}[Springer theory]\label{cit:springer}
\begin{enumerate}[(a)]
\item There are isomorphisms
$$\Ext^{2\bullet}(\mathsf{Spr},\mathsf{Spr})\simeq A_m,\qquad\Ext^{2\bullet}(\operatorname{IC}_\lambda,\mathsf{Spr})\simeq P_\lambda,$$
and the odd $\Ext$ groups vanish.
\item The ring $H^*_{G_\lambda}(\mathsf{pt})$ is a polynomial ring.
It acts on $\tilde{K}_\lambda$ by $A_m$-endomorphisms, and $\tilde{K}_\lambda$ is free of finite rank over it, with
$$\tilde{K}_\lambda/H^{>0}_{G_\lambda}(\mathsf{pt})\tilde{K}_\lambda\simeq H_{2*}(\mathcal{B}_\lambda)\simeq K_\lambda .$$
\item $\Ext^{\rm odd}(\mathbb{C}_\mu,\mathsf{Spr})=0$, the stalks of $\mathsf{Spr}$ have cohomology in even degrees only, and $G_\mu$ is connected with $H^{\rm odd}_{G_\mu}(\mathsf{pt})=0$.
\end{enumerate}
\end{cited}

For (a), see \cite[Proposition~5.1, \S12.6, Theorem~12.7]{Ginzburg}; for (b), see \cite[(3.1.1), Definition~3.2.3, Proposition~3.2.4, (3.2.5)--(3.2.6)]{PVdB} and \cite[Lemma~3.4.17]{Haiman}; for (c), see \cite{DLP} and \cite[Proposition~3.2.4 and the beginning of \S3.5]{PVdB}.

In (b), $H_{2*}(\mathcal{B}_\lambda)\simeq K_\lambda$ is the Springer fibre model of Hall--Littlewood functions: by De Concini and Procesi, $H^*(\mathcal{B}_\lambda)$ is a quotient $\mathbb{C}[x]/I_\lambda$ carrying Springer's representation \cite{DCP,HS}, and by Garsia--Procesi and Bergeron--Garsia, the polynomials killed by $I_\lambda(\partial)$ are the derivatives of the Garnir polynomials \cite{GP,BG}; compare Example~\ref{ex:Garnirpoly}.

\begin{lemma}\label{lem:PtoKt}
There is a surjective $A_m$-map $P_\lambda\twoheadrightarrow\tilde{K}_\lambda$ whose kernel has a finite filtration with subquotients $t^r\tilde{K}_\mu$ for $r>0$ and $\mu\lhd\lambda$.
\end{lemma}
\begin{proof}
The proof is standard Springer theory.
Let $i$ be the inclusion of $\overline{\mathbb{O}_\lambda}\setminus\mathbb{O}_\lambda$, which is the union of the orbits $\mathbb{O}_\mu$ with $\mu\lhd\lambda$.
We have a triangle
$$\mathbb{C}_\lambda\longrightarrow\operatorname{IC}_\lambda\longrightarrow i_*i^*\operatorname{IC}_\lambda\stackrel{+1}\longrightarrow .$$
By (a) and (c), the cohomology sheaves of the restriction of $\operatorname{IC}_\lambda$ to $\mathbb{O}_\mu$ are constant and live in even degrees; since $\Ext^{\rm odd}$ between constant sheaves on $\mathbb{O}_\mu$ is $H^{\rm odd}_{G_\mu}(\mathsf{pt})=0$, this restriction is a direct sum of shifts $\mathbb{C}_\mu[2r]$.
By the support condition of the intermediate extension \cite[Corollary~1.4.24 and Definition~2.1.2]{BBD}, only $r>0$ occurs.
So $i_*i^*\operatorname{IC}_\lambda$ is an iterated extension of objects $\mathbb{C}_\mu[2r]$ with $\mu\lhd\lambda$ and $r>0$.
Applying $\Ext^\bullet(-,\mathsf{Spr})$, all long exact sequences split into short ones by the odd vanishing in (a) and (c), and $\Ext^{2\bullet}(\mathbb{C}_\mu[2r],\mathsf{Spr})=t^r\tilde{K}_\mu$.  This proves the lemma.
\end{proof}

Let $F^n\tilde{K}_\lambda=H^{\geq2n}_{G_\lambda}(\mathsf{pt})\tilde{K}_\lambda$.
As $\tilde{K}_\lambda$ is free over $H^*_{G_\lambda}(\mathsf{pt})$, we have $F^n\tilde{K}_\lambda/F^{n+1}\tilde{K}_\lambda\simeq H^{2n}_{G_\lambda}(\mathsf{pt})\otimes K_\lambda$, a direct sum of copies of $t^nK_\lambda$, and $F^n\tilde{K}_\lambda$ lives in degrees $\geq n$.
So the quotient maps $\tilde{K}_\lambda\to\tilde{K}_\lambda/F^n\tilde{K}_\lambda$ and $F^1\tilde{K}_\lambda\to F^1\tilde{K}_\lambda/F^n\tilde{K}_\lambda$ are bijective in degrees $<n$, and their targets have finite filtrations by shifts of $K_\lambda$.

\begin{theorem}\label{thm:Skbounded}
The modules $\tilde{K}_\lambda$, $K_\lambda$ and $S_\lambda$ are $k$-bounded.
\end{theorem}
\begin{proof}
Every $\mu\unlhd\lambda$ is $k$-bounded, as $\mu_1\leq\lambda_1$.
By Lemma~\ref{lem:PtoKt}, Lemma~\ref{lem:kbounded} and induction on the dominance order, $\tilde{K}_\lambda$ is $k$-bounded.
Since $\tilde{K}_\lambda$ is free over the polynomial ring $H^*_{G_\lambda}(\mathsf{pt})$, the Koszul complex of the generators of this ring resolves $K_\lambda$ by sums of shifts of $\tilde{K}_\lambda$; so $K_\lambda$ is $k$-bounded.
By Corollary~\ref{coro:KtoS} and downward induction on the dominance order, $S_\lambda$ is $k$-bounded.
\end{proof}

A different proof that $S_\lambda$ is $k$-bounded is given in \cite[Corollary~8.9]{KatoCat}.

\subsection{Separating operators and orthogonality}\label{sec:orthogonality}
Recall from Section~\ref{sec:chains} the chains $a_{c0}\to a_{c1}\to\cdots$ of $\nu$, with $\operatorname{color}_\nu(a_{cd})=c$ and $\operatorname{depth}_\nu(a_{cd})=d$, the partition $\theta_\nu$ with $\theta_{\nu,c}=\nu_{a_{c0}}+\nu_{a_{c1}}+\cdots$, the integer $d_\nu=\sum_i\operatorname{depth}_\nu(i)\nu_i$, and the beads $\beta^\nu_i=i-\rho_{\nu,i}$ of the core $\rho_\nu$.
Recall also the numbering $T_\nu$ of $\nu$ row by row from Section~\ref{sec:young}.  Give a box of $\nu$ in row $i$ the color $\operatorname{color}_\nu(i)$.
Let $\Theta_\nu$ be a numbering of $\theta_\nu$ whose $c$-th row consists of the numbers $T_\nu(b)$ of the boxes $b$ of color $c$, and give each $n\in\{1,\ldots,m\}$ the color of its row in $\Theta_\nu$.

A \emph{colored filling} of a partition $\lambda$ assigns to each box a pair $(c,d)\in\{1,\ldots,k+1\}\times\mathbb{Z}_{\geq0}$, injectively in each column, up to permutations inside the columns.
Its \emph{content} is the vector counting the colors $c$, and its \emph{degree} is the sum of the $d$'s.

\begin{lemma}\label{lem:fillings}
$\operatorname{Sym}_{\Theta_\nu}(A_m)_j\operatorname{Alt}_{T_\lambda}$ has a basis indexed by the colored fillings of $\lambda$ of content $\theta_\nu$ and degree $j$.
\end{lemma}
\begin{proof}
The space $(A_m)_j$ has the basis $x^\alpha w$ with $|\alpha|=j$ and $w\in S_m$.
We attach to $x^\alpha w$ the filling of $\lambda$ which sends the box $T_\lambda^{-1}(n)$ to the pair (color of $w(n)$, $\alpha_{w(n)}$).
Left multiplication by the row group of $\Theta_\nu$ keeps the filling, and two monomials with the same filling differ by such a multiplication; right multiplication by column permutations permutes the filling inside the columns.
If a column carries a pair twice, the transposition $\sigma$ of these two boxes satisfies $x^\alpha w\sigma=vx^\alpha w$ for some $v$ in the row group, and $\sigma\operatorname{Alt}_{T_\lambda}=-\operatorname{Alt}_{T_\lambda}$; so $\operatorname{Sym}_{\Theta_\nu}x^\alpha w\operatorname{Alt}_{T_\lambda}=0$.
Otherwise $\operatorname{Sym}_{\Theta_\nu}x^\alpha w\operatorname{Alt}_{T_\lambda}\neq0$, and different fillings give disjoint supports. 
\end{proof}

By Proposition~\ref{prop:core}, $\beta^\nu_{a_{cd}}=\beta^\nu_{a_{c0}}+(k+1)d$.  We call it the \emph{energy} of the pair $(c,d)$.
Since $(c,d)\mapsto a_{cd}$ is a bijection onto $\mathbb{Z}_{\geq1}$, the energies of the pairs are the beads $\beta^\nu_1<\beta^\nu_2<\cdots$, each once.

\begin{proposition}\label{prop:first}
\begin{enumerate}[(a)]
\item If $L_{\theta_\nu}$ occurs in $(P_\lambda)_j$, then
$$(k+1)(j-d_\nu)\geq\langle\beta^\nu,\lambda-\nu\rangle=\sum_i\beta^\nu_i(\lambda_i-\nu_i).$$
\item We have $e_{\theta_\nu}(A_m)_je_\nu=0$ for $j<d_\nu$, and the space $e_{\theta_\nu}(A_m)_{d_\nu}e_\nu$ is one-dimensional.
\end{enumerate}
\end{proposition}
\begin{proof}
Up to conjugation by permutations, $e_{\theta_\nu}$ and $e_\lambda$ are multiples of $\operatorname{Sym}_{\Theta_\nu}\operatorname{Alt}_{\Theta_\nu}$ and $\operatorname{Sym}_{T_\lambda}\operatorname{Alt}_{T_\lambda}$.
So the multiplicity of $L_{\theta_\nu}$ in $(P_\lambda)_j=(A_m)_je_\lambda$, which is the dimension of $e_{\theta_\nu}(A_m)_je_\lambda$, is at most the dimension of $\operatorname{Sym}_{\Theta_\nu}(A_m)_j\operatorname{Alt}_{T_\lambda}$.

(a) By Lemma~\ref{lem:fillings}, there is a colored filling of $\lambda$ of content $\theta_\nu$ and degree $j$.
Its total energy is $(k+1)j+\sum_c\theta_{\nu,c}\beta^\nu_{a_{c0}}$.
A column of height $h$ carries $h$ distinct pairs, so its energy is at least $\beta^\nu_1+\cdots+\beta^\nu_h$.
Summing over the columns,
$$(k+1)j+\sum_c\theta_{\nu,c}\beta^\nu_{a_{c0}}\geq\sum_i\beta^\nu_i\lambda_i .$$
For $\lambda=\nu$, the filling sending a box in row $i$ to $(\operatorname{color}_\nu(i),\operatorname{depth}_\nu(i))$ has content $\theta_\nu$ and degree $d_\nu$, and gives equality, since a column of height $h$ uses the rows $1,\ldots,h$.  Subtracting proves (a).

(b) For $\lambda=\nu$, (a) gives $j\geq d_\nu$, and for $j=d_\nu$ equality forces the filling above.
So the dimension of $e_{\theta_\nu}(A_m)_{d_\nu}e_\nu$ is at most $1$.  It is nonzero, since $P_\nu\twoheadrightarrow S_\nu$ reaches the socle $t^{d_\nu}L_{\theta_\nu}$.
\end{proof}

Part (b) is also due to \cite{Chen}.
Indeed, by \eqref{eq:injective} the space $e_{\theta_\nu}(A_m)_de_\nu$ has the same dimension as $\Hom_{A_m}(P_\nu,t^dP^\vee_{\theta_\nu})$, and $\rho_\nu/\eta_\nu$ links $\nu$ to $\theta_\nu$ with $|\eta_\nu|=d_\nu$ (Lemma~\ref{lem:skew} (a)), so (b) is the first statement of Theorem~\ref{cit:chen} for $\rho_\nu/\eta_\nu$.
Conversely, the same argument, with the beads of the core of a $k$-bounded partition $\gamma$, shows that $\Hom_{A_m}(P_\xi,t^dP^\vee_{\theta_\gamma(\xi)})=0$ for $d<d_\gamma(\xi)$ and is one-dimensional for $d=d_\gamma(\xi)$; by Lemma~\ref{lem:skew} (b), this gives another proof of the first statement of Theorem~\ref{cit:chen}.

\begin{definition}\label{def:separating}
Let $p_\nu$ be a nonzero element of the one-dimensional space $e_{\theta_\nu}(A_m)_{d_\nu}e_\nu$.
We call $p_\nu$ the \emph{separating operator} of $\nu$.
\end{definition}

So $p_\nu$ is unique up to scalar, homogeneous of degree $d_\nu$, and $p_\nu=e_{\theta_\nu}p_\nu e_\nu$.
By the proof above, up to a scalar and left multiplication by a permutation, $p_\nu$ is
$$\operatorname{Sym}_{\Theta_\nu}\Big(\prod_{\text{boxes }b\text{ of }\nu}x_{T_\nu(b)}^{\operatorname{depth}_\nu(\mathrm{row}(b))}\Big)\operatorname{Alt}_{T_\nu}.$$
This is Chen's element \cite[Definition~4.5.2, Propositions~4.5.3--4.5.4]{Chen}.

\begin{example}
\label{ex:run-sep}
For $\nu=(2,1)$, all boxes have color $1$, and only the box numbered $3$ has depth $1$.
So $\Theta_\nu$ is a numbering of $\theta_\nu=(3)$, and $p_{21}$ is a multiple of $\big(\sum_{w\in S_3}w\big)\,x_3\,\big(1-(13)\big)$.
For $\nu=(1,1,1)$, the boxes numbered $1,2,3$ have colors $1,2,1$ and depths $0,0,1$.
So $\Theta_\nu$ has the rows $\{1,3\}$ and $\{2\}$, and $p_{111}$ is a multiple of $\big(1+(13)\big)\,x_3\sum_{w\in S_3}\operatorname{sgn}(w)\,w$.  Both operators have degree $1$.
In the derivative model of Example~\ref{ex:run-garnir}, $p_{21}$ maps $(y_3-y_1)\,\mathbf{u}_1^{\otimes3}\in(S_{21})_0$ to a nonzero multiple of $\mathbf{u}_1^{\otimes3}\in(S_{21})_1$.
\end{example}

The orthogonality of the separating operators rests on the following inequality for cores.

\begin{lemma}
\label{lem:coreineq}
For $k$-bounded partitions $\lambda,\mu\vdash m$,
$$2\,\langle\rho_\lambda-\rho_\mu,\lambda-\mu\rangle\geq\|\lambda-\mu\|^2 .$$
\end{lemma}
\begin{proof}
Write $f=f_\lambda$, $D_i=\rho_{\lambda,i}-\rho_{\mu,i}=\beta^\mu_i-\beta^\lambda_i$ and $\delta_i=\lambda_i-\mu_i=f_\mu(i)-f(i)$.
Since $2D\delta-\delta^2=D^2-(D-\delta)^2$, we must show $\sum_i\big(D_i^2-(D_i-\delta_i)^2\big)\geq0$.  We can picture the positions of the beads as follows.
$$
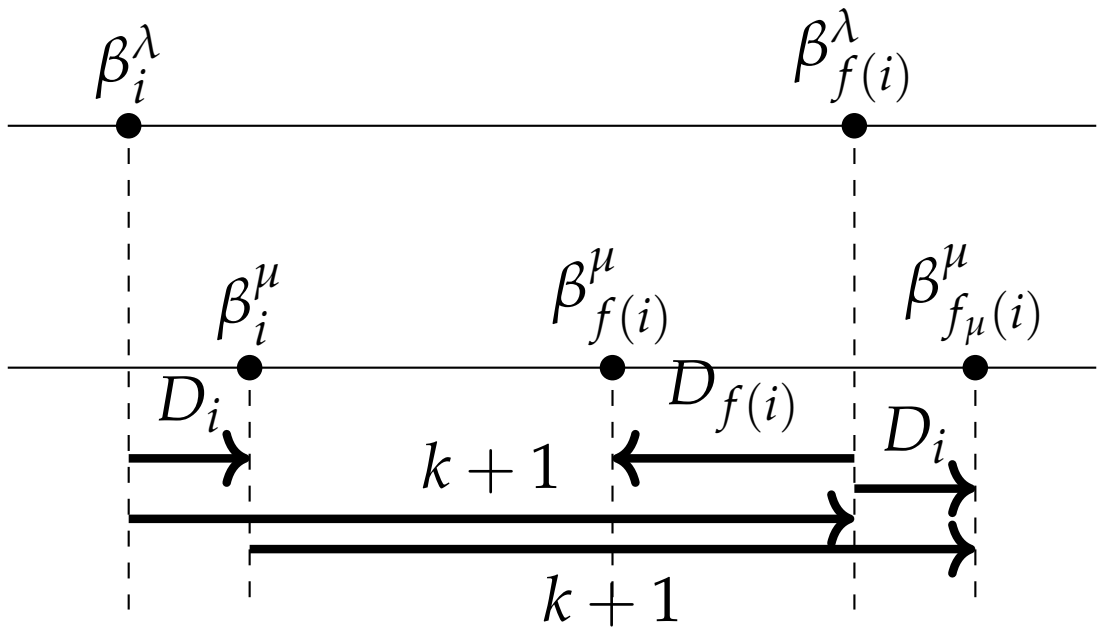
\begin{tikzpicture}[scale=0.8]
\node (l) at (0,2){}; \node at (0,2) [above] {\(\beta^\lambda_i\)};
\node (r) at (6,2){}; \node at (6,2) [above] {\(\beta^\lambda_{f(i)}\)};
\node (L) at (1,0){}; \node at (1,0) [above] {\(\beta^\mu_i\)};
\node (R) at (4,0){}; \node at (4,0) [above] {\(\beta^\mu_{f(i)}\)};
\node(RR) at (7,0){}; \node at (7,0) [above] {\(\beta^\mu_{f_\mu(i)}\)};
\foreach \x in {0,6}
    {\fill (\x,2) circle (3pt);}
\foreach \x in {1,4,7}
    {\fill (\x,0) circle (3pt);}
\draw(-1,0) to (8,0); \draw(-1,2) to (8,2);
\draw[dashed] (l) -- +(0,-4);
\draw[dashed] (r) -- +(0,-4);
\draw[dashed] (L) -- +(0,-2);
\draw[dashed] (R) -- +(0,-2);
\draw[dashed](RR) -- +(0,-2);
\draw[ultra thick,->] (0,-.75) --node[above] {\(D_i\)} (1,-.75);
\draw[ultra thick,->] (6,-1) --node[above] {\(D_i\)} (7,-1);
\draw[ultra thick,<-] (4,-.75) --node[above] {\(D_{f(i)}\)} (6,-.75);
\draw[ultra thick,->] (0,-1.25) --node[above] {\(k+1\)} (6,-1.25);
\draw[ultra thick,->] (1,-1.5) --node[below] {\(k+1\)} (7,-1.5);
\end{tikzpicture}$$
By Proposition~\ref{prop:core}, $\beta^\mu_{f(i)}=\beta^\lambda_{f(i)}+D_{f(i)}$ and $\beta^\mu_{f_\mu(i)}=\beta^\lambda_{f(i)}+D_i$.
So $\delta_i$ is the signed number of beads of $\rho_\mu$ between them: $\delta_i=\sum_{u\in\mathbb{Z}}\chi_i(u)$, where $\chi_i(u)=\mathbf{1}_{D_i\geq u}-\mathbf{1}_{D_{f(i)}\geq u}$ if $\beta^\lambda_{f(i)}+u$ is a bead of $\rho_\mu$, and $\chi_i(u)=0$ otherwise.
Thus $\chi_i(u)$ is nonzero for exactly $|\delta_i|$ values of $u$, where it is the sign of $\delta_i$; these $u$ are $\leq D_i$ if $\delta_i>0$, and $>D_i$ if $\delta_i<0$.

First fix $i$.
As $\sum_{u=a+1}^b(2u-1)=b^2-a^2$, a sum of $2u-1$ over $n$ distinct integers $u\leq D_i$ is at most $D_i^2-(D_i-n)^2$, and over $n$ distinct integers $u>D_i$ it is at least $(D_i+n)^2-D_i^2$.
So
$$D_i^2-(D_i-\delta_i)^2\geq\sum_{u\in\mathbb{Z}}(2u-1)\chi_i(u).$$
Then fix $u$.  Let $Y$ be the set of $r\geq1$ such that $\beta^\lambda_r+u$ is a bead of $\rho_\mu$.
Then $f(Y)\subseteq Y$, since $\beta^\lambda_{f(r)}=\beta^\lambda_r+k+1$ and the beads of $\rho_\mu$ are closed under adding $k+1$; in particular $Y\subseteq f^{-1}(Y)$.
We have
$$\sum_{i\geq1}\chi_i(u)=\sum_{i\in f^{-1}(Y)}\mathbf{1}_{D_i\geq u}-\sum_{r\in Y\cap f(\mathbb{Z}_{\geq1})}\mathbf{1}_{D_r\geq u}.$$
For $i$ big enough, $D_i=0$, so $\mathbf{1}_{D_i\geq u}$ is $0$ if $u>0$ and $1$ if $u\leq0$.
So for $u>0$ the terms indexed by $Y\cap f(\mathbb{Z}_{\geq1})$ cancel, and only $f^{-1}(Y)\setminus Y$ and $Y\setminus f(\mathbb{Z}_{\geq1})$ remain:
$$\sum_{i\geq1}\chi_i(u)=\sum_{i\in f^{-1}(Y)\setminus Y}\mathbf{1}_{D_i\geq u}+\sum_{r\in Y\setminus f(\mathbb{Z}_{\geq1})}\mathbf{1}_{D_r\geq u}\geq0 .$$
For $u\leq0$ the same cancellation, applied to $\mathbf{1}_{D\geq u}-1=-\mathbf{1}_{D<u}$, gives
$$\sum_{i\geq1}\chi_i(u)=-\sum_{i\in f^{-1}(Y)\setminus Y}\mathbf{1}_{D_i<u}-\sum_{r\in Y\setminus f(\mathbb{Z}_{\geq1})}\mathbf{1}_{D_r<u}\leq0 .$$
So $(2u-1)\sum_{i\geq1}\chi_i(u)\geq0$ for all $u$, and summing the bound for fixed $i$ over $i$ proves the lemma.
\end{proof}

\begin{corollary}\label{cor:twocycle}
If $\lambda\neq\mu$, $L_{\theta_\mu}$ occurs in $(P_\lambda)_i$ and $L_{\theta_\lambda}$ occurs in $(P_\mu)_j$, then $i+j>d_\lambda+d_\mu$.
\end{corollary}
\begin{proof}
Add the two bounds of Proposition~\ref{prop:first} (a).
Since $\beta^\mu-\beta^\lambda=\rho_\lambda-\rho_\mu$, Lemma~\ref{lem:coreineq} gives
\[(k+1)(i+j-d_\lambda-d_\mu)\geq\langle\rho_\lambda-\rho_\mu,\lambda-\mu\rangle\geq\tfrac12\|\lambda-\mu\|^2>0 .\qedhere\]
\end{proof}

In the notation of \cite[Section~10]{KatoCat}, Corollary~\ref{cor:twocycle} says that $e_k(\lambda,\mu)+e_k(\mu,\lambda)>0$ for $\lambda\neq\mu$; this is the case of cycles of length two in \cite[Hypothesis~10.2]{KatoCat}.
Compare also Proposition~\ref{prop:first} (a) with \cite[Lemma~A.2]{KatoCat}.

Let us consider the submodule $A_mp_\nu\subseteq A_me_\nu=P_\nu$.

\begin{theorem}\label{thm:orthogonality}
$\dim\Hom_{A_m}(t^bA_mp_\nu,t^aS_\lambda)=1$ if $(\nu,b)=(\lambda,a)$, and $0$ otherwise.
\end{theorem}
\begin{proof}
Let $\phi\neq0$.
Then $\phi(p_\nu)\neq0$ lies in $e_{\theta_\nu}(t^aS_\lambda)$, so $L_{\theta_\nu}$ occurs in $(S_\lambda)_i$ with $i=b-a+d_\nu$, hence in $(P_\lambda)_i$.  The image of $\phi$ is a nonzero submodule of $t^aS_\lambda$, so it contains the socle $t^{a+d_\lambda}L_{\theta_\lambda}$.
Lifting along $t^bA_mp_\nu\twoheadrightarrow\operatorname{im}\phi$, we see that $L_{\theta_\lambda}$ occurs in $(A_mp_\nu)_j\subseteq(P_\nu)_j$ with $j=a-b+d_\lambda$.
As $i+j=d_\nu+d_\lambda$, Corollary~\ref{cor:twocycle} forces $\lambda=\nu$; then Proposition~\ref{prop:first} (a) gives $i,j\geq d_\nu$, so $a=b$.
Now $\phi(p_\nu)$ lies in the line $e_{\theta_\nu}(S_\nu)_{d_\nu}$, and $\phi$ is determined by $\phi(p_\nu)$; so the dimension is at most $1$.

Conversely, the composition $P_\nu\twoheadrightarrow S_\nu\hookrightarrow t^{d_\nu}P^\vee_{\theta_\nu}$ of Theorem~\ref{thm:skew} is nonzero.
By \eqref{eq:injective} it is given by a nonzero $S_m$-map from $(P_\nu)_{d_\nu}$ to $L_{\theta_\nu}$, which cannot vanish on $p_\nu$, since the $L_{\theta_\nu}$-isotypic part of $(P_\nu)_{d_\nu}$ is generated by $e_{\theta_\nu}(A_m)_{d_\nu}e_\nu=\mathbb{C}p_\nu$.
So $P_\nu\twoheadrightarrow S_\nu$ restricts to a nonzero map on $A_mp_\nu$.
\end{proof}

In particular, every map $t^bA_mp_\nu\to t^aS_\lambda$ extends to $t^bP_\nu$.
The long exact sequence of $0\to A_mp_\nu\to P_\nu\to P_\nu/A_mp_\nu\to0$ gives the following.

\begin{corollary}\label{cor:Ext1}
$\Ext^1_{A_m}(t^b(P_\nu/A_mp_\nu),t^aS_\lambda)=0$ for all $a,b$ and $\lambda$.
\end{corollary}

\subsection{Vanishing}\label{sec:vanishing}
We now push Corollary~\ref{cor:Ext1} to all degrees and to all $k$-bounded modules.

\begin{lemma}\label{lem:window}
Let $Z$ be a finitely generated graded module and $i\geq0$.
There is a finite set $I\subset\mathbb{Z}$ such that every map $M\to M'$ of graded modules which is bijective in all degrees in $I$ induces $\Ext^i(Z,M)\simeq\Ext^i(Z,M')$.
\end{lemma}
\begin{proof}
Use a resolution $Q_\bullet\to Z$ by finitely generated projective modules.
As $\Hom(t^cP_\eta,M)$ is $e_\eta M_c$, the complex $\Hom(Q_\bullet,M)$ in cohomological degrees $i-1,i,i+1$ only involves $M$ in the degrees of the generators of $Q_{i-1},Q_i,Q_{i+1}$.
\end{proof}

\begin{lemma}\label{lem:propagation}
We have
$$\Ext^i(P_\mu/A_mp_\mu,t^aS_\lambda)=0,\qquad\Ext^i(P_\mu/A_mp_\mu,t^aP_\lambda)=0$$
for all $i\geq1$, all $a$, and all $k$-bounded $\lambda,\mu$.
\end{lemma}
\begin{proof}
Let $Z=P_\mu/A_mp_\mu$.
For $i\geq1$, let $\mathcal V_i$ be the class of graded modules $V$ with finite-dimensional graded pieces such that $\Ext^i(Z,t^aV)=\Ext^i(Z,t^a\mathbb{D}V)=0$ for all $a$.  It is closed under extensions.
We show that $S_\lambda\in\mathcal V_i$ for all $\lambda$, by induction on $i$.
For $i=1$, we use Corollary~\ref{cor:Ext1} and $\mathbb{D}S_\lambda\simeq t^{-d_\lambda}S_{\lambda^\omega}$ (Corollary~\ref{cor:kSchurskew}).  Assume $S_\lambda\in\mathcal V_i$ for all $\lambda$.
\begin{itemize}
\item By Corollary~\ref{coro:KtoS}, $K_\lambda\in\mathcal V_i$.
\item The quotients of $\tilde{K}_\lambda$ and of $F^1\tilde{K}_\lambda$ by $F^n\tilde{K}_\lambda$ are filtered by shifts of $K_\lambda$, so they lie in $\mathcal V_i$.
The quotient maps are bijective in degrees $<n$, and after applying $\mathbb{D}$ they become injections which are bijective in degrees $>-n$.  For $n$ large, Lemma~\ref{lem:window} gives $\tilde{K}_\lambda\in\mathcal V_i$ and $F^1\tilde{K}_\lambda\in\mathcal V_i$.
\item By Lemma~\ref{lem:PtoKt}, $P_\lambda\in\mathcal V_i$, since all $\mu\unlhd\lambda$ are $k$-bounded.
\item Let $W_\lambda$ be the kernel of $P_\lambda\twoheadrightarrow\tilde{K}_\lambda\twoheadrightarrow K_\lambda\twoheadrightarrow S_\lambda$.
It is filtered by the kernels of the three maps, which are in $\mathcal V_i$ by the steps above; so $W_\lambda\in\mathcal V_i$.
\item In $0\to\mathbb{D}S_\lambda\to\mathbb{D}P_\lambda\to\mathbb{D}W_\lambda\to0$ the middle term is injective by \eqref{eq:injective}, so
$$\Ext^{i+1}(Z,t^a\mathbb{D}S_\lambda)\simeq\Ext^i(Z,t^a\mathbb{D}W_\lambda)=0 .$$
\end{itemize}
As $\mathbb{D}$ permutes the $S_\lambda$ up to shifts, $S_\lambda\in\mathcal V_{i+1}$ for all $\lambda$.
This completes the induction, and the third step gives $P_\lambda\in\mathcal V_i$ for all $i\geq1$.
\end{proof}

\begin{theorem}\label{thm:highervanishing}
Let $M$ be a $k$-bounded module, and $i>0$.  Then $\Ext^i(t^j(P_\nu/A_mp_\nu),M)=0$ for all $j$.
As a result, the restriction along $A_mp_\nu\subseteq P_\nu$ and the evaluations at $e_\nu$ and $p_\nu$ give a commutative diagram
$$\xymatrix@C=1.2pc{
\Hom(t^jP_\nu,M)\ar@{->>}[r]\ar[d]^{\wr}&\Hom(t^jA_mp_\nu,M)\ar[d]^{\wr}\\
e_\nu M_j\ar@{->>}[r]^{p_\nu}&p_\nu M_j.}$$
\end{theorem}
\begin{proof}
Let $0\to Q_s\to\cdots\to Q_0\to M\to0$ be a resolution by direct sums of modules $t^aP_\lambda$, whose kernels are $k$-bounded.
By Lemma~\ref{lem:propagation} and dimension shifting,
\begin{align*}
\Ext^i(t^j(P_\nu/A_mp_\nu),M)&\simeq\Ext^{i+1}(t^j(P_\nu/A_mp_\nu),\ker[Q_0\to M])\\
&\simeq\cdots\simeq\Ext^{i+s}(t^j(P_\nu/A_mp_\nu),Q_s)=0
\end{align*}
for $i>0$.  So every map $t^jA_mp_\nu\to M$ extends to $t^jP_\nu$.
The maps $t^jP_\nu\to M$ correspond to the elements of $e_\nu M_j$, and $p_\nu e_\nu=p_\nu$; so evaluation at $p_\nu$ gives the diagram.
\end{proof}

\subsection{The rank formula}\label{sec:rank}
\begin{proof}[Proof of Theorem~\ref{Thm:A}]
By Theorem~\ref{thm:highervanishing}, the functor $M\mapsto p_\nu M_j$ on $k$-bounded modules is isomorphic to $\Hom(t^jA_mp_\nu,-)$, so it is left exact; and it preserves surjections.
So it is exact on short exact sequences of $k$-bounded modules.
Consider the formula
\begin{equation}\label{eq:rankformula}
\Frob_t(M)=\sum_\nu\Big(\sum_jt^j\dim p_\nu M_j\Big)s^{(k)}_\nu .
\end{equation}
Both sides are additive on short exact sequences of $k$-bounded modules and compatible with shifts.
By Theorems~\ref{thm:orthogonality} and~\ref{thm:highervanishing}, the dimension of $p_\nu(S_\lambda)_j$ is $1$ if $(\nu,j)=(\lambda,0)$, and $0$ otherwise; as $\Frob_t(S_\lambda)=s^{(k)}_\lambda$, \eqref{eq:rankformula} holds for $S_\lambda$.
By Corollary~\ref{coro:KtoS}, it holds for $K_\lambda$, hence for the quotients $\tilde{K}_\lambda/F^n\tilde{K}_\lambda$.
As $\tilde{K}_\lambda\to\tilde{K}_\lambda/F^n\tilde{K}_\lambda$ is bijective in degrees $<n$, the coefficients of $t^j$ in \eqref{eq:rankformula} agree for these two modules when $n\gg0$;
so \eqref{eq:rankformula} holds for $\tilde{K}_\lambda$.  By Lemma~\ref{lem:PtoKt}, it holds for $P_\lambda$.
Finally, every $k$-bounded module has a finite resolution by sums of modules $t^aP_\lambda$; so \eqref{eq:rankformula} holds for every $k$-bounded module.
\end{proof}

The coefficients in Theorem~\ref{Thm:A} are unique: the $s^{(k)}_\nu$ are linearly independent, since $S_\nu$ is a quotient of $K_\nu$, whose composition factors are $L_\nu$, once, and $L_\mu$ with $\mu\rhd\nu$ \cite[III.6]{Mac}.

\begin{corollary}\label{cor:irreducible}
Each $S_\nu$ has no proper nonzero $k$-bounded submodule.
\end{corollary}
\begin{proof}
Let $0\neq M\subseteq S_\nu$ be $k$-bounded.
Then $p_\mu M_j\subseteq p_\mu(S_\nu)_j$, which is zero unless $(\mu,j)=(\nu,0)$, in which case it is one-dimensional.  By Theorem~\ref{Thm:A}, $\Frob_t(M)=c\,s^{(k)}_\nu$ with $c\in\{0,1\}$; as $M\neq0$, $c=1$ and $M=S_\nu$.
\end{proof}

So the skew-linked modules $\mathsf{M}_{\nu,\theta_\nu}\simeq S_\nu$ are irreducible objects of the category, as predicted by \cite[Conjecture~5.1.2]{Chen}.
We do not know whether there are other irreducible objects; for finite-dimensional modules, this asks whether every finite-dimensional $k$-bounded module has a filtration by shifted $k$-Schur modules.

\section{Proofs of Theorems \ref{Thm:B}, \ref{Thm:C} and \ref{Thm:D}}\label{sec:proofB}

\subsection{Theorem B}\label{sec:thmB}
We deduce Theorem~\ref{Thm:B} from a generation theorem of Achar for coherent sheaves on the nilpotent cone $\mathcal{N}_\ell$ of $\mathfrak{gl}_\ell$.
Recall $E_\Psi=G\times_B\mathfrak{n}_\Psi$ and the line bundles $\mathcal{O}(\gamma)$ from Section~\ref{sec:geomodel}, and the Springer resolution $\pi:E_{\Delta_\ell^+}\to\mathcal{N}_\ell$, $[g,N]\mapsto gNg^{-1}$, from Section~\ref{sec:Skbounded}.
Consider the \emph{Andersen--Jantzen complexes}
$$\mathcal{A}_\gamma=R\pi_*\mathcal{O}(\gamma)\in D^b\operatorname{Coh}^{G\times\mathbb{C}^\times}(\mathcal{N}_\ell)\qquad(\gamma\in\mathbb{Z}^\ell),$$
where $\mathbb{C}^\times$ acts on $\mathcal{N}_\ell$ and on the fibres of $E_{\Delta_\ell^+}$ by scaling.  Let $\gamma^+$ be the decreasing rearrangement of $\gamma$.

\begin{cited}[Achar]\label{cit:achar}
$\mathcal{A}_\gamma$ lies in the triangulated subcategory generated by the internal and cohomological shifts of the $\mathcal{A}_\nu$ with $\nu$ dominant, $|\nu|=|\gamma|$ and $\nu\unlhd\gamma^+$.
\end{cited}

This is not stated verbatim in \cite{AcharAJ}; it is the induction in Achar's Lemma~5.3 together with the proof of his Proposition~6.1, which runs over the dominant $\nu$ with $|\nu|=|\gamma|$ and $\nu\unlhd\gamma^+$.
Achar works with $SL_\ell$ and the negative Borel subgroup, and doubles degrees: his weight is our $-\gamma$, and his degree $-2a$ is our internal degree $a$.
The statement descends along $SL_\ell\times\mathbb{C}^\times\twoheadrightarrow GL_\ell$, $(g,c)\mapsto cg$, with the central character fixed by $|\gamma|$.

Recall the $k$-bounded complexes of Section~\ref{sec:kboundedmodules}.

\begin{theorem}\label{thm:band}
Let $\mu\in\mathbb{Z}^\ell$ with $|\mu|=m$ and $\mu_i\leq k$ for all $i$, and let $\Psi$ be a root ideal containing
$$\Delta^k(\mu)=\{(i,j)\in\Delta_\ell^+:\ j\geq i+k+1-\mu_i\}.$$
Then the Catalan complex $C_\Psi(\mu)$ is $k$-bounded.
\end{theorem}
\begin{proof}
Let us first consider the full root ideal, and show that $C_{\Delta_\ell^+}(\gamma)$ is $k$-bounded if $\max_i\gamma_i\leq k$.
The functor $\mathcal F\mapsto\big(\Gamma(\mathcal{N}_\ell,\mathcal F)\otimes\mathbb{V}^{\otimes m}\big)^G$, where $x_r$ acts by the tautological matrix on the $r$-th tensor factor, is exact, since $\mathcal{N}_\ell$ is affine and $G$ is reductive.
By Theorem~\ref{thm:Catandcot}, it sends $\mathcal{A}_\gamma$ to $C_{\Delta_\ell^+}(\gamma)$.
By Theorem~\ref{cit:achar}, $C_{\Delta_\ell^+}(\gamma)$ lies in the triangulated category generated by the shifts of the $C_{\Delta_\ell^+}(\nu)$ with $\nu$ dominant and $\nu\unlhd\gamma^+$.
These $\nu$ satisfy $\nu_1\leq\gamma^+_1\leq k$, so $((k^\ell),\nu)$ is a vertex of $\mathcal{G}$.  If $\nu_\ell<0$, it is a zero vertex, and $C_{\Delta_\ell^+}(\nu)\simeq0$ by Proposition~\ref{prop:complexes} (a).
Otherwise $C_{\Delta_\ell^+}(\nu)\simeq K_\nu$ (Corollary~\ref{coro:surj}), which is $k$-bounded by Theorem~\ref{thm:Skbounded}.

Next, $E_\Psi\subseteq E_{\Delta_\ell^+}$ is the zero locus of the tautological section of the vector bundle $G\times_B(\mathfrak{n}/\mathfrak{n}_\Psi)$, and this section is regular.
Filtering $\mathfrak{n}/\mathfrak{n}_\Psi$ by $B$-submodules, we see that the $s$-th term of the Koszul resolution of $\mathcal{O}_{E_\Psi}\otimes\mathcal{O}(\mu)$ is filtered by the line bundles $\mathcal{O}(\gamma_I)$ with shift $t^s$, where
$$\gamma_I=\mu+\sum_{(a,b)\in I}(\epsilon_a-\epsilon_b)\qquad\text{for }I\subseteq\Delta_\ell^+\setminus\Psi,\ |I|=s .$$
Hence $C_\Psi(\mu)$ lies in the triangulated category generated by the complexes $t^sC_{\Delta_\ell^+}(\gamma_I)$.
The $i$-th coordinate of $\gamma_I$ grows only through roots $(i,b)\notin\Psi$.
As $\Psi\supseteq\Delta^k(\mu)$, these satisfy $i< b\leq i+k-\mu_i$, so $(\gamma_I)_i\leq\mu_i+(k-\mu_i)=k$.  We conclude by the first step.
\end{proof}

\begin{proof}[Proof of Theorem~\ref{Thm:B}]
By Theorem~\ref{thm:band} for $\mu=\lambda$, the complex $C_\Psi(\lambda)$ is $k$-bounded.
By Corollary~\ref{coro:surj}, it has cohomology only in degree $0$, so it is quasi-isomorphic to $M_\Psi(\lambda)$, which is therefore $k$-bounded.
As $\Frob_tM_\Psi(\lambda)=H(\Psi;\lambda)$ (Corollary~\ref{coro:surj}), the second part follows from Theorem~\ref{Thm:A}. 
\end{proof}

\begin{corollary}[monotonicity]\label{cor:monotone}
If $\Delta^k(\lambda)\subseteq\Phi\subseteq\Psi$ are root ideals, then $H(\Psi;\lambda)-H(\Phi;\lambda)$ is $k$-Schur positive.
\end{corollary}
\begin{proof}
The restriction $M_\Psi(\lambda)\to M_\Phi(\lambda)$ is surjective (Corollary~\ref{coro:surj}), and both modules are $k$-bounded by Theorem~\ref{Thm:B}.  So the kernel is $k$-bounded (Lemma~\ref{lem:kbounded}); apply Theorem~\ref{Thm:A} to it.
\end{proof}

Kato proved this surjectivity \cite[Corollary~D]{Kato}, and with it the Schur positivity of the difference, conjectured by Shimozono and Weyman \cite{SW}.

\subsection{Theorem C}\label{sec:proofC}
The first part of Theorem~\ref{Thm:C} is stated as known in a proof of \cite[Proposition~5.1.7]{Chen}, we include the proof here for completeness. 
Fix a partition $\lambda\vdash m$, and denote $n(\lambda)=\sum_i(i-1)\lambda_i$.
Number the boxes of $\lambda$ as $(r_j,c_j)$, $1\leq j\leq m$, where $r_j$ and $c_j$ are the row and column numbers, starting with $1$, and set
$$\Delta_\lambda(u,y)=\det\big(u_i^{c_j-1}y_i^{r_j-1}\big)_{1\leq i,j\leq m}\in\mathbb{C}[u_1,\ldots,u_m,y_1,\ldots,y_m].$$
It has $u$-degree $n(\lambda')$ and $y$-degree $n(\lambda)$.
Let
$$R_\lambda=\mathbb{C}[u_1,\ldots,u_m,y_1,\ldots,y_m]/\{f:f(\partial_u,\partial_y)\Delta_\lambda=0\},$$
bigraded by the $u$-degree and the $y$-degree, and let $\mathsf{GH}_\lambda=\mathbb{C}[\partial_{u_1},\ldots,\partial_{u_m},\partial_{y_1},\ldots,\partial_{y_m}]\Delta_\lambda$ be the Garsia--Haiman module \cite{GH}, \cite[\S2.2]{HaimanJAMS}, bigraded by the $u$-degree and the order of the $y$-derivatives: $(\mathsf{GH}_\lambda)_{a,b}$ consists of the elements of $u$-degree $a$ and $y$-degree $n(\lambda)-b$.
The symmetric group $S_m$ permutes the subscripts of the $u_i$ and $y_i$ simultaneously, and $x_i\in A_m$ acts on $R_\lambda$ by multiplication by $y_i$, and on $\mathsf{GH}_\lambda$ by $\partial/\partial y_i$.

By the definition of $R_\lambda$, the pairing $\langle[f],g\rangle=(f(\partial_u,\partial_y)g)(0)$ is a perfect $S_m$-invariant pairing between $(R_\lambda)_{a,n(\lambda)-b}$ and $(\mathsf{GH}_\lambda)_{a,b}$, for which $y_i$ is adjoint to $\partial/\partial y_i$; see also \cite[Proposition~4.2.3]{Haiman}.
That is, $R_\lambda$ is dual to $\mathsf{GH}_\lambda$.
On the other hand, $R_\lambda$ is self-dual:

\begin{cited}[Haiman]\label{cit:gorenstein}
The ring $R_\lambda$ is Gorenstein: its top component $(R_\lambda)_{n(\lambda'),n(\lambda)}$ is spanned by the class of $\Delta_\lambda$ and affords the sign representation, and multiplication gives perfect pairings
$$(R_\lambda)_{a,b}\otimes(R_\lambda)_{n(\lambda')-a,n(\lambda)-b}\longrightarrow(R_\lambda)_{n(\lambda'),n(\lambda)}\simeq\operatorname{sgn}.$$
\end{cited}

This is \cite[Proposition~4.1.2 and \S4.1.1]{Haiman}; see also \cite[proof of Proposition~3.7.3]{HaimanJAMS}, which refers to \cite[Proposition~4]{Emsalem}.
Combining the two dualities, we get isomorphisms
\begin{equation}\label{eq:GHR}
\operatorname{sgn}\otimes(R_\lambda)_{n(\lambda')-a,b}\stackrel{\sim}{\longrightarrow}(\mathsf{GH}_\lambda)_{a,b},\qquad 1\otimes[f]\longmapsto f(\partial_u,\partial_y)\Delta_\lambda,
\end{equation}
compatible with the actions of $S_m$ and of the $x_i$.

The $u$-degree $0$ part of $\mathsf{GH}_\lambda$ is spanned by the derivatives of the $\partial_u^\alpha\Delta_\lambda$ with $|\alpha|=n(\lambda')$, which are multiples of the coefficients of the monomials $u^\alpha$ in $\Delta_\lambda$.
Expanding the determinant along the columns of $\lambda$, these coefficients are, up to sign, the Garnir polynomials $g_T(y)$ of Example~\ref{ex:Garnirpoly}, where the $i$ with $\alpha_i=c-1$ are the numbers in column $c$ of $T$.
So the $u$-degree $0$ part of $\mathsf{GH}_\lambda$ is the derivative model of $K_\lambda$ (Theorem~\ref{thm:derimod}).  Let $(y)$ be the ideal generated by $y_1,\ldots,y_m$.
Under the pairing, $R_\lambda/(y)$ is dual to the subspace $\mathsf{GH}_\lambda\cap\mathbb{C}[u]$ of $\mathsf{GH}_\lambda$ killed by all $\partial/\partial y_i$, and as $\Delta_\lambda(u,y)=\pm\Delta_{\lambda'}(y,u)$, exchanging $u$ and $y$ identifies this subspace with the $u$-degree $0$ part of $\mathsf{GH}_{\lambda'}$.
We get the following, which is also part of Haiman's argument \cite[\S3.9]{HaimanJAMS}.

\begin{lemma}\label{lem:GH-y}
As an $S_m$-module, $R_\lambda/(y)$ is dual to $K_{\lambda'}$.
In particular, every Specht module $L_\tau$ occurring in $R_\lambda/(y)$ satisfies $\tau\unrhd\lambda'$ \cite[III.6]{Mac}.
\end{lemma}

Let $\mathsf{H}_m=\operatorname{Hilb}^m(\mathbb{C}^2)$ be the Hilbert scheme of points in $\mathbb{C}^2$, and let $\mathsf{X}_m$ be the isospectral Hilbert scheme, the reduced fibre product of $\mathsf{H}_m$ and $\mathbb{A}^{2m}=(\mathbb{C}^2)^m$ over $(\mathbb{C}^2)^m/S_m$, where $\mathbb{A}^{2m}$ has the coordinates $u,y$.
Let $I_\lambda\in\mathsf{H}_m$ be the monomial ideal for which the classes of the $u^{c-1}y^{r-1}$ with $(r,c)\in\lambda$ form a basis of $\mathbb{C}[u,y]/I_\lambda$.

\begin{cited}[Haiman]\label{cit:GH-flatness}
The morphism $\mathsf{X}_m\to\mathsf{H}_m$ is finite and flat, and its fibre over $I_\lambda$ is $\operatorname{Spec}R_\lambda$.
The composite of $\mathsf{X}_m\to\mathbb{A}^{2m}$ with the projection $\mathbb{A}^{2m}\to\mathbb{A}^m$ to the coordinates $y$ is flat.
\end{cited}

The first statement follows from
\cite[Theorem~3.1 and Proposition~3.7.3]{HaimanJAMS},
and the second follows from
\cite[Corollary~3.8.2]{HaimanJAMS}
by symmetry in the two coordinates of the plane.
Here Haiman's coordinates $x,y$ correspond to our $y,u$,
respectively.
Let $\mathcal{O}_{\mathsf{H}}$ be the local ring of $\mathsf{H}_m$ at $I_\lambda$, and $\mathcal{O}_{\mathsf{X}}$ the local ring of $\mathsf{X}_m$ at the unique point above $I_\lambda$.
Then $\mathcal{O}_{\mathsf{X}}$ is finite and free over $\mathcal{O}_{\mathsf{H}}$, with $\mathcal{O}_{\mathsf{X}}\otimes_{\mathcal{O}_{\mathsf{H}}}\mathbb{C}\simeq R_\lambda$, and flat over $\mathbb{C}[y]$.  The residue field of $\mathcal{O}_{\mathsf{H}}$ is $\mathbb{C}$, and $S_m$ acts on $\mathcal{O}_{\mathsf{X}}$ and trivially on $\mathcal{O}_{\mathsf{H}}$.

The following lemma is \cite[Proposition 5.4.2]{Haiman}, after exchanging the coordinates of the plane, where it is deduced from the derived McKay correspondence.
We give an alternative proof using flatness and Nakayama's
lemma, following the argument in \cite[\S3.9]{HaimanJAMS}.

\begin{lemma}\label{lem:GH-Tor-bound}
For every $i\geq0$, every Specht module $L_\tau$ occurring in $\Tor_i^{\mathbb{C}[y]}(\mathbb{C},R_\lambda)$ satisfies $\tau\unrhd\lambda'$.
\end{lemma}
\begin{proof}
Choose a free $\mathcal{O}_{\mathsf{H}}$-resolution $F_\bullet$ of $\mathbb{C}$, with trivial $S_m$-action on the generators.
As $\mathcal{O}_{\mathsf{X}}$ is $\mathcal{O}_{\mathsf{H}}$-flat, $\mathcal{O}_{\mathsf{X}}\otimes_{\mathcal{O}_{\mathsf{H}}}F_\bullet$ resolves $R_\lambda$, and as $\mathcal{O}_{\mathsf{X}}$ is $\mathbb{C}[y]$-flat, its terms are $\mathbb{C}[y]$-flat.
So it computes the $\mathbb{C}[y]$-Tor groups, and as $\mathbb{C}\otimes_{\mathbb{C}[y]}(\mathcal{O}_{\mathsf{X}}\otimes_{\mathcal{O}_{\mathsf{H}}}F_\bullet)=(\mathcal{O}_{\mathsf{X}}/(y))\otimes_{\mathcal{O}_{\mathsf{H}}}F_\bullet$, we get
\begin{equation}\label{eq:GH-derived-fibre}
\Tor_i^{\mathcal{O}_{\mathsf{H}}}(\mathcal{O}_{\mathsf{X}}/(y),\mathbb{C})\simeq\Tor_i^{\mathbb{C}[y]}(\mathbb{C},R_\lambda)
\end{equation}
as $S_m$-modules.  The $\mathcal{O}_{\mathsf{H}}$-module $\mathcal{O}_{\mathsf{X}}/(y)$ is finite, and $(\mathcal{O}_{\mathsf{X}}/(y))\otimes_{\mathcal{O}_{\mathsf{H}}}\mathbb{C}=R_\lambda/(y)$.
Fix $\tau\vdash m$ with $\tau\ntrianglerighteq\lambda'$.  The $\tau$-isotypic part of $R_\lambda/(y)$ vanishes by Lemma~\ref{lem:GH-y}.
Taking isotypic parts commutes with reduction modulo the maximal ideal of $\mathcal{O}_{\mathsf{H}}$, as the central idempotents of $\mathbb{C}[S_m]$ commute with $\mathcal{O}_{\mathsf{H}}$.  So the $\tau$-isotypic part of $\mathcal{O}_{\mathsf{X}}/(y)$ vanishes by Nakayama's lemma.
Every term of $(\mathcal{O}_{\mathsf{X}}/(y))\otimes_{\mathcal{O}_{\mathsf{H}}}F_\bullet$ is a direct sum of copies of $\mathcal{O}_{\mathsf{X}}/(y)$, so its homology does not contain $L_\tau$.
Now apply \eqref{eq:GH-derived-fibre}.
\end{proof}

We use the Macdonald function $H_\lambda[X;q,t]$ of \cite[\S2.1]{HaimanJAMS} and \cite{LLM}, obtained from the integral
form of \cite[Chapter~VI, (8.3)]{Mac} by the plethystic substitution $X\mapsto X/(1-t)$; so $H_\lambda[X;0,t]=H_\lambda[X;t]$.  It
differs from Haiman's modified Macdonald function $\widetilde H_\lambda[X;q,t]=t^{n(\lambda)}H_\lambda[X;q,t^{-1}]$ \cite[(3)]{HaimanJAMS}. {  By Haiman's
theorem \cite[Theorem~3.2 and (57)]{HaimanJAMS},} see also \cite[Theorem~4.1.5]{Haiman}, $R_\lambda$ has bigraded Frobenius
character $\widetilde H_\lambda[X;q,t]$, with $q$ for the $u$-degree and $t$ for the $y$-degree. Because $\mathsf{GH}_\lambda$ is dual to $R_\lambda$, we get
\begin{equation}\label{eq:Haimanthm}
\sum_aq^a\Frob_t(M_{\lambda,a})=t^{n(\lambda)}\widetilde H_\lambda[X;q,t^{-1}]=H_\lambda[X;q,t]. 
\end{equation}

\begin{proof}[Proof of Theorem~\ref{Thm:C}]
Assume $\lambda_1\leq k$.
By \eqref{eq:GHR}, we have
$$\Tor_i^{\mathbb{C}[x]}(\mathbb{C},\mathsf{GH}_\lambda)\simeq\operatorname{sgn}\otimes\Tor_i^{\mathbb{C}[y]}(\mathbb{C},R_\lambda)$$
as $S_m$-modules, compatibly with the $u$-grading up to $a\mapsto n(\lambda')-a$.
By Lemma~\ref{lem:GH-Tor-bound}, every Specht module $L_\kappa$ occurring on the left satisfies $\kappa'\unrhd\lambda'$, that is, $\kappa\unlhd\lambda$; hence $\kappa_1\leq\lambda_1\leq k$.
The Koszul complex of $x_1,\ldots,x_m$ preserves the $u$-degree, so the same is true for every $u$-graded slice of $\mathsf{GH}_\lambda$.
So each slice $M_{\lambda,a}$ is $k$-bounded by Lemma~\ref{lem:kbounded}.
By \eqref{eq:Haimanthm}, the second part follows from Theorem~\ref{Thm:A}. 
\end{proof}

\subsection{Theorem D}\label{sec:thmD}

\begin{proof}[Proof of Theorem~\ref{Thm:D}]
Let $m_1=|\lambda|$, $m_2=|\mu|$ and $m=m_1+m_2$, and view $A_{m_1}\otimes A_{m_2}$ as a subalgebra of $A_m$.
The $k$-Schur module $S_\lambda$ is $k$-bounded, and the $k'$-Schur module $S_\mu$ of $\mu$ is $k'$-bounded, by Theorem~\ref{thm:Skbounded}.
Let
$$M=A_m\otimes_{A_{m_1}\otimes A_{m_2}}(S_\lambda\otimes S_\mu).$$
Then $\Frob_t(M)=s^{(k)}_\lambda s^{(k')}_\mu$.
Since  $A_m$ is free over $A_{m_1}\otimes A_{m_2}$, the tensor product of resolutions of $S_\lambda$ and $S_\mu$ induces a resolution of $M$ by sums of shifts of the modules
$$A_m\otimes_{A_{m_1}\otimes A_{m_2}}(P_\alpha\otimes P_\beta)\simeq\mathbb{C}[x_1,\ldots,x_m]\otimes\operatorname{Ind}^{S_m}_{S_{m_1}\times S_{m_2}}(L_\alpha\otimes L_\beta),$$
with $\alpha_1\leq k$ and $\beta_1\leq k'$.
By the Littlewood--Richardson rule, the constituents $L_\kappa$ of these induced modules satisfy $\kappa_1\leq k+k'$.  So $M$ is $(k+k')$-bounded, and Theorem~\ref{Thm:A} applies.
These are the arguments of \cite[Proposition~5.1.7]{Chen}.
\end{proof}

\end{document}